\RequirePackage{iftex}
\newcommand*{\siamsetupbreakurl}{%
\AddToHook{package/breakurl/before}{%
	\let\siamsavedifpdf\ifpdf
	\let\ifpdf\iftrue}
\AddToHook{package/breakurl/after}{%
	\let\ifpdf\siamsavedifpdf}
}
\ifXeTeX\siamsetupbreakurl\fi
\documentclass[final,hidelinks,nohypdvips]{siamart251216}
\usepackage{amssymb}
\usepackage{amsmath}
\usepackage[ntheorem]{empheq}
\usepackage{needspace}
\usepackage{amsfonts}
\usepackage{graphicx}
\usepackage{float}

\def\crr{\cr\noalign{\vskip2mm}}
\def\dfrac{\displaystyle\frac}

\theoremstyle{plain}
\theoremheaderfont{\normalfont\scshape}
\theorembodyfont{\normalfont\itshape}
\theoremseparator{.}
\theoremsymbol{}
\renewtheorem{theorem}{Theorem}[section]
\renewtheorem{definition}{Definition}[section]
\renewtheorem{proposition}{Proposition}[section]
\renewtheorem{lemma}{Lemma}[section]

\renewtheorem{corollary}{Corollary}[section]

\theoremheaderfont{\normalfont\itshape}
\theorembodyfont{\normalfont}
\newtheorem{remark}{Remark}[section]

\newcommand{\be}{\begin{equation}}
	\newcommand{\ee}{\end{equation}}

\def\m{\noalign{\medskip}}

\def\n{\nabla}

\renewcommand{\theequation}{\arabic{section}.\arabic{equation}}

\newcommand{\paperfunding}{\textbf{Funding:} The first author was funded by the
  National Natural Science Foundation of China under grants NSFC-62473281 and
  12571484. The second author was funded by the Initial Fund for Doctors
  of Nanchang Hangkong University under grant EA202607100.
  The third author was partially supported by the Alexander von Humboldt Professorship
  programme, and the European Research Council (ERC) under the European
  Union's Horizon Europe research and innovation programme
  (CoDeFeL, grant agreement No.~101096251).
  Further support was provided by the Air Force Office of
  Scientific Research (AFOSR) under award~FA8655-24-1-7027, and by the
  Research Council of Norway through the SURE-AI Centre
  (grant No.~357482). The third author also acknowledges support from
  COST Actions CA24136 (InterCoML) and CA24122 (mSPACE), supported by
  COST (European Cooperation in Science and Technology), grant~PID2023-146872OB-I00
  (DyCMaMod) from Spain 
  and by the Basque Government through the consolidated Computational
  Mathematics Research Group (CMRG) under grant~IT1856-26.}
\title{{Sharp boundary null controllability of a degenerate parabolic--hyperbolic coupled system}\footnote{\paperfunding}}
\author{Zhong-Jie Han\footnote{S\lowercase{chool of} M\lowercase{athematics and} KL-AAGDM,
  T\lowercase{ianjin} U\lowercase{niversity}, T\lowercase{ianjin} 300350, C\lowercase{hina}.
  (E\lowercase{mail address:} \lowercase{\email{zjhan@tju.edu.cn}}).}
\and Kai Yu\footnote{C\lowercase{ollege of} M\lowercase{athematics and} I\lowercase{nformation} S\lowercase{cience},
  C\lowercase{enter for} M\lowercase{athematical} S\lowercase{ciences}, N\lowercase{anchang} H\lowercase{angkong}
  U\lowercase{niversity}, N\lowercase{anchang} 330063, C\lowercase{hina}
  (E\lowercase{mail address:} \lowercase{\email{yukyle11757@163.com}}).}
\and Enrique Zuazua\footnote{C\lowercase{hair for} D\lowercase{ynamics}, C\lowercase{ontrol and}
  N\lowercase{umerics}-A\lowercase{lexander von} H\lowercase{umboldt}-P\lowercase{rofessorship},
  D\lowercase{epartment of} D\lowercase{ata} S\lowercase{cience},
  F\lowercase{riedrich}-A\lowercase{lexander}-U\lowercase{niversit\"{a}t}
  E\lowercase{rlangen}-N\lowercase{\"{u}rnberg}, 91058 E\lowercase{rlangen}, G\lowercase{ermany}.
  (E\lowercase{mail address:} \lowercase{\email{enrique.zuazua@fau.de}}).}
\footnote{C\lowercase{hair of} C\lowercase{omputational} M\lowercase{athematics},
  F\lowercase{undaci\'on} D\lowercase{eusto}, A\lowercase{v. de las} U\lowercase{niversidades}, 24,
  48007 B\lowercase{ilbao}, B\lowercase{asque} C\lowercase{ountry}, S\lowercase{pain}.}
\footnote{D\lowercase{epartamento de} M\lowercase{atem\'{a}ticas},
  U\lowercase{niversidad} A\lowercase{ut\'{o}noma de} M\lowercase{adrid},
  28049 M\lowercase{adrid}, S\lowercase{pain}.}}
\headers{Boundary control of a degenerate wave--heat system}{Z.-J. Han, K. Yu, and E. Zuazua}

\hypersetup{
  pdftitle={Sharp boundary null controllability of a degenerate parabolic--hyperbolic coupled system},
  pdfauthor={Zhong-Jie Han, Kai Yu, and Enrique Zuazua}
}

\begin{document}
	\maketitle
	\addtolength{\abovedisplayskip}{-0.5pt}
	\addtolength{\belowdisplayskip}{-0.5pt}
	\addtolength{\belowdisplayshortskip}{-0.5pt}
	\setlength{\jot}{2pt}
	\medmuskip=3.5mu plus 2mu minus 3.5mu
	\thickmuskip=4.5mu plus 4.5mu
	
	\begin{abstract}
	{We study boundary null controllability of a one-dimensional
		wave--heat system whose heat and wave coefficients may degenerate at
		the coupling interface with exponents $\alpha,\beta\in[0,1)$, respectively.
		The two boundary control problems have the same critical time
		$T_\beta=4/(2-\beta)$, but the choice of endpoint determines which
		energy data can be driven to zero. For $T>T_\beta$, every energy datum
		can be driven to zero by an $H_0^1(0,T)$ control at the wave endpoint.
		At the heat endpoint, an energy datum admits an $L^2(0,T)$ null control
		in the transposition sense if and only if it satisfies a weighted
		spectral condition independent of $T$. For $0<T\leq T_\beta$, neither
		endpoint alone can drive a nonzero finite linear combination of root
		vectors of the coupled system to zero. For each such datum, the minimum
		control norm at either endpoint diverges as $T\downarrow T_\beta$.
		The proof combines a Riesz basis of root vectors, a refined mixed
		Ingham--M\"untz inequality, and boundary trace estimates.}
\end{abstract}

\section{Introduction}\label{sec:introduction}

In a one-dimensional model of fluid--structure interaction described
by a coupled wave--heat system, a single boundary control acts at one of
the two outer endpoints.
How does moving the control across the interface affect the time needed
to bring the system to rest and the initial states for which this is
possible? We prove that the wave round-trip time is the sharp threshold
at both endpoints, even when both coefficients vanish at the interface.
Beyond this time a control at the wave endpoint can bring every
finite-energy state to rest. At the heat endpoint we obtain a necessary
and sufficient condition on the high-frequency wave modes of the initial
state. Increasing the control time beyond the threshold does not enlarge
this class of data. At the threshold itself, even a single
mode of the coupled system cannot be driven to rest from either endpoint alone.

\Needspace{7\baselineskip}
\subsection{The model and the role of the interface}
Let $\xi$ denote the wave displacement on $(-1,0)$ and $z$ the heat
variable on $(0,1)$. At the interface $x=0$, the wave velocity equals
the heat variable and the two fluxes agree.

For $\alpha,\beta\in[0,1)$ and $T>0$, the coupled system reads
\begin{equation}\label{1.1}
	\begin{cases}
	\begin{array}{ll}
		\xi_{tt}-\bigl((-x)^\beta\xi_x\bigr)_x=0
		&\quad\text{in }(-1,0)\times(0,T),\\
		z_t-(x^\alpha z_x)_x=0
		&\quad\text{in }(0,1)\times(0,T),\\
		\xi(-1,t)=g_\xi(t),\quad z(1,t)=g_z(t)
		&\quad t\in(0,T),\\
		\xi_t(0,t)=z(0,t),\quad \bigl((-x)^\beta\xi_x\bigr)(0,t)=(x^\alpha z_x)(0,t)
		&\quad t\in(0,T),\\
		\xi(\cdot,0)=\xi^0(\cdot),\qquad
		\xi_t(\cdot,0)=\xi^1(\cdot)
		&\quad\text{in }(-1,0),\\
		z(\cdot,0)=z^0(\cdot)
		&\quad\text{in }(0,1).
	\end{array}
	\end{cases}
\end{equation}
The coefficients $(-x)^\beta$ and $x^\alpha$ allow for weak degeneracy
on either side of the interface. We use only one control at a time.
At the wave endpoint, $g_z=0$ and $g_\xi\in H_0^1(0,T)$.
At the heat endpoint, $g_\xi=0$ and $g_z\in L^2(0,T)$.
In each case the aim is to achieve $(\xi,\xi_t,z)(T)=0$.

For \(g_\xi=g_z=0\), the optimal polynomial rate of energy decay for~\eqref{1.1} depends on both degeneracy exponents \(\alpha\) and \(\beta\), as we established in~\cite{hanyuzuazua2025}. In the present paper, we investigate how these exponents affect boundary null controllability in finite time. Specifically, we show that the critical control time is the same at both endpoints and depends solely on the wave degeneracy exponent \(\beta\). Beyond this time, the entire energy space is null controllable from the wave endpoint, whereas the optimal space of initial data controllable from the heat endpoint is characterized by a sharp spectral weight involving both \(\alpha\) and \(\beta\).

The wave speed $(-x)^{\beta/2}$ gives the round-trip time
$T_\beta=2\int_0^1 r^{-\beta/2}\,dr=4/(2-\beta)$ from the interface
to $x=-1$ and back. This is also the critical time at the heat endpoint,
independently of $\alpha$. Diffusion introduces no additional travel
time, but it strongly attenuates high-frequency wave modes. Their flux
traces at $x=1$ determine which energy data can be controlled from the
heat endpoint. 
While \(T_\beta\) is finite for \(\beta<2\), the stricter condition \(\alpha,\beta<1\) comes from the transmission law. Indeed, strong degeneracy on either side (i.e., \(\alpha\geq1\) or \(\beta\geq1\)) would force the common flux to vanish, imposing homogeneous Neumann conditions on both sides of the interface~\cite[Remark~2.5]{hanyuzuazua2025}.

\subsection{Relation to earlier work}
{Zuazua~\cite{zuazuac} proved null controllability from the wave endpoint
	for $T>2$ under the interface condition $z(0,t)=\xi(0,t)$.
	He also proposed the alternative condition $z(0,t)=\xi_t(0,t)$
	used in~\eqref{1.1} and asked whether either system could be controlled
	from the heat endpoint. For the former model, Zhang and
	Zuazua~\cite[Theorem~4.3]{zhangxu1} obtained a weighted sufficient
	condition for heat control when $T>2$.
	
	In the nondegenerate case $\alpha=\beta=0$ studied by Zhang and
	Zuazua~\cite{zhangxu1+}, our necessary and sufficient condition for heat
	control reduces to $\sum_{|k|\geq K_1} e^{\sqrt{2\pi|k|}}|d_k|^2<\infty$
	for $T>2$, where $d_k$ denotes the coefficient of the initial state
	along $\Phi_k^h$. At $T=2$, the only finite sum of root vectors that
	can be driven to zero from either endpoint alone is the zero state.
	
	Related problems arise for parabolic--transport systems~\cite{BeauchardKoenigLeBalch2020}
	and one-way cascades. For internally coupled wave--heat and heat--wave
	cascades, Lhachemi, Prieur and Tr\'elat~\cite[Theorems~1 and~2]{LhachemiPrieurTrelat2026}
	proved null controllability beyond the wave round-trip time when the
	modal coupling coefficients are nonzero. These coefficients determine
	the weights in the controllable spaces. For a heat equation driving a
	wave through a boundary trace, Davron, Lissy and Marx~\cite[Proposition~1.3]{DavronLissyMarx2026}
	proved null controllability for weighted data when $T>2$ and approximate
	controllability at $T=2$. Null controllability of the full energy space
	fails for every $T>0$ in that cascade.
	
	In~\eqref{1.1}, the transmission conditions couple the two equations
	in both directions. For decay estimates, see~\cite{Batty2015JEVO,Batty2018sima,zhangxu2,zhangxu3}.
	For the homogeneous system, the spectral analysis
	in~\cite{hanyuzuazua2025} identifies the generator, derives
	the characteristic equation and the Bessel representation of the
	eigenfunctions, and locates a sequence of eigenvalues near the wave
	frequencies. Here we obtain asymptotic expansions on both spectral
	branches and estimate the endpoint traces of the normalized modes.}

{
	\subsection{Contributions and methods of proof}
	We summarize our main contributions and the key ideas behind their proofs.
	\begin{enumerate}
		\renewcommand{\labelenumi}{\normalcolor\textbf{(\roman{enumi})}}
		\item {\normalcolor\textbf{Boundary null controllability and the optimal space for heat control.}}
		\looseness=-1 For $T>\nobreak T_\beta=4/(2-\beta)$, an $H_0^1(0,T)$ control at the wave endpoint
		suffices for every energy datum (Theorem~\ref{thm-1-2}). At the heat
		endpoint, let $d_k$ denote the coefficient of the initial datum along
		the normalized hyperbolic mode $\Phi_k^h$ and $\partial_x W_k^h(1)$
		its heat flux. An $L^2(0,T)$ control drives an energy datum to zero
		in the transposition sense if and only if
		$\sum_{|k|\ge K_1}\frac{|d_k|^2}{|\partial_xW_k^h(1)|^2}<\infty$.
		By Table~\ref{tab:spectral-traces}, this condition is equivalent
		to~\eqref{eq:physical-heat-weight}, yielding the optimal space
		$\mathcal H\cap\mathbb H^{(p)}$ (Theorem~\ref{thm-1-5} and
		Corollary~\ref{cor:physical-heat-data}). Necessity follows from the
		moment equations~\eqref{eq:optimal-heat-moments}, and sufficiency from
		the observability inequality in Theorem~\ref{t-5-3}.
		
		\item {\normalcolor\textbf{Critical control time.}}
		We prove that the common critical control time $T_\beta=4/(2-\beta)$
		depends solely on the wave degeneracy exponent $\beta$ and that, for
		$T\in[0,T_\beta]$, neither the wave nor the heat control alone can drive
		a nonzero initial datum with finite spectral support to zero
		(Theorem~\ref{thm-1-4}). Since null controls extend by zero, we need
		only exclude $T=T_\beta$. For such data, the hyperbolic moments vanish
		for $|k|\ge K$ with $K$ sufficiently large. Thus $g_z(T_\beta-\cdot)$
		or $-g_\xi'(T_\beta-\cdot)$ lies in the $(2K-1)$-dimensional orthogonal
		complement of $\{e^{\lambda_k t}:|k|\ge K\}$. A Laplace transform
		argument using the parabolic moments forces the control to vanish.
		The free evolution is invertible on finite sums of root spaces, so the
		datum must be zero.
		
		\item {\normalcolor\textbf{A Riesz basis for the full range of weak degeneracy.}}
		The high-frequency eigenvectors approach the corresponding reference modes.
		However, the available estimates do not guarantee the square summability
		of their differences required by Bari's theorem
		(see~\cite{GuoYu2001,LhachemiPrieurTrelat2026,zhangxu1})
		for all $\alpha,\beta\in[0,1)$.
		We therefore establish uniform Gram matrix bounds for the perturbed
		Bessel families and apply the Paley--Wiener theorem at high frequencies.
		Adjoining finitely many Jordan chains then yields a Riesz basis of
		root vectors in $\mathcal H$.
		
		\item {\normalcolor\textbf{A refined Ingham--M\"untz inequality.}}
		When $\beta>0$, the sidewise energy estimate no longer controls the
		wave velocity uniformly up to the interface. Expanding the solution
		in the Riesz basis reduces both observability problems to an estimate
		for the same family of exponentials. For $T>T_\beta$, we prove a
		refined Ingham--M\"untz inequality for this family
		(Theorem~\ref{t-5-1}). By estimating and subtracting the hyperbolic
		sum first, we can use biorthogonality to improve the parabolic weight
		from $e^{-C_Tn^2}$ to $e^{-D_Tn}$ without changing the unit weights
		on the hyperbolic modes, as suggested
		in~\cite[Remark~18]{LhachemiPrieurTrelat2026}. Together with the
		boundary traces in Table~\ref{tab:spectral-traces}, this inequality
		yields observability at both endpoints.
\end{enumerate}}

\Needspace{13\baselineskip}
\subsection{Organization of the paper}
After stating the main results in Section~\ref{sec:functional-setting},
we derive the spectral gaps and boundary traces in
Section~\ref{sec:spectral-analysis} and construct a Riesz basis in
Section~\ref{sec:riesz-basis}. This basis allows us to reduce both
observability inequalities to a single estimate for exponential sums.
In Section~\ref{sec-observability-control} we prove this estimate,
characterize the controllable data and establish the sharpness of the
critical time. Section~\ref{sec:conclusions} concludes the paper.
Appendices~\ref{app:spectral}, \ref{app:riesz} and~\ref{app:observability}
establish the spectral asymptotics, the Riesz basis property and the
refined mixed Ingham--M\"untz inequality, respectively.

\section{Functional setting and main results}\label{sec:functional-setting}
\setcounter{equation}{0}

\subsection{The homogeneous system and its adjoint}\label{subsec:homogeneous-dynamics}

We first describe the energy space and the homogeneous dynamics. The
adjoint is related to the homogeneous generator by a change of sign in
the displacement. This relation allows us to use the same evolution
for the two boundary observations. Setting both controls in
\eqref{1.1} to zero gives
	\begin{equation}\label{1.11+}
		\begin{cases}
		\begin{array}{ll}
			u_{tt}\!-\!\bigl((-x)^{\beta}u_x\bigr)_x\!=\!0
			&\text{in }(-1,0)\!\times\!(0,T),\\
			w_t-(x^{\alpha}w_x)_x=0
			&\text{in }(0,1)\times(0,T),\\
			u(-1,t)=0,\quad
			w(1,t)=0
			& t\in(0,T),\\
			u_t(0,t)=w(0,t),\quad 
			\bigl((-x)^{\beta}u_x\bigr)(0,t)=(x^{\alpha}w_x)(0,t)
			& t\in(0,T),\\
			u(\cdot,0)=u_0(\cdot),\quad
			u_t(\cdot,0)=u_1(\cdot)
			&\text{in }(-1,0),\\
			w(\cdot,0)=w_0(\cdot)
			&\text{in }(0,1).
		\end{array}
		\end{cases}
	\end{equation}
With $v=u_t$, the state is $\mathbf X=(u,v,w)$ and its energy is
\[
    E(t)=\frac12\left(
    \int_{-1}^0 \bigl((-x)^\beta |u_x(x,t)|^2+|v(x,t)|^2\bigr)\,dx
    +\int_0^1 |w(x,t)|^2\,dx\right).
\]
For classical solutions the interface terms cancel, so that
$E'(t)=-\int_0^1 x^\alpha|w_x(x,t)|^2\,dx$.
Thus dissipation acts through the heat component.

For $\beta\in[0,1)$, set
	\begin{equation*}
		\setlength{\arraycolsep}{4pt}
		\begin{cases}\begin{array}{l}
			H^{1}_{\beta}(-1,0):=\{
			u\in L^2(-1,0):
			\begin{array}{l}
				u\text{ is locally absolutely continuous on }[-1,0),\\
				(-x)^{\beta/2}u_x\in L^2(-1,0)
			\end{array}
			\};\crr
			H^{1}_{\beta,0}(-1,0):=\big\{u\in H^{1}_{\beta}(-1,0): u(-1)=0\big\};\crr
			H^{2}_{\beta}(-1,0):=\big\{u\in H^{1}_{\beta}(-1,0):  |x|^{\beta}\partial_xu\in H^{1}(-1,0)\big\}.
		\end{array}\end{cases}
	\end{equation*}
For $\alpha\in[0,1)$, the corresponding spaces
$H^1_\alpha(0,1)$ and $H^2_\alpha(0,1)$ on the heat interval
are defined analogously with weight $x^\alpha$, and we set
$H^1_{\alpha,0}(0,1):=\{w\in H^1_\alpha(0,1):w(1)=0\}$.

		The natural energy space is
	$
	\mathcal H
	=H_{\beta,0}^{1}(-1,0)
	\times L^2(-1,0)\times L^2(0,1),
	$
	equipped with the norm
	\[
	\|\mathbf X\|_{\mathcal H}
	:=(
	\|(-x)^{\beta/2}f_x\|_{L^2(-1,0)}^2
	+\|g\|_{L^2(-1,0)}^2
	+\|h\|_{L^2(0,1)}^2
	)^{1/2},
	\quad\mathbf X=(f,g,h)\in\mathcal H.
	\]
The homogeneous evolution takes the form 
			\begin{equation*}
			\begin{cases}\begin{array}{l}
					\displaystyle\frac{d}{d t}\mathbf{X}=\mathcal{A}\mathbf{X},\ \  t>0,\\
					\mathbf{X}(0)=\mathbf{X}_{0}=(u_{0},{u_{1}},w_{0}),
			\end{array}\end{cases}
		\end{equation*}
	with generator $\mathcal A$ given by 	$\mathcal A\mathbf X
	=(v,\bigl((-x)^{\beta}u_x\bigr)_x,
	(x^{\alpha}w_x)_x),\ \mathbf X=(u,v,w)\in D(\mathcal A)$, where
	$
	D(\mathcal A)
	:=\left\{
	(u,v,w)\in\widetilde{\mathcal H}:
	v(0)=w(0),\
	\bigl((-x)^{\beta}u_x\bigr)(0)=(x^{\alpha}w_x)(0)
	\right\},
	$ with
	\begin{equation*}
		\widetilde{\mathcal{H}}:=\left\{(u,v,w)\in	\mathcal{H}\left| \begin{array}{l}  u\in  H_{\beta}^{2}(-1,0)\cap H_{\beta,0}^{1}(-1,0),\ v\in H_{\beta,0}^{1}(-1,0),\\
			w\in H^{2}_{\alpha}(0,1)\cap H_{\alpha,0}^{1}(0,1)
		\end{array}
		\right.\right\}.
	\end{equation*}

	We recall the following properties of $\mathcal A$ established
	in~\cite{hanyuzuazua2025} for $\alpha,\beta\in[0,1)$. Related results for
	$\beta=0$ can be found in~\cite{hanwangcocv,hsyJDE2023}.

	\vspace{0.2cm}
	\begin{proposition}\label{pro-1-1}
		For every $\alpha,\beta\in[0,1)$, the operator $\mathcal A$ generates a
	$C_0$-contraction semigroup $S(t)$ on $\mathcal H$, has compact resolvent
	and satisfies $\sigma(\mathcal A)\cap i\mathbb R=\varnothing$.
	\end{proposition}
	
	\vspace{0.2cm}

	The semigroup in Proposition~\ref{pro-1-1} gives the following
	well-posedness result for \eqref{1.11+}.
 
	\begin{corollary}\label{prop:well-posedness}
	For every $\mathbf X_0\in\mathcal H$, system~\eqref{1.11+} admits a unique
	mild solution $\mathbf X=S(\cdot)\mathbf X_0\in C([0,T];\mathcal H)$.
	If $\mathbf X_0\in D(\mathcal A)$, then
	$\mathbf X\in C([0,T];D(\mathcal A))\cap C^1([0,T];\mathcal H)$.
	\end{corollary}

	We then describe the adjoint operator
$\mathcal A^*:D(\mathcal A^*)\subset\mathcal H\to\mathcal H$:
\[
\mathcal A^*\mathbf X
=\bigl(-v,-\partial_x\bigl((-x)^\beta \partial_xu\bigr),\partial_x(x^\alpha \partial_xw)\bigr),
\qquad \mathbf X=(u,v,w)\in D(\mathcal A^*),
\]
where $
D(\mathcal A^*)
=\left\{(u,v,w)\in\widetilde{\mathcal H}:
v(0)=w(0),\,
-\bigl((-x)^\beta u_x\bigr)(0)=(x^\alpha w_x)(0)\right\}$.
We also introduce the sign operator
\begin{equation}\label{new-1.7}
	\mathcal K(u,v,w):=(-u,v,w).
\end{equation}
The operator $\mathcal K$ is an isometry of
$\mathcal H$ with $\mathcal K^{-1}=\mathcal K^*=\mathcal K$. Since
$D(\mathcal A^*)=\mathcal K D(\mathcal A)$ and
$\mathcal A^*=\mathcal K\mathcal A\mathcal K$, both boundary observations
can be expressed in terms of $S(t)$.

	\subsection{Main results}
The wave round-trip time $T_\beta=4/(2-\beta)$ is the common
threshold. For $T>T_\beta$, a control at the wave endpoint can drive
every energy datum to rest. A control at the heat endpoint can do so
precisely when the wave coefficients of the datum satisfy
\eqref{eq:physical-heat-weight}. We first describe the spectral basis
in which these coefficients are taken.

	Throughout the paper, we set $
	\nu_\alpha:=\frac{1-\alpha}{2-\alpha},\ \nu_\beta:=\frac{1-\beta}{2-\beta}$,
	and define
	$
	\gamma_{\alpha,\beta}
	:=1-2\nu_\beta+\nu_\alpha
	=\frac{2(1-\alpha)+\beta}{(2-\alpha)(2-\beta)}>0.
	$ Our first main result establishes a Riesz basis of root vectors of
	$\mathcal A$ and identifies its canonical biorthogonal basis for
	$\mathcal A^*$. 
	
	\begin{theorem}\label{thm-1-2+thm-4-4}\label{thm-1-1+thm-4-2}
		Let $\alpha,\beta\in[0,1)$. The following assertions hold.
		\begin{enumerate}
			\setlength{\itemsep}{2pt}
			\setlength{\parsep}{0pt}
			\item[\textup{(i)}]
			There exist positive integers $N_1,K_1$ and a nonnegative integer
			$n_0$ such that
			\[
			\mathcal B_{\alpha,\beta}
			:=\{Y_{j,\ell}\}_{\substack{1\leq j\leq n_0\\0\leq\ell<m_j}}
			\cup\{\Psi_n^p\}_{n\geq N_1}
			\cup\{\Phi_k^h\}_{|k|\geq K_1}
			\]
			forms a Riesz basis of $\mathcal H$.
			Here $\Psi_n^p$ and $\Phi_k^h$ are the scaled eigenvectors associated
			with the parabolic-type eigenvalues $\mu_n$ and hyperbolic-type
			eigenvalues $\lambda_k$, respectively.
			Their normalizations are given in
			Propositions~\ref{pro-4-1} and~\ref{pro-4-2}.
			For each $j$, the family $\{Y_{j,\ell}\}_{\ell=0}^{m_j-1}$ is a
			Jordan chain at an eigenvalue $\eta_j$ of algebraic multiplicity $m_j$,
			with $Y_{j,0}$ an eigenvector.
			
			\item[\textup{(ii)}]
			The basis $\mathcal B_{\alpha,\beta}$ admits a unique canonical
			biorthogonal basis
			\[
			\mathcal B_{\alpha,\beta}^{\sharp}
			:=\{Y_{j,\ell}^{\sharp}\}_{\substack{1\leq j\leq n_0\\0\leq\ell<m_j}}
			\cup\{(\Psi_n^p)^{\sharp}\}_{n\geq N_1}
			\cup\{(\Phi_k^h)^{\sharp}\}_{|k|\geq K_1},
			\]
			which is a Riesz basis of $\mathcal H$ consisting of root vectors
			of $\mathcal A^*$.
		\end{enumerate}
	\end{theorem}

	Theorem~\ref{thm-4-2} gives the construction, and
Corollary~\ref{thm-4-4} identifies the adjoint basis.
	
	We next consider control through the wave endpoint. The following
	result gives null controllability in the natural energy space
	$\mathcal H$. {Its proof is given in Section~\ref{subsec-null-controllability}.}
	
	\begin{theorem}\label{thm-1-2}
		Let $\alpha,\beta\in[0,1)$ and {$T>4/(2-\beta)$.}
		For every initial datum
		$\mathbf Z^0=(\xi^0,\xi^1,z^0)\in\mathcal H$,
		there exists {a control} $g_\xi\in H_0^1(0,T)$ such that the
		{solution $\mathbf Z=(\xi,\xi_t,z)$} of \eqref{1.1}
		with $g_z=0$ satisfies {$\mathbf Z(T)=0$ in $\mathcal H$}.
		Moreover,
		\[
		\|g_\xi\|_{H_0^1(0,T)}\leq C\|\mathbf Z^0\|_{\mathcal H},
		\]
		where $C>0$ depends only on $T$, $\alpha$ and $\beta$.
	\end{theorem}

	\begingroup
	\begin{remark}
	The solution by transposition belongs to
	$C([0,T];H_\beta^1(-1,0)\times L^2(-1,0)\times L^2(0,1))$.
	Since $\xi(-1,t)=g_\xi(t)$, subtracting the spatially constant function
	$g_\xi(t)$ from the displacement gives
	$(\xi-g_\xi,\xi_t,z)\in C([0,T];\mathcal H)$.
	\end{remark}

	\begin{remark}
	The wave travels from $x=-1$ to the interface and back in time
	$T_\beta=2\int_0^1r^{-\beta/2}\,dr=4/(2-\beta)$. The same time appears
	in the hyperbolic spectrum, whose asymptotic frequency gap is
	$(2-\beta)\pi/2=2\pi/T_\beta$ by \eqref{hyperbolic}.
	{The critical time $T_\beta$ depends only on the wave
	exponent $\beta$.} In particular, $T_\beta=2$ when $\beta=0$.
	\end{remark}
	\endgroup

    \begingroup
At the heat endpoint the boundary traces of high-frequency
hyperbolic modes are small. To express the resulting condition on the
data, we introduce a norm on the coefficients in the adjoint basis.
    \begin{equation}\label{norm-Ya}
    \begin{aligned}
    &\mathbb Y_{\alpha,\beta}:=\Big\{\mathbf X
    =\sum_{j=1}^{n_0}\sum_{\ell=0}^{m_j-1}a_{j,\ell}Y_{j,\ell}^{\sharp}
    +\sum_{n\geq N_1}a_n(\Psi_n^p)^{\sharp}
    +\sum_{|k|\geq K_1}b_k(\Phi_k^h)^{\sharp}\big|\\[2pt]
    &\|\mathbf X\|_{\mathbb Y_{\alpha,\beta}}^2
    :=\sum_{j=1}^{n_0}\sum_{\ell=0}^{m_j-1}|a_{j,\ell}|^2
    +\sum_{n\geq N_1}\frac{|a_n|^2}{n^2}
    +\sum_{|k|\geq K_1}
    \frac{e^{\frac{2\sqrt{(2-\beta)\pi|k|}}{2-\alpha}}|b_k|^2}
    {|k|^{\frac12-\gamma_{\alpha,\beta}}}<\infty\Big\}.
    \end{aligned}
    \end{equation}
	We define $\mathbb Y_{\alpha,\beta}$ by completing the finite linear
	combinations of $\mathcal B_{\alpha,\beta}^{\sharp}$ in the coefficient
	norm \eqref{norm-Ya}. The spectral series converges in this norm and need
	not converge in $\mathcal H$.

    \endgroup

	Accordingly, we establish the following null controllability result for
	\eqref{1.1} with $g_\xi=0$. {Its proof is also given in
	Section~\ref{subsec-null-controllability}.}
	
    \begingroup
    \begin{theorem}\label{thm-1-3}
        Let $\alpha,\beta\in[0,1)$,
        $\gamma_{\alpha,\beta}=\frac{2(1-\alpha)+\beta}{(2-\alpha)(2-\beta)}$, and
        $T>4/(2-\beta)$. Set
        $\mathbb H^{(p)}:=\mathcal K^{-1}\mathbb Y_{\alpha,\beta}$,
        where $\mathcal K$ is defined in \eqref{new-1.7}
        and $\mathbb H^{(p)}$ represents the completion of
        $\mathcal K^{-1}\operatorname{span}\mathcal B_{\alpha,\beta}^{\sharp}$
        in the norm
        $\|\mathbf Z\|_{\mathbb H^{(p)}}:=
        \|\mathcal K\mathbf Z\|_{\mathbb Y_{\alpha,\beta}}$.
        For every initial datum
        $\mathbf Z^0=(\xi^0,\xi^1,z^0)\in\mathbb H^{(p)}$,
        there exists a control $g_z\in L^2(0,T)$ such that the solution
        $\mathbf Z\in C([0,T];\mathbb H^{(p)})$ of \eqref{1.1}
        with $g_\xi=0$ satisfies $\mathbf Z(T)=0$ in $\mathbb H^{(p)}$.
        Moreover,
        \[
        \|g_z\|_{L^2(0,T)}\leq C\|\mathbf Z^0\|_{\mathbb H^{(p)}},
        \]
        where $C>0$ depends only on $T$, $\alpha$ and $\beta$.
    \end{theorem}
    \endgroup

    \begingroup
    
        \begin{remark}
	In Theorem~\ref{thm-1-3}, the heat boundary condition $z(1,\cdot)=g_z$
	is imposed by transposition through the Green identity \eqref{green-control-identity}.
	By \eqref{norm-Ya}, $\mathbf Z(T)=0$ in $\mathbb H^{(p)}$ precisely when
	every coefficient of $\mathcal K\mathbf Z(T)$ with respect to
	$\mathcal B_{\alpha,\beta}^{\sharp}$ vanishes.
    \end{remark}
    \begin{remark}
	Since $|\lambda_k|\asymp |k|$ by \eqref{hyperbolic}, the hyperbolic
	coefficients of $\mathcal K\mathbf Z^0$ in Theorem~\ref{thm-1-3} satisfy
	$(e^{\rho|\lambda_k|^{1/2}}b_k)_{|k|\geq K_1}\in\ell^2$ for some $\rho>0$.
	They therefore have spectral Gevrey regularity of order~$2$. When
	$\alpha=\beta=0$, one has $\gamma_{0,0}=1/2$, and the weight multiplying
	$|b_k|^2$ in \eqref{norm-Ya} reduces to $e^{\sqrt{2\pi|k|}}$.
	For $T>2$, Corollary~\ref{cor:physical-heat-data} shows that this
	weight is sharp for energy data under $L^2(0,T)$ heat controls.
    \end{remark}

    \endgroup

	\begingroup
The time threshold is sharp even for a single parabolic mode.
	\begin{theorem}\label{thm-1-4}
    Let $\alpha,\beta\in[0,1)$, $T_\beta=4/(2-\beta)$, and
    $0\ne\mathbf Z^0\in\operatorname{span}\mathcal B_{\alpha,\beta}$.
    For $0<T\leq T_\beta$, neither a wave-endpoint control in $H_0^1(0,T)$
    nor a heat-endpoint control in $L^2(0,T)$ acting alone can drive
    $\mathbf Z^0$ to zero. For every $T>T_\beta$, either endpoint alone
    can drive $\mathbf Z^0$ to zero.
	\end{theorem}
	\endgroup

	We now determine which energy data admit a control at the heat
endpoint. Part~\textup{(i)} quantifies the failure of observability in
the energy space, and part~\textup{(ii)} gives the necessary and
sufficient condition on an individual energy datum.

	Complex inner products and duality pairings are linear in the
first argument and conjugate-linear in the second.
For an arbitrary energy datum $\mathbf Z^0\in\mathcal H$, we say
that $g_z\in L^2(0,T)$ drives the system to zero at time $T$ if, for every
$\mathbf P^T\in\operatorname{span}\mathcal B_{\alpha,\beta}$,
\begin{equation}\label{eq:terminal-heat-tests}
  \langle\mathcal K\mathbf Z^0,S(T)\mathbf P^T\rangle_{\mathcal H}
  =\int_0^T g_z(t)\overline{r_x(1,t)}\,dt,
\end{equation}
where $r(\cdot,t)$ is the heat component of $S(T-t)\mathbf P^T$.
Both sides are defined for every energy datum and every finite spectral test.

		\begin{theorem}\label{thm-1-5}
			Let $\alpha,\beta\in[0,1)$ and consider \eqref{1.1} with $g_\xi=0$.
			\begin{enumerate}
				\item[\textup{(i)}]
				For every $T>0$ and $s\geq0$,
				\[
				\sup_{\mathbf X_0\in{\operatorname{span}\mathcal B_{\alpha,\beta}}\setminus\{0\}}
				\frac{\|\mathbf X(T)\|_{\mathcal H}}
				{\|\partial_xw(1,\cdot)\|_{H^s(0,T)}}=+\infty,
				\]
				where $\mathbf X=(u,v,w)$ is the solution of \eqref{1.11+}
				with initial datum $\mathbf X_0$ and 	$\mathcal B_{\alpha,\beta}$ is  the Riesz basis of $\mathcal H$ constructed in Theorem \ref{thm-1-1+thm-4-2}.
				\item[\textup{(ii)}]
	Let $T>T_\beta$ and $\mathbf Z^0\in\mathcal H$. There exists a control
	$g_z\in L^2(0,T)$ that drives $\mathbf Z^0$ to zero in the
	sense of \eqref{eq:terminal-heat-tests} if and only if
	$\mathbf Z^0\in\mathbb H^{(p)}$.
	Hence $\mathcal H\cap\mathbb H^{(p)}$ is the largest subspace of energy
	data that is null controllable from the heat endpoint in time $T$.
			\end{enumerate}
		\end{theorem}

\begingroup
\begin{corollary}[Criterion in the coefficients of the initial state]\label{cor:physical-heat-data}
Let $T>T_\beta$ and $\mathbf Z^0\in\mathcal H$. Denote by $d_k$ its
coefficient along $\Phi_k^h$ in the basis $\mathcal B_{\alpha,\beta}$.
An $L^2(0,T)$ control at the heat endpoint drives $\mathbf Z^0$ to zero
in the sense of \eqref{eq:terminal-heat-tests} if and only if
\begin{equation}\label{eq:physical-heat-weight}
  \sum_{|k|\ge K_1}|k|^{\gamma_{\alpha,\beta}-1/2}
  \exp\!\left(\frac{2\sqrt{(2-\beta)\pi |k|}}{2-\alpha}\right)|d_k|^2<\infty .
\end{equation}
\end{corollary}
\begin{proof}
Since $\mathcal A^*\mathcal K=\mathcal K\mathcal A$ and
$\lambda_{-k}=\overline{\lambda_k}$, simplicity and
Corollary~\ref{thm-4-4} give
$\mathcal K\Phi_k^h=c_k(\Phi_{-k}^h)^\sharp$ for $|k|\ge K_1$.
The isometry of $\mathcal K$ and the Riesz bounds for both bases give
$|c_k|\asymp1$. The intertwining identity maps each remaining root
space into the adjoint root space at its own eigenvalue. Thus the
coefficient of $\mathcal K\mathbf Z^0$ along $(\Phi_{-k}^h)^\sharp$
is $c_kd_k$. The weight in \eqref{norm-Ya} is even in $k$, and the
parabolic condition holds for every energy datum. The conclusion
follows from Theorem~\ref{thm-1-5}\textup{(ii)}.
\end{proof}
\endgroup

\section{Spectral analysis of the operator \texorpdfstring{$\mathcal A$}{A}}\label{sec:spectral-analysis}
\setcounter{equation}{0}
Two features of the spectrum enter the control problem. The
spacing of the wave frequencies determines the time scale of observation,
while the size of the boundary trace of each mode determines how strongly
that mode is observed at either endpoint. We derive both from the
transmission conditions, for fixed $\alpha,\beta\in[0,1)$.

\subsection{The transmission problem and its eigenvectors}

	For $\alpha\in[0,1)$ and $\lambda\in\mathbb C\setminus\{0\}$, set
	$z(x)=\frac{2i\sqrt{\lambda}}{2-\alpha}x^{(2-\alpha)/2}$ with a fixed choice of $\sqrt{\lambda}$.
	The substitution $w(x)=x^{(1-\alpha)/2}y(z(x))$ reduces
	$(x^\alpha w_x)_x=\lambda w$ on $(0,1)$ to Bessel's equation of order $\nu_\alpha$
	as in~\cite{GueyeSicon2014,Cannarsa_MCRF2017}. Since $0<\nu_\alpha\leq1/2$,
	the general solution is
	\begin{equation}\label{2.9}
		w(x)=x^{(1-\alpha)/2}
		[C_+J_{\nu_\alpha}(z(x))+C_-J_{-\nu_\alpha}(z(x))].
	\end{equation}
	For $\lambda=0$, we have $w(x)=C_1+C_2x^{1-\alpha}$.

The same substitution after reflection applies on the wave
interval, with Bessel order $\nu_\beta$. Imposing the exterior Dirichlet
conditions and matching the velocity and the flux at $x=0$ gives the
following characteristic equation~\cite{hanyuzuazua2025}.

	\begingroup
	\setlength{\abovedisplayskip}{4pt plus 1pt minus 1pt}
	\setlength{\belowdisplayskip}{4pt plus 1pt minus 1pt}
	\setlength{\abovedisplayshortskip}{2pt}
	\setlength{\belowdisplayshortskip}{4pt}
	
	\begin{proposition}[\cite{hanyuzuazua2025}]\label{pro-2-1}
		Fix $\alpha,\beta\in[0,1)$ and set
		$\nu_\alpha:=\frac{1-\alpha}{2-\alpha}$,
		$\nu_\beta:=\frac{1-\beta}{2-\beta}$.
		{Let $J_\nu$ denote the Bessel function of the first kind of order $\nu$.}
		Then the point spectrum of $\mathcal A$ can be described by
		\begin{equation}\label{pointapecturmA1}
			\sigma_p(\mathcal A)
			={\{\lambda\in\mathbb C:\operatorname{Re}\lambda<0,\ F(\lambda)=0\}},
		\end{equation}
		where
		\begin{align*}
			F(\lambda)
			&=(1-\alpha)c_{\nu_\alpha,0}^{+}c_{\nu_\beta,0}^{-}
			\lambda
			(\frac{2i\sqrt\lambda}{2-\alpha})^{\nu_\alpha}
			(\frac{2i\lambda}{2-\beta})^{-\nu_\beta}
			J_{-\nu_\alpha}\!(\frac{2i\sqrt\lambda}{2-\alpha})
			J_{\nu_\beta}\!(\frac{2i\lambda}{2-\beta})\\
			&\quad+(1-\beta)c_{\nu_\alpha,0}^{-}c_{\nu_\beta,0}^{+}
			(\frac{2i\sqrt\lambda}{2-\alpha})^{-\nu_\alpha}
			(\frac{2i\lambda}{2-\beta})^{\nu_\beta}
			J_{\nu_\alpha}\!(\frac{2i\sqrt\lambda}{2-\alpha})
			J_{-\nu_\beta}\!(\frac{2i\lambda}{2-\beta}),
		\end{align*}
		and
		$c_{\nu_\alpha,0}^{\pm}
		:=\frac{1}{\Gamma(1\pm\nu_\alpha)2^{\pm\nu_\alpha}}$,
		$c_{\nu_\beta,0}^{\pm}
		:=\frac{1}{\Gamma(1\pm\nu_\beta)2^{\pm\nu_\beta}}$.
	\end{proposition}
\endgroup

\begin{proposition}\label{pro-3-0}

Any eigenvector associated with $\lambda\in\sigma_p(\mathcal A)$
		is of the form
		$\mathbf X_\lambda=c\big(u_\lambda(\cdot),\allowbreak v_\lambda(\cdot),\allowbreak
		w_\lambda(\cdot)\big)$, $c\in\mathbb C\setminus\{0\}$,
		where $u_\lambda,v_\lambda$ are defined on $(-1,0)$ and
		$w_\lambda$ on $(0,1)$ by
		\begin{equation}\label{eigenvector+}
			\begin{cases}
			\begin{array}{l}
				u_\lambda(x)
				:=(-x)^{\frac{1-\beta}{2}}
				[
				J_{\nu_\beta}\!(
				\frac{2i\lambda}{2-\beta}
				(-x)^{\frac{2-\beta}{2}}
				)
				+C_1(\lambda)J_{-\nu_\beta}\!(
				\frac{2i\lambda}{2-\beta}
				(-x)^{\frac{2-\beta}{2}}
				)
				],\\
				v_\lambda(x)
				:=\lambda u_\lambda(x),\\
				w_\lambda(x)
				:=x^{\frac{1-\alpha}{2}}
				[
				C_2(\lambda)J_{\nu_\alpha}\!(
				\frac{2i\sqrt\lambda}{2-\alpha}
				x^{\frac{2-\alpha}{2}}
				)
				+C_3(\lambda)J_{-\nu_\alpha}\!(
				\frac{2i\sqrt\lambda}{2-\alpha}
				x^{\frac{2-\alpha}{2}}
				)
				],
			\end{array}
			\end{cases}
		\end{equation}
		with $w_\lambda(1)=0$ and
		$C_1(\lambda):=-\frac{
			J_{\nu_\beta}\!(\frac{2i\lambda}{2-\beta})
		}{
			J_{-\nu_\beta}\!(\frac{2i\lambda}{2-\beta})
		},$ as well as
		$$
		C_2(\lambda):=-\frac{
			(1-\beta)c_{\nu_\beta,0}^{+}
			(\frac{2i\lambda}{2-\beta})^{\nu_\beta}
		}{
			(1-\alpha)c_{\nu_\alpha,0}^{+}
			(\frac{2i\sqrt\lambda}{2-\alpha})^{\nu_\alpha}
		},\
		C_3(\lambda):=\frac{
			\lambda c_{\nu_\beta,0}^{-}
			(\frac{2i\lambda}{2-\beta})^{-\nu_\beta}
		}{
			c_{\nu_\alpha,0}^{-}
			(\frac{2i\sqrt\lambda}{2-\alpha})^{-\nu_\alpha}
		}C_1(\lambda).
		$$
\par
\end{proposition}

Appendix~\ref{app:eigenvector-formulas} derives the eigenvector formulas,
which yield the following trace identities for every mode, including
those at low frequency.

	\begin{lemma}\label{lem-boundary-traces}
		Let $\alpha,\beta\in[0,1)$, and recall that
		$\nu_\alpha=\frac{1-\alpha}{2-\alpha}$ and
		$\nu_\beta=\frac{1-\beta}{2-\beta}$.
		Let $(u_\lambda,v_\lambda,w_\lambda)$ be the eigenvector
		given in Proposition~\ref{pro-3-0}.
		Then, for every $\lambda\in\sigma(\mathcal A)$,
		$\partial_xw_\lambda(1)\neq0$ and
		$\partial_xu_\lambda(-1)\neq0$.
		Moreover,
		\begin{equation}\label{general-boundary-derivatives}
			\partial_xw_\lambda(1)
			=
			-\frac{(2-\alpha)\sin(\pi\nu_\alpha)}
			{\pi J_{\nu_\alpha}\!(
				\frac{2i\sqrt{\lambda}}{2-\alpha})}
			C_3(\lambda),\quad
			\partial_xu_\lambda(-1)
			=
			-\frac{(2-\beta)\sin(\pi\nu_\beta)}
			{\pi J_{-\nu_\beta}\!(
				\frac{2i\lambda}{2-\beta})}.
		\end{equation}
		Here $C_3(\lambda)$ is defined in
		Proposition~\ref{pro-3-0}, and both denominators are
		nonzero for every $\lambda\in\sigma(\mathcal A)$.
	\end{lemma}

Indeed, $2i\lambda/(2-\beta)$ is nonreal, so neither of the
wave Bessel factors vanishes there and $C_3(\lambda)\ne0$. At the
heat endpoint, $w_\lambda(1)=0$ would force $J_{\nu_\alpha}$ and
$J_{-\nu_\alpha}$ to vanish at the same nonzero argument if the first
denominator in~\eqref{general-boundary-derivatives} vanished. Their
Wronskian excludes this. Evaluating the derivatives at the two
endpoints then gives~\eqref{general-boundary-derivatives}, as detailed
in Appendix~\ref{app:eigenvector-formulas}.

\subsection{The two spectral branches and the wave travel time}\label{subsec:spectral-branches}

	{Throughout this subsection, $\alpha,\beta\in[0,1)$ are fixed. Recall
	$
	\gamma_{\alpha,\beta}
	=1-2\nu_\beta+\nu_\alpha
	=\frac{2(1-\alpha)+\beta}{(2-\alpha)(2-\beta)}>0.
	$}

Let $j_{\nu,n}$ denote the $n$th positive zero of
$J_\nu$. The parabolic eigenvalues lie near the negative squares of the
uncoupled heat frequencies. The hyperbolic eigenvalues lie near the
imaginary wave frequencies and approach the imaginary axis. The first
correction in each expansion records the effect of transmission.

	\begingroup
	\setlength{\abovedisplayskip}{4pt plus 1pt minus 1pt}
	\setlength{\belowdisplayskip}{4pt plus 1pt minus 1pt}
	\setlength{\abovedisplayshortskip}{2pt}
	\setlength{\belowdisplayshortskip}{4pt}
	\setlength{\jot}{2pt}
	
	\begin{proposition}\label{pro-2.4}
		
		For fixed $\alpha,\beta\in[0,1)$, write $j_{-\nu_\alpha,n}$
		for the $n$-th positive zero of $J_{-\nu_\alpha}$.
		There exist $N\in\mathbb N$ and positive real numbers
		$\omega_n$, $n\geq N$, such that
		$\mu_n:=-\omega_n^2\in\sigma_p(\mathcal A)\cap(-\infty,0)$.
		Moreover, as $n\to+\infty$, the following expansions hold:
		{
		\begin{equation}\label{parabolic2}
			\begin{aligned}
				&\omega_n=\frac{2-\alpha}{2}
				[
				j_{-\nu_\alpha,n}
				-B_{\alpha,\beta}\sin(\pi\nu_\alpha)
				j_{-\nu_\alpha,n}^{-2\gamma_{\alpha,\beta}}
				+O(n^{-\rho_p})
				],\\
				&\mu_n=-(\frac{2-\alpha}{2}j_{-\nu_\alpha,n})^2
				+\frac{(2-\alpha)^2}{2}B_{\alpha,\beta}
				\sin(\pi\nu_\alpha)j_{-\nu_\alpha,n}^{1-2\gamma_{\alpha,\beta}}
				+o(n^{1-2\gamma_{\alpha,\beta}}).
			\end{aligned}
		\end{equation}
		}
		Here $\rho_p:=\min\{4\gamma_{\alpha,\beta},1+2\gamma_{\alpha,\beta}\}>2\gamma_{\alpha,\beta}$ and
		$B_{\alpha,\beta}:=C_{\alpha,\beta}(\frac{2}{2-\alpha})^{2\gamma_{\alpha,\beta}}>0${, where
		$C_{\alpha,\beta}:=\frac{(1-\beta)c_{\nu_\alpha,0}^{-}c_{\nu_\beta,0}^{+}}
		{(1-\alpha)c_{\nu_\alpha,0}^{+}c_{\nu_\beta,0}^{-}}
		(\frac{2}{2-\alpha})^{-2\nu_\alpha}
		(\frac{2}{2-\beta})^{2\nu_\beta}$.}
	\end{proposition}
\endgroup

	\begingroup
	\setlength{\abovedisplayskip}{4pt plus 1pt minus 1pt}
	\setlength{\belowdisplayskip}{4pt plus 1pt minus 1pt}
	\setlength{\abovedisplayshortskip}{2pt}
	\setlength{\belowdisplayshortskip}{4pt}
	
	\begin{proposition}\label{pro-2-2}
		
		Fix $\alpha,\beta\in[0,1)$ and denote by $j_{\nu_\beta,k}$
		the $k$-th positive zero of $J_{\nu_\beta}$.
		There is a family of eigenvalues $\lambda_k\in\sigma_p(\mathcal A)$,
		defined for all sufficiently large $|k|$ and satisfying
		$\lambda_{-k}=\overline{\lambda_k}$, such that, as $|k|\to\infty$,
		\begin{equation}\label{hyperbolic}
			\begin{aligned}
				\lambda_k
				&=-i\operatorname{sgn}(k)
				[
				\frac{2-\beta}{2}j_{\nu_\beta,|k|}
				+A_{\alpha,\beta}\sin(\nu_\alpha\pi/2)|k|^{-\gamma_{\alpha,\beta}}
				]\\
				&\quad-A_{\alpha,\beta}\cos(\nu_\alpha\pi/2)|k|^{-\gamma_{\alpha,\beta}}
				+O(|k|^{-\rho_h}).
			\end{aligned}
		\end{equation}
		Here $\rho_h:=\min\{2\gamma_{\alpha,\beta},1+\gamma_{\alpha,\beta}\}
		>\gamma_{\alpha,\beta}$ and
		\[
		A_{\alpha,\beta}:=C_{\alpha,\beta}(\frac{2}{2-\beta})^{\gamma_{\alpha,\beta}-1}
		\sin(\pi\nu_\beta)\pi^{-\gamma_{\alpha,\beta}}>0 .
		\]
	\end{proposition}
	\endgroup

To see how these corrections arise, write a parabolic
eigenvalue as $-\omega^2$. Near $2\omega/(2-\alpha)=j_{-\nu_\alpha,n}$,
the characteristic equation balances $J_{-\nu_\alpha}$ against a
multiple of $J_{\nu_\alpha}$ of order $n^{-2\gamma_{\alpha,\beta}}$.
The zero is simple, and the ratio of the second Bessel factor to the
derivative of the first stays bounded. 
Rouch\'e's theorem gives exactly one zero $\omega_n$ in a disk of radius proportional to $n^{-2\gamma_{\alpha,\beta}}$ centered at $\frac{2-\alpha}{2}j_{-\nu_\alpha,n}$. Conjugation symmetry makes $\omega_n$ real, and Taylor expansion gives the first correction in~\eqref{parabolic2}. Expansion at
$j_{\nu_\beta,|k|}$ gives the hyperbolic correction of order
$|k|^{-\gamma_{\alpha,\beta}}$. Appendix~\ref{app:branch-eigenvalues}
gives the two proofs, including the leading constants and remainders.

In particular, $\mu_n\sim-[(2-\alpha)\pi n/2]^2$.
Writing $d_\beta=(2-\beta)\pi/2$, the zero asymptotics in
Lemma~\ref{lem-2-0} and~\eqref{hyperbolic} give
$i\lambda_k/d_\beta=k+\operatorname{sgn}(k)(\nu_\beta/2-1/4)+o(1)$
as $|k|\to\infty$.
The limiting gap $d_\beta$ gives $2\pi/d_\beta=4/(2-\beta)=T_\beta$,
the wave round-trip time. The phase shift in this formula is also used
in the moment argument at $T=T_\beta$ in
Section~\ref{subsec-minimal-control-time}.

\subsection{Boundary observations of the two branches}

The next two lemmas give the full trace and energy
asymptotics for the eigenvectors in~\eqref{eigenvector+}, before the
normalizations in Table~\ref{tab:spectral-traces}. The proofs in
Appendix~\ref{app:branch-traces} also give the coefficient and interface
estimates used to construct the Riesz basis in
Section~\ref{sec:riesz-basis}.

\begingroup
	\setlength{\abovedisplayskip}{4pt}
	\setlength{\belowdisplayskip}{4pt}
	\setlength{\abovedisplayshortskip}{2pt}
	\setlength{\belowdisplayshortskip}{2pt}
	\setlength{\jot}{0pt}
	\begin{lemma}\label{lem-2-4}
		For $\alpha,\beta\in[0,1)$, let
		$(u_{\mu_n},v_{\mu_n},w_{\mu_n})$ be the eigenvector in
		\eqref{eigenvector+} associated with the parabolic-type branch
		$\mu_n=-\omega_n^2$ in \eqref{parabolic2}, where
		$\omega_n\sim\frac{(2-\alpha)\pi}{2}n$.
		Then, as $n\to\infty$,
		{
		\begin{equation}\label{estimate-para-boundary}
			\begin{cases}
				|\partial_xw_{\mu_n}(1)|
				=B_{\alpha,\beta}^{(p)}\sqrt{\tfrac{2-\alpha}{\pi}}\,
				\omega_n^{\gamma_{\alpha,\beta}+3/2}(1+O(n^{-\tau})),\\[-1pt]
				|\partial_xu_{\mu_n}(-1)|
				=2\sin(\pi\nu_\beta)\sqrt{\tfrac{2-\beta}{\pi}}\,
				\omega_n e^{-\frac{2\omega_n^2}{2-\beta}}(1+O(n^{-2})),
			\end{cases}
		\end{equation}
		}
		and, for some $c>0$,
		{
		\begin{equation}\label{estimate-para}
			\begin{cases}
				\|u_{\mu_n}\|_{H_{\beta,0}^1(-1,0)}
				=\sqrt{A_\beta^{(p)}}+O(e^{-cn^2}),\\[-1pt]
				\|v_{\mu_n}\|_{L^2(-1,0)}
				=\sqrt{(1-\beta)A_\beta^{(p)}}+O(e^{-cn^2}),\\[-1pt]
				\|w_{\mu_n}\|_{L^2(0,1)}
				=\tfrac{B_{\alpha,\beta}^{(p)}}{\sqrt\pi}\,
				\omega_n^{\gamma_{\alpha,\beta}+1/2}(1+O(n^{-\tau})),
			\end{cases}
		\end{equation}
		}
		where $\tau:=\min\{2\gamma_{\alpha,\beta},1\}$, $A_\beta^{(p)}:=\frac{1-\beta}{2-\beta}\allowbreak
		c_{\nu_\beta,0}^{+}\allowbreak c_{\nu_\beta,0}^{-}>0$,
		$B_{\alpha,\beta}^{(p)}:=
		\frac{c_{\nu_\beta,0}^{-}}{c_{\nu_\alpha,0}^{-}}\allowbreak
		(\frac{2}{2-\beta})^{-\nu_\beta}\allowbreak
		(\frac{2}{2-\alpha})^{\nu_\alpha}>0$, and
		$\gamma_{\alpha,\beta}=1-2\nu_\beta+\nu_\alpha$.
	\end{lemma}
\endgroup

	\begingroup
	\setlength{\abovedisplayskip}{5pt plus 1pt minus 1pt}
	\setlength{\belowdisplayskip}{5pt plus 1pt minus 1pt}
	\setlength{\abovedisplayshortskip}{2pt}
	\setlength{\belowdisplayshortskip}{4pt}
	
	\begin{lemma}\label{l-3-4}
		\setlength{\abovedisplayskip}{4pt}
		\setlength{\belowdisplayskip}{4pt}
		\setlength{\abovedisplayshortskip}{2pt}
		\setlength{\belowdisplayshortskip}{2pt}
		\setlength{\jot}{0pt}
		{For $k\in\mathbb Z^*:=\mathbb Z\setminus\{0\}$ with $|k|$ sufficiently large,
		let $\lambda_k$ be the hyperbolic eigenvalue given by \eqref{hyperbolic} and
		$(u_{\lambda_k},v_{\lambda_k},w_{\lambda_k})$ the corresponding eigenvector
		in \eqref{eigenvector+}.} Then, as $|k|\to\infty$,
		\begin{equation}\label{estimate-hyp-boundary}
			\begin{cases}
			\begin{aligned}
				&|\partial_xw_{\lambda_k}(1)|
				=B_{\alpha,\beta}^{(h)}|k|^{\frac14+\nu_\beta-\frac{\nu_\alpha}{2}}
				e^{-\frac{\sqrt{(2-\beta)\pi|k|}}{2-\alpha}}
				(1+O(|k|^{-1/2})),\\
				&|\partial_xu_{\lambda_k}(-1)|
				=\tfrac{2-\beta}{\sqrt2}\,|k|^{1/2}
				+O(|k|^{1/2-\eta}),
			\end{aligned}
			\end{cases}
		\end{equation}
		where $B_{\alpha,\beta}^{(h)}:=
		\frac{2(1-\beta)c_{\nu_\beta,0}^{+}\sin(\pi\nu_\alpha)}
		{(1-\alpha)c_{\nu_\alpha,0}^{+}}
		\sqrt{\frac{2-\alpha}{\pi}}\allowbreak
		(\frac{2-\alpha}{2})^{\nu_\alpha}
		\pi^{\nu_\beta}\allowbreak
		(\frac{(2-\beta)\pi}{2})^{\frac14-\frac{\nu_\alpha}{2}}>0$.
		Moreover,
		{
		\begin{equation}\label{estimate-hyp+}
			\begin{cases}
				\|u_{\lambda_k}\|_{H_{\beta,0}^{1}(-1,0)}
				=|k|^{1/2}\bigl(\sqrt{\tfrac{2-\beta}{2}}+O(|k|^{-\eta})\bigr),\\[-1pt]
				\|v_{\lambda_k}\|_{L^2(-1,0)}
				=|k|^{1/2}\bigl(\sqrt{\tfrac{2-\beta}{2}}+O(|k|^{-\eta})\bigr),\\[-1pt]
				\|w_{\lambda_k}\|_{L^2(0,1)}
				=|k|^{-\gamma_{\alpha,\beta}/2}
				\bigl(\sqrt{A_{\alpha,\beta}^{(h)}}+o(1)\bigr),
			\end{cases}
		\end{equation}
		}
		where $A_{\alpha,\beta}^{(h)}:=
		\frac{2(1-\beta)c_{\nu_\beta,0}^{+}c_{\nu_\beta,0}^{-}A_{\alpha,\beta}}
		{(2-\beta)\sin(\pi\nu_\beta)}\allowbreak
		\sin\frac{\nu_\alpha\pi}{2}>0$,
		$\gamma_{\alpha,\beta}=1-2\nu_\beta+\nu_\alpha$,
		$\eta:=\min\{\gamma_{\alpha,\beta},1\}$, and $A_{\alpha,\beta}>0$ is the
		constant appearing in \eqref{hyperbolic}.
	\end{lemma}
\endgroup

\section{Riesz basis property}\label{sec:riesz-basis}
	\setcounter{equation}{0}
	
	Throughout this section, $\alpha,\beta\in[0,1)$ are fixed.
	We follow the spectral construction of \cite{zhangxu1}, using the eigenvectors and asymptotic
	estimates established in Section~\ref{sec:spectral-analysis}.  The uniform Bessel estimates below
	allow us to apply the Paley--Wiener perturbation theorem to both
	spectral branches.
	
	The following theorem gives a more precise formulation of
	assertion \textup{(i)} of Theorem~\ref{thm-1-1+thm-4-2}.
	The normalizations of $\Psi_n^p$ and $\Phi_k^h$ will be specified in Propositions~\ref{pro-4-1} and~\ref{pro-4-2}.
	
	\begin{theorem}\label{thm-4-2}
		Let $\alpha,\beta\in[0,1)$. There exist sufficiently large
		$N_1,K_1\in\mathbb N$, finitely many distinct eigenvalues
		$\eta_1,\ldots,\eta_{n_0}$, and associated Jordan chains
		$\{Y_{j,\ell}\}_{\ell=0}^{m_j-1}$ such that
		\[
		\mathcal B_{\alpha,\beta}
		:=\{Y_{j,\ell}:1\leq j\leq n_0,\ 0\leq\ell<m_j\}
		\cup\{\Psi_n^p\}_{n\geq N_1}
		\cup\{\Phi_k^h\}_{|k|\geq K_1}
		\]
		is a Riesz basis of $\mathcal H$.
		The retained high-frequency eigenvalues are pairwise distinct
		and algebraically simple, and
		\[
		\sigma(\mathcal A)
		=\{\eta_j:1\leq j\leq n_0\}
		\cup\{\mu_n:n\geq N_1\}
		\cup\{\lambda_k:|k|\geq K_1\},
		\]
		with the three sets disjoint. Here $m_j$ is the algebraic
		multiplicity of $\eta_j$, and
		$\mathcal AY_{j,0}=\eta_jY_{j,0}$,
		$\mathcal AY_{j,\ell}=\eta_jY_{j,\ell}+Y_{j,\ell-1}$
		for $1\leq\ell<m_j$.
	\end{theorem}

We compare the coupled eigenvectors with the orthonormal modes of
the uncoupled heat and wave equations. When $\gamma_{\alpha,\beta}$ is small,
the available estimates on individual eigenvectors need not give the summability
required by Bari's theorem. A uniform bound on the Gram matrices of the perturbed
Bessel functions controls linear combinations of the errors. Above a sufficiently
high frequency the corresponding perturbation has operator norm less than one.
The Paley--Wiener theorem then gives a Riesz basis for a subspace of finite
codimension, and the remaining spectral subspaces supply the missing Jordan chains.

\subsection{Reference modes and the perturbation criterion}

	In this section, we use $c_{00}(I)$ for the finitely supported scalar sequences
	on an index set $I$. All sequence estimates are first proved on
	$c_{00}(I)$ and then extended to $\ell^2(I)$ by density.
	We recall the following Paley--Wiener perturbation theorem, which will be used in the Riesz basis construction.
	
	\begin{lemma}[{\cite[Theorem~15.1.1]{Christensen2003}}]
		\label{lem:Paley-Wiener}
		Let $\{x_n\}_{n\in I}$ be a Riesz basis of a Hilbert space
		with Riesz bounds $A,B>0$ for the squared norm. If $\{y_n\}_{n\in I}$ satisfies
		\[
		\|\sum_{n\in I}c_n(y_n-x_n)\|
		\leq q(\sum_{n\in I}|c_n|^2)^{1/2},
		\qquad c\in c_{00}(I),\quad q<\sqrt A,
		\]
		then $\{y_n\}_{n\in I}$ is a Riesz basis with bounds
		$(\sqrt A-q)^2$ and $(\sqrt B+q)^2$.
		In particular, $q<1$ suffices when the reference basis is
		orthonormal.
	\end{lemma}

	\noindent\textit{Heat reference modes.} Take
	$		E_{\alpha,n}^{0}(x)
	:=\frac{x^{\frac{1-\alpha}{2}}
		J_{-\nu_\alpha}\!(j_{-\nu_\alpha,n}
		x^{\frac{2-\alpha}{2}})}
	{\sqrt{\frac1{2-\alpha}}\,
		|J'_{-\nu_\alpha}(j_{-\nu_\alpha,n})|},
	\quad n\geq1.
	$
	This normalized eigenfunction satisfies
	{
	\[
	\begin{cases}
		-\partial_x\!(x^\alpha\partial_x \mathbf{w})
		=(\frac{2-\alpha}{2}j_{-\nu_\alpha,n})^2\mathbf{w},\qquad x\in(0,1),\\
		(x^\alpha\partial_x\mathbf{w})(0^+)=0,\qquad \mathbf{w}(1)=0.
	\end{cases}
	\]
	}
	See \cite{Cannarsa_MCRF2017,Kamke1948,Lebedev1972Bessel}.
	Define
	\begin{equation}\label{Psi^0}
		\Psi_{\alpha,n}^{0}:=(0,0,E_{\alpha,n}^{0}),\qquad n\geq1.
	\end{equation}
	The family $\{\Psi_{\alpha,n}^{0}\}_{n\geq1}$ is an orthonormal basis of
	$\{0\}\times\{0\}\times L^2(0,1)$.
	
	\noindent\textit{Wave reference modes.} Set
	$
	\sigma_k:=
	\begin{cases}
		-i\operatorname{sgn}(k)\dfrac{2-\beta}{2}
		j_{\nu_\beta,|k|},& k\in\mathbb Z^*,\\[2pt]
		0,& k=0
	\end{cases}
	$.
	Using the notation $\Phi_{\beta,k}^{0}$ for the reference
	wave vectors, we define
	\begin{equation*}
		\Phi_{\beta,k}^{0}:=(G_{\beta,k}^{0},H_{\beta,k}^{0},0),
		\qquad k\in\mathbb Z,
	\end{equation*}
	where, for $x\in(-1,0)$,
	\begin{equation}\label{GkHk}
		G_{\beta,k}^{0}(x):=
		\begin{cases}
			\dfrac{(-x)^{\frac{1-\beta}{2}}
				J_{\nu_\beta}\!(j_{\nu_\beta,|k|}
				(-x)^{\frac{2-\beta}{2}})}
			{\sqrt{\frac{2-\beta}{2}}\,
				j_{\nu_\beta,|k|}|J'_{\nu_\beta}(j_{\nu_\beta,|k|})|},
			&k\in\mathbb Z^*,\\[4pt]
			\dfrac{1-(-x)^{1-\beta}}{\sqrt{1-\beta}},&k=0,
		\end{cases}
	\end{equation}and $H_{\beta,k}^{0}(x):=\sigma_kG_{\beta,k}^{0}(x).$
	Note that for $k\neq0$, the scalar modes $G_{\beta,k}^{0}$ satisfy
	\[
	\begin{cases}
	\begin{aligned}
		&\partial_x\!((-x)^\beta\partial_x\mathbf{u})
		=\sigma_k^2\mathbf{u},&x\in(-1,0),\\
		&\mathbf{u}(-1)=\mathbf{u}(0)=0.
	\end{aligned}
	\end{cases}
	\]

	\begin{lemma}\label{l-4-1}
		The family $\{\Phi_{\beta,k}^{0}\}_{k\in\mathbb Z}$
		is an orthonormal basis of
		$H_{\beta,0}^{1}(-1,0)\times L^2(-1,0)\times\{0\}$.
		Consequently,
		$\{\Psi_{\alpha,n}^{0}\}_{n\geq1}
		\cup\{\Phi_{\beta,k}^{0}\}_{k\in\mathbb Z}$
		is an orthonormal basis of $\mathcal H$.
	\end{lemma}

The wave modes with $k\ne0$ have zero displacement at the
interface. The extra mode $\Phi_{\beta,0}^{0}$ has constant weighted flux and
satisfies $G_{\beta,0}^{0}(0)=1/\sqrt{1-\beta}$. Subtracting
$\sqrt{1-\beta}\,u(0)\Phi_{\beta,0}^{0}$ from $(u,v,0)$ therefore leaves a state
with zero interface displacement. The full orthonormality and completeness
argument is given in Appendix~\ref{app:riesz-gram}.

\subsection{Uniform Bessel estimates and comparison of the two branches}

	The following estimate applies to both spectral branches and allows
	complex perturbations of the Bessel zeros.
	\begin{lemma}\label{lem-4-2}
		Fix $\alpha,\beta\in[0,1)$, $\rho>-1$, and a complex sequence
		$(\delta_n)$ with $\delta_n\to0$. For all sufficiently large $n$,
		$x\in(0,1)$ and $\theta\in[0,1]$, define
		{
		\[
		\begin{aligned}
			&\mathbf{A}^\theta_{\rho,n}(x):=x^{(1-\alpha)/2}
			J_\rho(s_n^\theta x^{(2-\alpha)/2}),\quad
			s_n^\theta:=j_{-\nu_\alpha,n}+\theta\delta_n,\\
			&\mathbf{B}^\theta_{\rho,n}(x):=x^{(1-\beta)/2}
			J_\rho(r_n^\theta x^{(2-\beta)/2}),\quad
			r_n^\theta:=j_{\nu_\beta,n}+\theta\delta_n.
		\end{aligned}
		\]
		}
		There exist $N_0\geq1$ and $C>0$ such that, for every $N\geq N_0$
		and every finitely supported complex sequence $\{c_n\}_{n\geq N}$, for any $0\leq\theta\leq1$,
		\begin{equation}\label{uniform-bessel-synthesis}
			\begin{aligned}
				\|\sum_{n\geq N}c_n\sqrt n\,\mathbf{A}^\theta_{\rho,n}\|_{L^2(0,1)}^2,\ 
				\|\sum_{n\geq N}c_n\sqrt n\,\mathbf{B}^\theta_{\rho,n}\|_{L^2(0,1)}^2\leq C\sum_{n\geq N}|c_n|^2.
			\end{aligned}
		\end{equation}
		The constant is independent of $\theta$, $N$, and the support of the
		sequence. The respective estimates also hold with
		$\sqrt n\,\mathbf{A}^\theta_{\rho,n}$ and
		$\sqrt n\,\mathbf{B}^\theta_{\rho,n}$ replaced by $
		\frac{\mathbf{A}^\theta_{\rho,n}}
		{\sqrt{\frac1{2-\alpha}}\,|J'_{-\nu_\alpha}(j_{-\nu_\alpha,n})|}$ and $
		\frac{\mathbf{B}^\theta_{\rho,n}}
		{\sqrt{\frac1{2-\beta}}\,|J'_{\nu_\beta}(j_{\nu_\beta,n})|}$,
		respectively.
	\end{lemma}

To see why the bound is uniform, write the squared norm of a
finite sum as the quadratic form of its Gram matrix. The diagonal is bounded by
the small- and large-argument estimates for $J_\rho$. Off the diagonal, the
Lommel identity gives the discrete Hilbert kernels $(n-m)^{-1}$ and $(n+m)^{-1}$,
up to bounded diagonal factors and remainders controlled by the Schur test.
The details are in Appendix~\ref{app:riesz-gram}.

The uniform bounds in Lemma~\ref{lem-4-2} are mainly used to
estimate linear combinations of eigenvector errors in
Propositions~\ref{pro-4-1} and~\ref{pro-4-2}.
	We now compare the parabolic eigenvectors with the reference family
	$\{\Psi_{\alpha,n}^{0}\}$ defined in \eqref{Psi^0}.
	
	\begin{proposition}\label{pro-4-1}
		Let $\alpha,\beta\in[0,1)$, and let
		$(u_{\mu_n},v_{\mu_n},w_{\mu_n})$ be the eigenvector in
		\eqref{eigenvector+} associated with the parabolic-type eigenvalue
		$\mu_n=-\omega_n^2$ in~\eqref{parabolic2}, with
		$i\sqrt{\mu_n}=\omega_n>0$.
		For all sufficiently large $n$, define
		\begin{equation}\label{psi_n^p}
			\Psi_n^p:=(U_n^p,V_n^p,W_n^p)
			:=\frac{(u_{\mu_n},v_{\mu_n},w_{\mu_n})}
			{C_3(\mu_n)\sqrt{\frac1{2-\alpha}}\,
				\big|J'_{-\nu_\alpha}(j_{-\nu_\alpha,n})\big|}.
		\end{equation}
		Then there exist $N_1\in\mathbb N$ and $0<\varepsilon_p<1/2$
		such that, for every $\{c_n\}\in c_{00}(\mathbb N_{\geq N_1})$,
		\begin{equation}\label{L2-Riesz}
			\|\sum_{n\geq N_1}c_n
			\bigl(\Psi_n^p-\Psi_{\alpha,n}^{0}\bigr)\|_{\mathcal H}^2
			\leq\varepsilon_p\sum_{n\geq N_1}|c_n|^2.
		\end{equation}
	\end{proposition}

	We now compare the hyperbolic eigenvectors with the weighted
	wave modes in \eqref{GkHk}. By \eqref{hyperbolic} and
	\eqref{C1-hyperbolic-norms}, for $k>0$,
	\[
	\lambda_k=\sigma_k+\epsilon_k,\qquad
	|\epsilon_k|+|C_1(\lambda_k)|
	\leq Ck^{-\gamma_{\alpha,\beta}},
	\]
	where $\sigma_k:=-i\frac{2-\beta}{2}j_{\nu_\beta,k}$ and
	$\lambda_k$ denotes the hyperbolic-type eigenvalue given in
	\eqref{hyperbolic}.

	\begin{proposition}\label{pro-4-2}
		Let $\alpha,\beta\in[0,1)$. For sufficiently large $k>0$, set
		\begin{equation}\label{phi_k^w}
			\Phi_k^h:=(U_k^h,V_k^h,W_k^h)
			:=\frac{(u_{\lambda_k},v_{\lambda_k},w_{\lambda_k})}
			{\sqrt{\frac{2-\beta}{2}}\,
				j_{\nu_\beta,k}|J'_{\nu_\beta}(j_{\nu_\beta,k})|},
			\qquad \Phi_{-k}^h:=\overline{\Phi_k^h}.
		\end{equation}
		Then there exist $K_1\in\mathbb N$ and $0<\varepsilon_h<1/2$
		such that, for every $\{c_k\}\in c_{00}(\{k:|k|\geq K_1\})$,
		\begin{equation}\label{H1-Riesz}
			\|\sum_{|k|\geq K_1}c_k
			(\Phi_k^h-\Phi_{\beta,k}^{0})\|_{\mathcal H}^2
			\leq\varepsilon_h\sum_{|k|\geq K_1}|c_k|^2.
		\end{equation}
	\end{proposition}

With the normalizations $\Psi_n^p$ and $\Phi_k^h$
in~\eqref{psi_n^p} and~\eqref{phi_k^w}, the boundary traces have the
orders shown in Table~\ref{tab:spectral-traces}. The wave modes retain a
trace of order one at the wave endpoint. At the heat endpoint, set
$z_k=2i\sqrt{\lambda_k}/(2-\alpha)$. For these modes,
$|\operatorname{Im} z_k|=
\sqrt{(2-\beta)\pi|k|}/(2-\alpha)+O(|k|^{-1/2})$.
The Bessel function in the denominator
of~\eqref{general-boundary-derivatives} grows as
$e^{|\operatorname{Im}z_k|}$ times an algebraic factor. 
The reciprocal of this Bessel factor gives the exponential decay of the heat-endpoint trace. Taking the reciprocal square of the heat-endpoint trace of $\Phi_k^h$ in Table~\ref{tab:spectral-traces} gives the hyperbolic weight in~\eqref{norm-Ya} up to multiplicative constants.

\begin{table}[H]
\centering
\caption{Orders of the absolute Neumann traces of the normalized
high-frequency modes. Each entry is understood up to two positive
constants independent of the mode index.}
\label{tab:spectral-traces}
{\renewcommand{\arraystretch}{1.2}
\begin{tabular}{@{}lcc@{}}
\hline
Mode & Wave endpoint $x=-1$ & Heat endpoint $x=1$\\
\hline
Parabolic $\Psi_n^p$ &
$n^{1/2-\gamma_{\alpha,\beta}}e^{2\mu_n/(2-\beta)}$ & $n$\\
Hyperbolic $\Phi_k^h$ & $1$ &
$|k|^{1/4-\gamma_{\alpha,\beta}/2}
e^{-\sqrt{(2-\beta)\pi|k|}/(2-\alpha)}$\\
\hline
\end{tabular}}
\end{table}

\begin{remark}
On the parabolic branch the shift of the Bessel zero and the
coefficient ratio $C_2(\mu_n)/C_3(\mu_n)$ are both $O(n^{-2\gamma_{\alpha,\beta}})$.
Applying \eqref{uniform-bessel-synthesis} along the segment from the reference
zero to the shifted argument controls the sum of heat-component errors.
The normalized wave components are square summable, so
Cauchy--Schwarz yields \eqref{new-4.10}.
Appendix~\ref{app:riesz-parabolic} gives the proof of
Proposition~\ref{pro-4-1}.
\end{remark}

\begin{remark}
On the hyperbolic branch the same Gramian bound controls
both the displacement and the velocity errors. Indeed,
$V_k^h-H_{\beta,k}^{0}=\lambda_k(U_k^h-G_{\beta,k}^{0})
+(\lambda_k-\sigma_k)G_{\beta,k}^{0}$.
In the first term, the factor $\lambda_k$ is balanced by the Bessel zero
in the normalization \eqref{phi_k^w}. The shift in the Bessel argument
and the coefficient $C_1(\lambda_k)$ then yield the decay in
\eqref{new-3.37}. Conjugation gives the negative half of the branch.
Appendix~\ref{app:riesz-hyperbolic} proves Proposition~\ref{pro-4-2}.
\end{remark}

\subsection{Completion of the basis and the evolution of its coefficients}

    To complete the high-frequency Riesz family by finitely many
    root vectors, we use the following  lemma.

    \begin{lemma}\label{lem:finite-root-completion}
        Let $A:D(A)\subset H\to H$ be a densely defined closed operator
        on a Hilbert space $H$, with $\rho(A)\neq\varnothing$ and compact
        resolvent. Suppose that $\{\psi_n\}$ is a Riesz basis of
        $M:=\overline{\operatorname{span}}\{\psi_n:n\geq1\}$ and
        $\operatorname{codim}_H M<\infty$. Assume that $A\psi_n=\zeta_n\psi_n$
        for every $n\geq1$, that $\zeta_n\neq\zeta_m$ whenever $n\neq m$,
        and that $|\zeta_n|\to\infty$ as $n\to\infty$.
        Then there exist $N\in\mathbb N$, a finite set
        $\Lambda_0\subset\sigma(A)$ and a finite family $\mathcal F$
        of root vectors associated with $\Lambda_0$ such that 
        \begin{itemize}
        \item[\textup{(i)}]
        The family $\mathcal F\cup\{\psi_n:n\geq N\}$ is a Riesz basis
        of $H$.
        \item[\textup{(ii)}]
        We have $\sigma(A)=\Lambda_0\mathbin{\dot\cup}\{\zeta_n:n\geq N\}$,
        and $\dim\ker\bigl((A-\zeta_n I)^m\bigr)=1$ for all $n\geq N$
        and $m\geq1$.
        \end{itemize}
    \end{lemma}

The proof in Appendix~\ref{app:riesz-completion} applies a
spectral projection of the compact resolvent to isolate the finite-dimensional
root subspaces. We now use the lemma to replace the remaining reference modes
by root vectors of $\mathcal A$.

    \begin{proof}[\bf Proof of Theorem~\ref{thm-4-2}]
		Choose $N_1,K_1$ as in Propositions~\ref{pro-4-1}
		and~\ref{pro-4-2}. We replace $\Psi_{\alpha,n}^{0}$ by $\Psi_n^p$ for $n\geq N_1$
		and $\Phi_{\beta,k}^{0}$ by $\Phi_k^h$ for $|k|\geq K_1$,
		while keeping the low-frequency reference vectors unchanged.
		For arbitrary finitely supported coefficients,
		{
		\[
		\begin{aligned}
			&\Bigl\|\sum_{n\geq N_1}a_n(\Psi_n^p-\Psi_{\alpha,n}^{0})
			+\sum_{|k|\geq K_1}b_k(\Phi_k^h-\Phi_{\beta,k}^{0})\Bigr\|_{\mathcal H}\\
			&\;\leq\sqrt{\varepsilon_p\textstyle\sum_{n\geq N_1}|a_n|^2}
			+\sqrt{\varepsilon_h\textstyle\sum_{|k|\geq K_1}|b_k|^2}
			\leq\sqrt{\varepsilon_p+\varepsilon_h}
			\bigl(\sum_{n\geq N_1}|a_n|^2+\sum_{|k|\geq K_1}|b_k|^2\bigr)^{1/2}.
		\end{aligned}
		\]
		}
		Since $\varepsilon_p+\varepsilon_h<1$, Lemmas
		\ref{lem:Paley-Wiener} and~\ref{l-4-1} show that
		\begin{equation}\label{thm-4-1}
			\{\Psi_{\alpha,n}^{0}:n<N_1\}
			\cup\{\Phi_{\beta,k}^{0}:|k|<K_1\}
			\cup\{\Psi_n^p:n\geq N_1\}
			\cup\{\Phi_k^h:|k|\geq K_1\}
		\end{equation}
		is a Riesz basis of $\mathcal H$.
		Consequently, the tail family
		$\mathcal E_{\alpha}^{\infty}
		:=\{\Psi_n^p:n\geq N_1\}\cup\{\Phi_k^h:|k|\geq K_1\}$
		is a Riesz basis of
		$\mathcal M_{\alpha}:=
		\overline{\operatorname{span}\mathcal E_{\alpha}^{\infty}}$,
		and $\operatorname{codim}_{\mathcal H}\mathcal M_{\alpha}<\infty$.
		
     By Proposition~\ref{pro-1-1}, $\mathcal A$ is densely defined
     and has compact resolvent.
     The asymptotics \eqref{parabolic2} and \eqref{hyperbolic} show
     that the tail eigenvalues are eventually pairwise distinct
     and tend to infinity in modulus, while
     Proposition~\ref{pro-3-0} ensures that each finite root subspace
     admits a single Jordan chain.
     Lemma~\ref{lem:finite-root-completion} therefore yields the
     required Riesz basis and spectral decomposition, together with
     algebraic simplicity of the retained eigenvalues, after
     increasing $N_1,K_1$ if necessary.
    \end{proof}

The expansion in this basis gives the time dependence of each
boundary observation in Section~\ref{sec-observability-control}. Each finite Jordan
chain contributes a polynomial times an exponential.

	\begin{corollary}\label{t-4-2}
		For every $\mathbf X_0\in\mathcal H$, there are unique
		coefficients such that
		$\mathbf X_0=
		\sum_{j=1}^{n_0}\sum_{\ell=0}^{m_j-1}a_{j,\ell}Y_{j,\ell}
		+\sum_{n\geq N_1}a_n\Psi_n^p
		+\sum_{|k|\geq K_1}b_k\Phi_k^h\ \text{in }\mathcal H$,
		and $
		\|\mathbf X_0\|_{\mathcal H}^2\asymp
		\sum_{j=1}^{n_0}\sum_{\ell=0}^{m_j-1}|a_{j,\ell}|^2
		+\sum_{n\geq N_1}|a_n|^2
		+\sum_{|k|\geq K_1}|b_k|^2$.
		The solution $\mathbf X(t)=e^{t\mathcal A}\mathbf X_0$ satisfies
		\begin{equation}\label{solution-expansion}
			\begin{aligned}
				\mathbf X(t)
				={}\sum_{j=1}^{n_0}e^{\eta_jt}
				\sum_{\ell=0}^{m_j-1}a_{j,\ell}
				\sum_{r=0}^{\ell}\frac{t^{\ell-r}}{(\ell-r)!}Y_{j,r}+\sum_{n\geq N_1}a_ne^{\mu_nt}\Psi_n^p
				+\sum_{|k|\geq K_1}b_ke^{\lambda_kt}\Phi_k^h.
			\end{aligned}
		\end{equation}
		The series converges in $\mathcal H$, uniformly on compact
		time intervals in $[0,\infty)$.
	\end{corollary}
	
	\begin{proof}
		The coefficient expansion and norm equivalence follow from
		Theorem~\ref{thm-4-2}. On each finite Jordan chain,
		$e^{t\mathcal A}Y_{j,\ell}
		=e^{\eta_jt}\sum_{r=0}^{\ell}
		\frac{t^{\ell-r}}{(\ell-r)!}Y_{j,r}$,
		while the two tails evolve by multiplication by
		$e^{\mu_nt}$ and $e^{\lambda_kt}$.
		Apply these identities to finite partial sums of the initial
		expansion. The contraction property of $e^{t\mathcal A}$
		allows passage to the limit uniformly on compact time intervals,
		which proves \eqref{solution-expansion}.
	\end{proof}
	
	The following corollary gives assertion \textup{(ii)} of
	Theorem~\ref{thm-1-1+thm-4-2}.
	
	\begin{corollary}\label{thm-4-4}
		The Riesz basis $\mathcal B_{\alpha,\beta}$ has a unique
		canonical biorthogonal Riesz basis $
		\mathcal B_{\alpha,\beta}^{\sharp}
		:=\{Y_{j,\ell}^{\sharp}:1\leq j\leq n_0,\ 0\leq\ell<m_j\}
		\cup\{(\Psi_n^p)^{\sharp}\}_{n\geq N_1}
		\cup\{(\Phi_k^h)^{\sharp}\}_{|k|\geq K_1}$.
		Its elements are root vectors of the weighted adjoint operator
		$\mathcal A^*$ described in Section~\ref{subsec:homogeneous-dynamics}. In particular,
		$\mathcal A^*(\Psi_n^p)^{\sharp}
		=\overline{\mu_n}(\Psi_n^p)^{\sharp},\ 
		\mathcal A^*(\Phi_k^h)^{\sharp}
		=\overline{\lambda_k}(\Phi_k^h)^{\sharp}$,
		and the finite chains satisfy $
		\mathcal A^*Y_{j,\ell}^{\sharp} =\overline{\eta_j}Y_{j,\ell}^{\sharp} +Y_{j,\ell+1}^{\sharp},\ 0\leq\ell<m_j-1,\ \mathcal A^*Y_{j,m_j-1}^{\sharp} =\overline{\eta_j}Y_{j,m_j-1}^{\sharp}$.
	\end{corollary}
	
	\begingroup
	\begin{proof}
		If $C$ denotes the synthesis operator of $\mathcal B_{\alpha,\beta}$,
		then $(C^{-1})^*$ maps the canonical basis of $\ell^2$ onto
		$\mathcal B_{\alpha,\beta}^\sharp$, and the stated adjoint relations
		follow by taking the adjoint of the block-diagonal resolvent
		$C^{-1}(z-\mathcal A)^{-1}C$ for $z\in\rho(\mathcal A)$ and inverting
		the resulting blocks.
	\end{proof}
	\endgroup

\section{Observability and null controllability}\label{sec-observability-control}
	\setcounter{equation}{0}

Fix $\alpha,\beta\in[0,1)$ and write
$T_\beta=4/(2-\beta)$. A normalized high-frequency wave mode has a
boundary trace of order one at the wave endpoint. Its trace at the
heat endpoint contains the factor
$\exp(-\sqrt{(2-\beta)\pi |k|}/(2-\alpha))$.
Table~\ref{tab:spectral-traces} compares all four boundary traces.
The two observation inequalities below have the same time threshold.
The different trace sizes determine the norm of the final state
estimated at each endpoint.

\subsection{Observability at the two endpoints}
Let $\mathbb W=\operatorname{span}\mathcal B_{\alpha,\beta}$.

\begin{theorem}[Wave-endpoint observability inequality]\label{t-5-2}
	Let $\alpha,\beta\in[0,1)$. For $T>4/(2-\beta)$, the solution
	$\mathbf X(t)=(u(t),v(t),w(t))$ of \eqref{1.11+} satisfies
	\begin{align}		\label{refined-observe-in-H}
		\|\mathbf X(T)\|_{\mathcal H}^2
		&\leq C\int_0^T|u_x(-1,t)
		-\frac1T\int_0^Tu_x(-1,r)dr|^2dt.
	\end{align}
	Moreover, for every $T>0$, $
		\int_0^T|u_x(-1,t)|^2dt
		\leq C\|\mathbf X_0\|_{\mathcal H}^2$.
	These estimates hold for every
	$\mathbf X_0\in\mathcal H$, with the solution and
	its observed trace understood by continuity from $\mathbb W$.
\end{theorem}

Subtracting the time average in \eqref{refined-observe-in-H}
allows the derivative of the wave control to have zero mean, so that its
primitive vanishes at both ends of the time interval.

For heat-endpoint observation we use $\mathbb Y_{\alpha,\beta}'$,
the dual of the space in \eqref{norm-Ya} with respect to the canonical
biorthogonal bases.

\begin{equation}\label{norm-Ya'}
	\begin{aligned}
		&\mathbb Y_{\alpha,\beta}':=\Bigg\{\mathbf X
		=\sum_{j=1}^{n_0}\sum_{\ell=0}^{m_j-1}c_{j,\ell}Y_{j,\ell}
		+\sum_{n\geq N_1}c_n\Psi_n^p
		+\sum_{|k|\geq K_1}d_k\Phi_k^h\Big|\\[2pt]
		&\|\mathbf X\|_{\mathbb Y_{\alpha,\beta}'}^2
		:=\sum_{j=1}^{n_0}\sum_{\ell=0}^{m_j-1}|c_{j,\ell}|^2
		+\sum_{n\geq N_1}n^2|c_n|^2
		+\sum_{|k|\geq K_1}
		\frac{|k|^{\frac12-\gamma_{\alpha,\beta}}|d_k|^2}
		{e^{\frac{2\sqrt{(2-\beta)\pi|k|}}{2-\alpha}}}<\infty\Bigg\}.
	\end{aligned}
\end{equation}
{
	Here the coefficients are complex, and
	$\mathbb Y_{\alpha,\beta}'$ is the completion of $\mathbb W$
	in \eqref{norm-Ya'}.
	The duality pairing extends the $\mathcal H$ inner product
	between finite sums in $\mathcal B_{\alpha,\beta}^{\sharp}$
	and $\mathcal B_{\alpha,\beta}$; the weights in the two norms
	are reciprocal.
}

\begin{theorem}[Heat-endpoint observability inequality]\label{t-5-3}
	Let $\alpha,\beta\in[0,1)$. For every $T>4/(2-\beta)$, the solution
	$\mathbf X(t)=(u(t),v(t),w(t))$ of \eqref{1.11+} with
	$\mathbf X_0\in\mathbb Y_{\alpha,\beta}'$ satisfies
	\begin{equation}\label{observe-in-Ya'}
		\|\mathbf X(T)\|_{\mathbb Y_{\alpha,\beta}'}^2
		\leq C\int_0^T|w_x(1,t)|^2\,dt.
	\end{equation}
	{Moreover, for every $T>0$, we have
	$\int_0^T|w_x(1,t)|^2\,dt\leq C\|\mathbf X_0\|_{\mathbb Y_{\alpha,\beta}'}^2$.}
	Here $C>0$ depends only on $T,\alpha,\beta$.
	For $\mathbf X_0\in\mathbb Y_{\alpha,\beta}'$,
	the observed trace $w_x(1,\cdot)$ denotes the $L^2(0,T)$ limit
	of the heat traces of finite spectral approximations to $\mathbf X_0$
	in $\mathbb Y_{\alpha,\beta}'$.
\end{theorem}

\subsection{Proof of the boundary observation inequalities}
Both traces have the same time dependence. The parabolic
modes decay at rates $-\mu_n\asymp n^2$, and the hyperbolic frequencies
have asymptotic gap $2\pi/T_\beta$. The following estimate retains
the hyperbolic coefficients with unit weight. Parabolic biorthogonality
improves the weight on the parabolic coefficients from $e^{-C_Tn^2}$
to $e^{-D_Tn}$.
For the wave-endpoint observation, the squared trace of a
parabolic mode contributes the factor $e^{T_\beta\mu_n}$. We compare it
with the terminal decay in \eqref{wave-heat-weight-comparison}.

    \begin{theorem}[Mixed Ingham--M\"untz inequality]\label{t-5-1}
	Let $\alpha,\beta\in[0,1)$ and $T>4/(2-\beta)$. There exist
	$C_T,D_T>0$, depending only on $T$, $\alpha$ and $\beta$, such that,
	for every finite family $\{a_{j,\ell}\}$ and all
	$\{a_n\}_{n\geq N_1}\in\ell^2$ and
	$\{b_k\}_{|k|\geq K_1}\in\ell^2$, one has
	\begin{equation}\label{Ingham-Muntz-inequality}
		\begin{aligned}
			&\sum_{j=1}^{n_0}\sum_{\ell=0}^{m_j-1}|a_{j,\ell}|^2
			+\sum_{n\geq N_1}e^{-D_Tn}|a_n|^2+\sum_{|k|\geq K_1}|b_k|^2\\[-2pt]
			&\quad\leq C_T\int_0^T\Bigl|
			\sum_{j=1}^{n_0}\sum_{\ell=0}^{m_j-1}a_{j,\ell}t^\ell e^{\eta_jt}
			+\sum_{n\geq N_1}a_ne^{\mu_nt}
			+\sum_{|k|\geq K_1}b_ke^{\lambda_kt}\Bigr|^2\,dt.
		\end{aligned}
	\end{equation}
	Here $\eta_j$, $\mu_n$ and $\lambda_k$ denote, respectively, the
	finite low-frequency spectrum and the parabolic and hyperbolic
	spectral branches of $\mathcal A$.
\end{theorem}

    \begin{proof}
        
        For $T_\beta<\tau<T$, the Ingham--M\"untz inequality of
        Komornik and Tenenbaum (Lemma~\ref{lem-ingham-muntz}) gives
        \[
        \sum_{n\geq N_1}e^{\mu_n\tau}|a_n|^2
        +\sum_{|k|\geq K_1}|b_k|^2
        \leq C_\tau\int_0^\tau\Big|
        \sum_{n\geq N_1}a_ne^{\mu_nt}
        +\sum_{|k|\geq K_1}b_ke^{\lambda_kt}\Big|^2\,dt.
        \]
        By the upper Ingham estimate~\eqref{4.6--}, the right-hand side
        also controls the squared $L^2(0,\tau)$ norm of the hyperbolic sum.
        Subtracting this sum isolates the parabolic modes. Time reversal
        in the biorthogonal estimate of Cannarsa, Martinez and Vancostenoble
        (Lemma~\ref{lem-parabolic-biorthogonal}) then replaces the weight
        $e^{\mu_n\tau}$ by $e^{-D_\tau n}$ without changing the unit
        hyperbolic weights. This proves~\eqref{Ingham-Muntz-inequality-0}
        on $(0,\tau)$ (Appendix~\ref{app:high-frequency}).

        The remaining time $T-\tau$ allows us to eliminate the finite
        Jordan terms by time differences. Proposition~\ref{prop-finite-mixed-extension}
        in Appendix~\ref{app:jordan-extension} gives~\eqref{Ingham-Muntz-inequality}
        with $D_T=D_\tau$.
    \end{proof}

We now apply
\eqref{Ingham-Muntz-inequality} at both endpoints, with the coefficient
weights determined by the respective boundary traces.

\begin{proof}[Proof of Theorems~\ref{t-5-2} and~\ref{t-5-3}]
Take $\mathbf X_0\in\mathbb W$ with coefficients
$\widehat a_{j,\ell}$, $\widehat a_n$, and $\widehat b_k$ in
\eqref{solution-expansion}. For a root vector $Y=(u_Y,v_Y,w_Y)$
write $B_{\rm w}Y=\partial_xu_Y(-1)$ and $B_{\rm h}Y=\partial_xw_Y(1)$.
Applying either trace $B$ to the expansion gives
\[
 F_B(t)=\sum_{j=1}^{n_0} e^{\eta_jt}\sum_{\ell=0}^{m_j-1}a_{j,\ell}t^\ell
       +\sum_{n\ge N_1}a_n e^{\mu_nt}
       +\sum_{|k|\ge K_1}b_k e^{\lambda_kt},
\]
where the coefficients depend on $B$ through
$a_{j,\ell}=\frac{1}{\ell!}\sum_{q=\ell}^{m_j-1}\widehat a_{j,q} B Y_{j,q-\ell}$,
$a_n=\widehat a_n B\Psi_n^p$, and $b_k=\widehat b_k B\Phi_k^h$.
Thus the two observations are
\begin{align}
  u_x(-1,t)&=F_{B_{\rm w}}(t),\label{boundary-trace-expansion}\\
  w_x(1,t)&=F_{B_{\rm h}}(t).\label{heat-boundary-expansion}
\end{align}
For each Jordan block the map from $(\widehat a_{j,\ell})_\ell$ to
$(a_{j,\ell})_\ell$ is upper triangular. Its diagonal entries
$BY_{j,0}/\ell!$ are nonzero for both traces by
Lemma~\ref{lem-boundary-traces}. Consequently,
  $ \sum_{j,\ell}|a_{j,\ell}|^2\asymp\sum_{j,\ell}|\widehat a_{j,\ell}|^2$. 

 $\bullet$ \emph{Wave endpoint.}

	{Before centering the trace, we prove
	\begin{equation}\label{observe-in-H}
		\|\mathbf X(T)\|_{\mathcal H}^2
		\leq C\int_0^T|u_x(-1,t)|^2\,dt.
	\end{equation}}

	The finite Jordan matrices are bounded on $[0,T]$, and
	$\operatorname{Re}\lambda_k<0$. Hence the Riesz basis property gives
	\begin{equation}\label{5.13+}
		\begin{aligned}
			\|\mathbf X(T)\|_{\mathcal H}^2
			\leq C\bigg(&
			\sum_{j=1}^{n_0}\sum_{\ell=0}^{m_j-1}|\widehat a_{j,\ell}|^2
			+\sum_{n\geq N_1}|\widehat a_n|^2e^{2\mu_nT}
			+\sum_{|k|\geq K_1}|\widehat b_k|^2\bigg).
		\end{aligned}
	\end{equation}

    {Table~\ref{tab:spectral-traces} gives
    $|a_n|\asymp|\widehat a_n|n^{1/2-\gamma_{\alpha,\beta}}
      e^{2\mu_n/(2-\beta)}$ and $|b_k|\asymp|\widehat b_k|$ at the wave endpoint. Applying Theorem~\ref{t-5-1} to \eqref{boundary-trace-expansion} and
	using these coefficient estimates, we obtain}
	{
		\begin{equation*}
			\begin{aligned}
				&\int_0^T|u_x(-1,t)|^2\,dt\geq C\bigl(\sum_{j=1}^{n_0}\sum_{\ell=0}^{m_j-1}|a_{j,\ell}|^2
				+\sum_{n\geq N_1}e^{-D_Tn}|a_n|^2+\sum_{|k|\geq K_1}|b_k|^2\bigr)\\[-2pt]
				&\quad\geq C\bigl(\sum_{j=1}^{n_0}\sum_{\ell=0}^{m_j-1}|\widehat a_{j,\ell}|^2
				+\sum_{n\geq N_1}n^{1-2\gamma_{\alpha,\beta}}e^{\frac{4\mu_n}{2-\beta}-D_Tn}|\widehat a_n|^2
				+\sum_{|k|\geq K_1}|\widehat b_k|^2\bigr)
				\geq C\|\mathbf X(T)\|_{\mathcal H}^2.
			\end{aligned}
		\end{equation*}
	}
	{Since $-\mu_n\asymp n^2$ and $T>4/(2-\beta)$, we have}
	\begin{equation}\label{wave-heat-weight-comparison}
		\frac{e^{2\mu_nT}}
		{n^{1-2\gamma_{\alpha,\beta}}
			e^{\frac{4\mu_n}{2-\beta}-D_Tn}}
		=n^{2\gamma_{\alpha,\beta}-1}
		e^{-(2T-\frac4{2-\beta})|\mu_n|+D_Tn}\leq C.
	\end{equation}
	{Together with \eqref{5.13+}, this comparison gives the
	last inequality and proves \eqref{observe-in-H} for finite sums.}
	
	{
	To obtain \eqref{refined-observe-in-H}, set
	$f_T=T^{-1}\int_0^T u_x(-1,r)\,dr$.
	Since $0\notin\sigma(\mathcal A)$ by Proposition~\ref{pro-1-1},
	we apply Proposition~\ref{prop-finite-mixed-extension} as in the
	proof of Theorem~\ref{t-5-1}, with the additional pair $(0,1)$
	and constant coefficient $-f_T$. We obtain
	\[
	\sum_{j=1}^{n_0}\sum_{\ell=0}^{m_j-1}|a_{j,\ell}|^2
	+\sum_{n\geq N_1}e^{-D_Tn}|a_n|^2+\sum_{|k|\geq K_1}|b_k|^2
	\leq C\int_0^T|u_x(-1,t)-f_T|^2\,dt,
	\]
	{which, together with \eqref{wave-heat-weight-comparison}
	and \eqref{5.13+}, yields \eqref{refined-observe-in-H} for finite sums.}

}

$\bullet$ \emph{Heat endpoint.} 

    For $B_{\rm h}$, the squared trace orders from Table~\ref{tab:spectral-traces}
    give the tail weights in \eqref{norm-Ya'}. Together with the finite
    block equivalence above, they give
$
	\|\mathbf X_0\|_{\mathbb Y_{\alpha,\beta}'}^2\asymp
	\sum_{j=1}^{n_0}\sum_{\ell=0}^{m_j-1}|a_{j,\ell}|^2
	+\sum_{n\geq N_1}|a_n|^2+\sum_{|k|\geq K_1}|b_k|^2$.

	For $T>T_\beta$, take $D_T$ from Theorem~\ref{t-5-1} applied to
	\eqref{heat-boundary-expansion}. Since $-\mu_n\asymp n^2$ and
	$\operatorname{Re}\lambda_k<0$, we have $e^{2\mu_nT}\leq C_Te^{-D_Tn}$
	and $e^{2\operatorname{Re}\lambda_kT}\leq1$. The finite Jordan blocks
	in \eqref{solution-expansion} are bounded on $[0,T]$, so the coefficient
	norm equivalence at time $T$, together with the bounds above, gives
	\[
	\begin{aligned}
		&\|\mathbf X(T)\|_{\mathbb Y_{\alpha,\beta}'}^2
		\leq C_T\bigl(\sum_{j=1}^{n_0}\sum_{\ell=0}^{m_j-1}|a_{j,\ell}|^2
		+\sum_{n\geq N_1}e^{2\mu_nT}|a_n|^2
		+\sum_{|k|\geq K_1}e^{2\operatorname{Re}\lambda_kT}|b_k|^2\bigr)\\[-2pt]
		&\quad\leq C_T\bigl(\sum_{j=1}^{n_0}\sum_{\ell=0}^{m_j-1}|a_{j,\ell}|^2
		+\sum_{n\geq N_1}e^{-D_Tn}|a_n|^2+\sum_{|k|\geq K_1}|b_k|^2\bigr)\leq C_T\int_0^T|w_x(1,t)|^2\,dt.
	\end{aligned}
	\]

$\bullet$ \emph{Admissibility and passage to the limit.}
For each endpoint the finite sum is bounded on $[0,T]$, the upper
Ingham estimate \eqref{4.6--} bounds the hyperbolic sum, and
Cauchy--Schwarz gives
$\|\sum_{n\geq N_1}a_ne^{\mu_n\cdot}\|_{L^2(0,T)}^2
\leq \|(a_n)\|_{\ell^2}^2\sum_{n\geq N_1}\frac{1-e^{2\mu_nT}}{|2\mu_n|}
\leq C\|(a_n)\|_{\ell^2}^2$ since $-\mu_n\asymp n^2$.
At the wave endpoint, the coefficient
bounds above and Corollary~\ref{t-4-2} yield the upper estimate in
$\mathcal H$. At the heat endpoint the coefficient norm is equivalent
to $\|\mathbf X_0\|_{\mathbb Y_{\alpha,\beta}'}$.
These estimates hold for every $T>0$. Applied to differences of spectral
truncations, they give convergence of the traces in $L^2(0,T)$ and
of the wave-trace averages. The terminal states converge in the
respective spaces because $S(T)$ is a contraction on $\mathcal H$
and is bounded on $\mathbb Y_{\alpha,\beta}'$ by the spectral expansion.
The lower bounds for $T>T_\beta$ therefore extend by density.
\end{proof}

	\subsection{From boundary observation to null controllability}\label{subsec-null-controllability}
	We now pass from the preceding observability estimates to the two
	control problems. This is the usual HUM duality argument; see
	\cite{Micuzuazua2004}. We give the common Green identity first,
	so that only the choice of the observation space remains to be
	specified for each endpoint.
	
	{For $0<\tau\le T$ and $\mathbf P^\tau\in\mathbb W$, set
	$\mathbf P(t)=S(\tau-t)\mathbf P^\tau
	=(p(\cdot,t),-p_t(\cdot,t),r(\cdot,t))$ for $0\le t\le\tau$.}
	Thus $-\mathbf P_t=\mathcal A\mathbf P$ and, since
	$\mathcal A^*=\mathcal K\mathcal A\mathcal K$,
	$\mathcal K\mathbf P$ solves the backward adjoint equation.
	For $\mathbf Z(t)=(\xi(t),\xi_t(t),z(t))$, the Green pairing is
	\begin{equation}\label{eq:green-pairing}
		\begin{aligned}
			\mathfrak B(\mathbf Z(t),\mathbf P(t))
			:=-\int_{-1}^0(-x)^\beta\xi_x\overline{p_x}\,dx
			-\int_{-1}^0\xi_t\overline{p_t}\,dx
			+\int_0^1z\overline r\,dx.
		\end{aligned}
	\end{equation}
	For states in $\mathcal H$, this is
	$\langle\mathcal K\mathbf Z(t),\mathbf P(t)\rangle_{\mathcal H}$.
	{For smooth solutions, we integrate \eqref{1.1} by parts.
	Using the transmission conditions, we obtain
	\begin{equation}\label{green-control-identity}
		\begin{aligned}
		\mathfrak B(\mathbf Z(\tau),\mathbf P^\tau)
		-\mathfrak B(\mathbf Z^0,\mathbf P(0))
		={}&\int_0^\tau g_\xi'(s)\overline{p_x(-1,s)}\,ds-\int_0^\tau g_z(s)\overline{r_x(1,s)}\,ds.
		\end{aligned}
	\end{equation}

	For wave control in Theorem~\ref{thm-1-2}, we require
	$\mathbf Z\in C([0,T];H_\beta^1(-1,0)\times L^2(-1,0)\times L^2(0,1))$
	and $\xi(-1,\cdot)=g_\xi$. For heat control in Theorem~\ref{thm-1-3},
	we take $\mathbf Z\in C([0,T];\mathbb H^{(p)})$.
	In either case, a trajectory with $\mathbf Z(0)=\mathbf Z^0$ is a solution
	by transposition if \eqref{green-control-identity} holds for every
	$0<\tau\leq T$ and every $\mathbf P^\tau\in\mathbb W$.

	For arbitrary $\mathbf Z^0\in\mathcal H$ and $g_\xi=0$,
	the terminal condition is defined by \eqref{eq:terminal-heat-tests}.
	When $\mathbf Z^0\in\mathcal H\cap\mathbb H^{(p)}$, the Green identity
	at $\tau=T$ and density of $\mathbb W$ in $\mathbb Y_{\alpha,\beta}'$
	show that this condition is equivalent to $\mathbf Z(T)=0$
	in $\mathbb H^{(p)}$.

	For wave control, subtracting $g_\xi(t)$ leaves $\xi_x$ unchanged,
	so we evaluate \eqref{eq:green-pairing} using
	$(\xi(\cdot,t)-g_\xi(t),\xi_t(\cdot,t),z(\cdot,t))\in\mathcal H$.
	For a heat-controlled trajectory in $\mathbb H^{(p)}$,
	use $\mathfrak B(\mathbf Z(t),\mathbf P(t))
	=\langle\mathcal K\mathbf Z(t),\mathbf P(t)\rangle_
	{\mathbb Y_{\alpha,\beta},\mathbb Y_{\alpha,\beta}'}$.
	By the upper estimates in Theorems~\ref{t-5-2} and~\ref{t-5-3}, the wave and heat
	boundary integrals extend by density from $\mathbb W$ to $\mathcal H$
	and $\mathbb Y_{\alpha,\beta}'$, respectively.}
	
	We first prove null controllability from the wave endpoint
		with controls in $H_0^1(0,T)$.
	
	\begin{proof}[\bf Proof of Theorem \ref{thm-1-2}]
		{Take $\tau=T$ in \eqref{green-control-identity}.}
		By time reversal, the zero-mean observability estimate in
		Theorem~\ref{t-5-2} gives
		\[
		\|\mathbf P(0)\|_{\mathcal H}
		\leq C\|p_x(-1,\cdot)
		-\frac1T\int_0^Tp_x(-1,s)\,ds\|_{L^2(0,T)}.
		\]
		Hence the conjugate-linear functional that assigns
		$\langle\mathcal K\mathbf Z^0,\mathbf P(0)\rangle_{\mathcal H}$ to the
		zero-mean trace is well defined and bounded. HUM, or equivalently
		Hahn--Banach followed by Riesz representation in
		$L_0^2(0,T)=\{\phi\in L^2(0,T):\int_0^T\phi=0\}$,
		provides $\phi\in L_0^2(0,T)$ such that
		\begin{equation}\label{eq:wave-riesz}
			\int_0^T\phi(t)\overline{p_x(-1,t)}\,dt =\langle\mathcal K\mathbf Z^0,\mathbf P(0)\rangle_{\mathcal H},\quad \|\phi\|_{L^2(0,T)} \leq C\|\mathbf Z^0\|_{\mathcal H},\quad\mathbf P^T\in\mathbb W.
		\end{equation}
		Choose $g_\xi(t)=-\int_0^t\phi(s)\,ds$. The zero-mean condition
		gives $g_\xi(0)=g_\xi(T)=0$, and Poincar\'e's inequality yields
		the stated control estimate.

		{Taking $\tau=t$ in \eqref{green-control-identity} and using
		the upper estimate in Theorem~\ref{t-5-2} by duality, we obtain
		\[
		\begin{aligned}
		\sup_{0\leq t\leq T}
		\|(\xi(\cdot,t)-g_\xi(t),\xi_t(\cdot,t),z(\cdot,t))\|_{\mathcal H}\leq C_T
		(\|\mathbf Z^0\|_{\mathcal H}+\|g_\xi'\|_{L^2(0,T)}).
		\end{aligned}
		\]
		For smooth data, multiply the boundary value $g_\xi(t)$
		by a smooth spatial function equal to $1$ near the wave endpoint and $0$  near the interface. Subtract this lifting, then pass to the
		limit using the uniform estimate. This identifies the second state
		component with the distributional time derivative of the wave
		displacement.}
Since $g_\xi'=-\phi$,
		\eqref{green-control-identity} and \eqref{eq:wave-riesz} imply
		$\mathfrak B(\mathbf Z(T),\mathbf P^T)=0$ for every
		$\mathbf P^T\in\mathbb W$. {Since $g_\xi(T)=0$,
		$\mathbf Z(T)\in\mathcal H$, and the density of $\mathbb W$
		in $\mathcal H$ gives $\mathbf Z(T)=0$.}
	\end{proof}

	We next establish null controllability from the heat endpoint.
	
	\begin{proof}[\bf Proof of Theorem \ref{thm-1-3}]
		{For $\tau=T$, Theorem~\ref{t-5-3} and time reversal give}
$		\|\mathbf P(0)\|_{\mathbb Y_{\alpha,\beta}'}
		\leq C\|r_x(1,\cdot)\|_{L^2(0,T)}$.
		{Equip $\{r_x(1,\cdot):\mathbf P^T\in\mathbb W\}$ with the $L^2(0,T)$ norm.
		By this estimate, the conjugate-linear functional
		$r_x(1,\cdot)\mapsto\langle\mathcal K\mathbf Z^0,\mathbf P(0)\rangle_
		{\mathbb Y_{\alpha,\beta},\mathbb Y_{\alpha,\beta}'}$ on this subspace
		is well defined and has norm at most $C\|\mathbf Z^0\|_{\mathbb H^{(p)}}$.
		By the Hahn--Banach and Riesz representation theorems, there exists
		$g_z\in L^2(0,T)$ with the same norm bound such that
 $		\int_0^Tg_z(t)\overline{r_x(1,t)}\,dt
		=\langle\mathcal K\mathbf Z^0,\mathbf P(0)\rangle_{\mathbb Y_{\alpha,\beta},\mathbb Y_{\alpha,\beta}'},\  \mathbf P^T\in\mathbb W$.

		The spectral expansion shows that $S(t)$ extends to a $C_0$-semigroup on
		$\mathbb Y_{\alpha,\beta}'$. For $\tau=t$, subtracting the heat boundary integral
		in~\eqref{green-control-identity} from the initial pairing defines
		a bounded conjugate-linear functional of $\mathbf P^t$ on
		$\mathbb Y_{\alpha,\beta}'$. This functional determines a unique
		$\mathcal K\mathbf Z(t)\in\mathbb Y_{\alpha,\beta}$.
		The upper estimate in Theorem~\ref{t-5-3} yields
		$\sup_{0\leq t\leq T}\|\mathbf Z(t)\|_{\mathbb H^{(p)}}
		\leq C_T(\|\mathbf Z^0\|_{\mathbb H^{(p)}}+\|g_z\|_{L^2(0,T)})$.
		With $g_z$ extended by zero, $t\mapsto g_z(t-\cdot)$ is continuous
		in $L^2(0,T)$. The same trace estimate and the strong continuity of the
		dual semigroup then give $\mathbf Z\in C([0,T];\mathbb H^{(p)})$.}

		{Substitution of the control identity} into \eqref{green-control-identity}, with $g_\xi=0$,
		gives $\mathfrak B(\mathbf Z(T),\mathbf P^T)=0$ on
		$\mathbb W$. {By transposition,
        $\mathfrak B(\mathbf Z(T),\cdot)$ is a continuous conjugate-linear functional
        on $\mathbb Y_{\alpha,\beta}'$.
        Since it vanishes on the dense subspace $\mathbb W$,
        we obtain $\mathbf Z(T)=0$ in $\mathbb H^{(p)}$.}
	\end{proof}

\subsection{Sharpness of the time and the heat-endpoint data space}
Two restrictions have different origins. At $T=T_\beta$,
the wave and heat modes impose incompatible moment conditions on a
single boundary control. For $T>T_\beta$, the moments of a heat-endpoint
control determine precisely which energy data it can drive to zero.

	\begingroup
	\subsubsection{Failure of controllability at the critical time}\label{subsec-minimal-control-time}
	At the critical time, the high wave frequencies leave only
    finitely many degrees of freedom for the control. The zero moments on
    the parabolic branch exhaust this freedom for every datum of finite
    spectral support.

	\begin{proof}[\bf Proof of Theorem~\ref{thm-1-4}]
        Fix $0\ne\mathbf Z^0\in\mathbb W$.
        Since $\mathcal A^*\mathcal K=\mathcal K\mathcal A$,
        $\mathcal K$ maps each root space of $\mathcal A$ into the root
        space of $\mathcal A^*$ for the same eigenvalue. By
        Corollary~\ref{thm-4-4}, $\mathcal K\mathbf Z^0$ therefore has
        finite support in $\mathcal B_{\alpha,\beta}^{\sharp}$.
        In particular, $\mathbf Z^0\in\mathcal H\cap\mathbb H^{(p)}$,
        so the assertion for $T>T_\beta$ follows from
        Theorems~\ref{thm-1-2} and~\ref{thm-1-3}.

		Since $0<\nu_\beta\leq1/2$, fix $1/4-\nu_\beta/2<L<1/4$.
		Choose $K\geq K_1$ beyond the hyperbolic support of
		$\mathcal K\mathbf Z^0$. With $d_\beta=2\pi/T_\beta$, set
		\[
		\widetilde\omega_k=
		\begin{cases}
		  i\lambda_k/d_\beta, & |k|\geq K,\\
		  k, & |k|<K.
		\end{cases}
		\]
		The asymptotics in Section~\ref{subsec:spectral-branches}, obtained
		from Lemma~\ref{lem-2-0} and~\eqref{hyperbolic}, give as $|k|\to\infty$
		\[
		\operatorname{Re}\widetilde\omega_k-k
		=\operatorname{sgn}(k)(\nu_\beta/2-1/4)+o(1),\qquad
		\operatorname{Im}\widetilde\omega_k
		=\operatorname{Re}\lambda_k/d_\beta\longrightarrow0.
		\]
		Since $L<1/4$, the logarithm below is positive. We may therefore
		increase $K$ so that
		\[
		\sup_k|\operatorname{Re}\widetilde\omega_k-k|\leq L,\qquad
		\sup_k|\operatorname{Im}\widetilde\omega_k|
		<\frac1\pi\log\frac{2}{2-\cos(\pi L)+\sin(\pi L)}.
		\]
		By the complex form of Kadec's theorem~\cite[Theorem~1]{Vellucci2015}
		and reflection, $\{e^{-i\widetilde\omega_k x}\}_{k\in\mathbb Z}$
		is a Riesz basis of $L^2(-\pi,\pi)$. Since $d_\beta T_\beta=2\pi$,
		the change of variables $x=d_\beta(t-T_\beta/2)$ gives a Riesz
		basis of $L^2(0,T_\beta)$, with
		\[
		  e^{-i\widetilde\omega_k d_\beta(t-T_\beta/2)}
		  =e^{-\lambda_kT_\beta/2}e^{\lambda_k t},\qquad |k|\geq K.
		\]
		Omitting the $2K-1$ basis functions with $|k|<K$ leaves nonzero
		multiples of $e^{\lambda_k t}$. Thus their closed span
		$M:=\overline{\operatorname{span}}\{e^{\lambda_k t}:|k|\geq K\}$
		has codimension $2K-1$ in $L^2(0,T_\beta)$.

                Now suppose that a control at one endpoint drives
        $\mathbf Z^0$ to zero at time $T$, with $0<T\leq T_\beta$.
        Let $O:\mathbb W\to\mathbb C$ denote the corresponding observation
        operator, given by $O(u,v,w)=w_x(1)$ for heat control and
        $O(u,v,w)=u_x(-1)$ for wave control. On $(0,T)$, write
        \[
        h(t)=\begin{cases}
            g_z(T-t), & \text{for heat control},\\
            -g_\xi'(T-t), & \text{for wave control},
        \end{cases}
        \]
        and extend $h$ by zero to $(0,T_\beta)$.
        Time reversal in \eqref{green-control-identity} gives
        \begin{equation}\label{eq:critical-terminal-moments}
        \langle\mathcal K\mathbf Z^0,S(T)P\rangle_{\mathcal H}
        =\int_0^{T_\beta}h(t)\overline{O S(t)P}\,dt,
        \qquad (P\in\mathbb W).
        \end{equation}

        First take $P=\Phi_k^h$ with $|k|\geq K$. This mode
        lies outside the support of $\mathcal K\mathbf Z^0$. By biorthogonality,
        $\langle\mathcal K\mathbf Z^0,S(T)\Phi_k^h\rangle_{\mathcal H}
        =e^{\overline{\lambda_k}T}
        \langle\mathcal K\mathbf Z^0,\Phi_k^h\rangle_{\mathcal H}=0$.
        The observed trace is $OS(t)\Phi_k^h=e^{\lambda_k t}O\Phi_k^h$,
        where $O\Phi_k^h$ is $\partial_x W_k^h(1)$ for heat control and
        $\partial_x U_k^h(-1)$ for wave control. Both traces are nonzero by
        Lemma~\ref{lem-boundary-traces}, so \eqref{eq:critical-terminal-moments} yields
        $\int_0^{T_\beta}h(t)e^{\overline{\lambda_k}t}\,dt=0$ for $|k|\geq K$.
        Thus $h\in M^\perp$.

        Next choose $P=\Psi_n^p$ with $n$ sufficiently large.
        For these modes, biorthogonality again makes the left-hand side of
        \eqref{eq:critical-terminal-moments} zero. The observed trace is
        $OS(t)\Psi_n^p=e^{\mu_n t}O\Psi_n^p$, where $\mu_n$ is real and
        $O\Psi_n^p\ne0$ by Lemma~\ref{lem-boundary-traces}. Hence
        $\int_0^{T_\beta}h(t)e^{\mu_n t}\,dt=0$.

        For $f\in L^2(0,T_\beta)$, write
        $F_f(z)=\int_0^{T_\beta}f(t)e^{zt}\,dt$, $z\in\mathbb C$.
        The orthogonality $h\in M^\perp$ and the parabolic moment condition
        above give $F_h(\overline{\lambda_k})=0$ for $|k|\geq K$ and
        $F_h(\mu_n)=0$ for all sufficiently large $n$.

        For each such $n$, the solution of $H_n'+\mu_n H_n=h$
        with $H_n(0)=0$ is $H_n(t)=e^{-\mu_n t}\int_0^t e^{\mu_n r}h(r)\,dr$.
        Since $H_n(T_\beta)=e^{-\mu_n T_\beta}F_h(\mu_n)=0$,
        multiplying the equation by $e^{zt}$ and integrating by parts yields
        $F_h(z)=(\mu_n-z)F_{H_n}(z)$. At $z=\overline{\lambda_k}$, the left-hand
        side is zero and $\mu_n-\overline{\lambda_k}\ne0$. Thus
        $F_{H_n}(\overline{\lambda_k})=0$ for $|k|\geq K$, so $H_n\in M^\perp$.

        Suppose $h\ne0$. We claim that the infinitely many
        functions $H_n$ are linearly independent. Indeed, the entire transform
        $F_h$ is not identically zero by uniqueness of the Fourier transform.
        For any finite relation $\sum_n c_n H_n=0$, the transform identity
        gives $F_h(z)\sum_n c_n/(\mu_n-z)=0$ away from the corresponding $\mu_n$.
        On an open set where $F_h\ne0$, we cancel $F_h(z)$ and clear
        the denominators to obtain
        \[
        \sum_n c_n\prod_{j\ne n}(\mu_j-z)=0,
        \]
        where the sums and products run over the indices of the finite relation.
        The polynomial on the left therefore vanishes identically.
        At $z=\mu_m$, this reduces to $c_m\prod_{j\ne m}(\mu_j-\mu_m)=0$.
        Since the $\mu_n$ are pairwise distinct, every $c_m$ is zero.
        This contradicts $\dim M^\perp=2K-1$, so $h(t)=0$
        for almost every $t\in(0,T_\beta)$. In the wave case, $g_\xi'=0$
        and $g_\xi\in H_0^1(0,T)$ imply $g_\xi=0$. Thus the control
        vanishes in either case. By \eqref{eq:critical-terminal-moments}
        and the density of $\mathbb W$, $S(T)^*\mathcal K\mathbf Z^0=0$.
        The identity $S(T)^*\mathcal K=\mathcal K S(T)$ then yields
        $S(T)\mathbf Z^0=0$. Since $S(T)$ acts as an invertible matrix
        exponential on finite sums of root spaces, it follows that
        $\mathbf Z^0=0$, a contradiction. Thus $\mathbf Z^0$ cannot be driven
        to zero from either endpoint alone for any $T\in[0,T_\beta]$.
	\end{proof}

    \Needspace{11\baselineskip}
    \begingroup
    \begin{corollary}[Control cost at the critical time]\label{cor:critical-cost}
    Fix $0\ne\mathbf Z^0\in\mathbb W$. For $T>T_\beta$, let
    $C_{\xi}(T,\mathbf Z^0)$ and $C_z(T,\mathbf Z^0)$ denote the infima
    of the $H_0^1(0,T)$ and $L^2(0,T)$ norms, respectively, of controls
    that drive this datum to zero from the indicated endpoint alone. Then
    \[
        \lim_{T\downarrow T_\beta}C_\xi(T,\mathbf Z^0)
        =\lim_{T\downarrow T_\beta}C_z(T,\mathbf Z^0)=+\infty .
    \]
    \end{corollary}
    \begin{proof}
    If either limit failed, there would be a sequence
    $T_j\downarrow T_\beta$ with the corresponding infima uniformly bounded.
    Choose controls whose norms are at most the corresponding infima plus $1$.
    Form the reversed functions $h_j$
    as above with $T=T_j$ and extend them by zero to $(0,T_1)$. A subsequence
    converges weakly in $L^2(0,T_1)$ to an $h$ supported in $[0,T_\beta]$.
    For each $P\in\mathbb W$, the function $t\mapsto O S(t)P$ is continuous
    on $[0,T_1]$. Passing to the limit in the terminal Green identity, using
    $S(T_j)P\to S(T_\beta)P$, yields \eqref{eq:critical-terminal-moments}
    at $T=T_\beta$. For wave control, $\int_0^{T_\beta}h(t)\,dt=0$ by
    weak convergence, so $-h(T_\beta-\cdot)$ has a primitive in $H_0^1(0,T_\beta)$.
    For heat control the reversed limit lies in $L^2(0,T_\beta)$.
    The moment argument in the proof of Theorem~\ref{thm-1-4}
    at $T=T_\beta$ gives $h=0$. By \eqref{eq:critical-terminal-moments}
    and the density of $\mathbb W$, $S(T_\beta)^*\mathcal K\mathbf Z^0=0$.
    Since $S(T_\beta)^*\mathcal K=\mathcal K S(T_\beta)$ and $\mathcal K$
    is invertible, we obtain $S(T_\beta)\mathbf Z^0=0$. The restriction of
    $S(T_\beta)$ to the finite sum of root spaces containing $\mathbf Z^0$
    is invertible, contradicting $\mathbf Z^0\ne0$.
    \end{proof}
    \endgroup
	\endgroup

	\begingroup
	
	\Needspace{4\baselineskip}
	\subsubsection{The largest controllable class of energy data at the heat endpoint}
	\label{subsec-optimal-heat-control}
	{For every $T>0$ and $s\geq0$, the high-frequency hyperbolic modes
	show that the heat-endpoint observability estimate in $\mathcal H$ fails
	even when the trace $\partial_x w(1,\cdot)$ is measured in $H^s(0,T)$.
	We then use the control moments to characterize the energy data that can
	be driven to zero from the heat endpoint for $T>T_\beta$.}
	
	\begin{proof}[\bf Proof of Theorem~\ref{thm-1-5}]
		\textup{(i)} {For $|k|\geq K_1$, take
		$\mathbf X_0=\Phi_k^h\in\operatorname{span}\mathcal B_{\alpha,\beta}$.
		Then $\mathbf X(t)=e^{\lambda_kt}\Phi_k^h$, and}
		the Riesz basis bounds, \eqref{hyperbolic},
		the heat trace of $\Phi_k^h$ in
		Table~\ref{tab:spectral-traces}, and the standard Sobolev estimate give $
		\|\mathbf X(T)\|_{\mathcal H}\asymp1$ and $
		\|\partial_xw(1,\cdot)\|_{H^s(0,T)}\leq C_{T,s}(1+|\lambda_k|)^s|\partial_xW_k^h(1)|\longrightarrow0$ as $|k|\to\infty$.
		This proves the claimed divergence.
		If every energy datum admitted a heat-endpoint
		control, \eqref{eq:terminal-heat-tests} would make the terminal
		pairings pointwise bounded over finite tests with unit $L^2$
		heat-trace norm. By uniform boundedness and the isometry of
		$\mathcal K$, the corresponding terminal states would be
		bounded in $\mathcal H$, contradicting the divergence for $s=0$.
		
		\textup{(ii)} {Fix $T>T_\beta$ and set
		\[
		\mathcal N_T:=\{\mathbf Z^0\in\mathcal H:\ \exists\,g_z\in L^2(0,T)
		\text{ such that }\mathbf Z(T)=0\}.
		\]
		Here $\mathbf Z(T)=0$ is understood in the sense of
		\eqref{eq:terminal-heat-tests}, which agrees with vanishing in
		$\mathbb H^{(p)}$ for data in $\mathcal H\cap\mathbb H^{(p)}$.
		Hence Theorem~\ref{thm-1-3} gives $\mathcal H\cap\mathbb H^{(p)}\subset\mathcal N_T$.

		Conversely, take $\mathbf Z^0\in\mathcal N_T$ and fix a corresponding control $g_z$.}
		For each $|k|\ge K_1$, choose $\mathbf P^T=\Phi_k^h$, so that
		$\mathbf P(t)=e^{\lambda_k(T-t)}\Phi_k^h$.
		By canonical biorthogonality, the coefficient $b_k$ of
		$\mathcal K\mathbf Z^0$ along $(\Phi_k^h)^\sharp$ satisfies
		$b_k=\langle\mathcal K\mathbf Z^0,\Phi_k^h\rangle_{\mathcal H}$.
		Thus the same control $g_z$ satisfies the moment equations
		for all $|k|\geq K_1$:
		\begin{equation}\label{eq:optimal-heat-moments}
			\frac{e^{\overline{\lambda_k}T}b_k}
			{\overline{\partial_xW_k^h(1)}}
			=\int_0^Tg_z(t)e^{\overline{\lambda_k}(T-t)}\,dt=:M_k.
		\end{equation}
		Since $\operatorname{Re}\lambda_k\to0$, the factors
		$e^{-2T\operatorname{Re}\lambda_k}$ are uniformly bounded.
		Using this bound together with \eqref{eq:optimal-heat-moments} yields
		$\sum_{|k|\geq K_1}|b_k|^2/|\partial_xW_k^h(1)|^2
		\leq C_T\sum_{|k|\geq K_1}|M_k|^2$.
		
		We next prove that $
		\|(M_k)_{|k|\geq K_1}\|_{\ell^2}
		\le C_T\,\|g_z\|_{L^2(0,T)}$.
		In fact, for every finite set
		$F\subset\{k\in\mathbb Z:|k|\geq K_1\}$,
		the Cauchy--Schwarz inequality, time reversal and \eqref{4.6--} give
		\[
		\sum_{k\in F}|M_k|^2
		\leq\|g_z\|_{L^2(0,T)}
		\bigl\|\sum_{k\in F}M_ke^{\lambda_k(T-\cdot)}\bigr\|_{L^2(0,T)}
		\leq C_T\|g_z\|_{L^2(0,T)}
		(\sum_{k\in F}|M_k|^2)^{1/2}.
		\]
		Hence $\|(M_k)_{k\in F}\|_{\ell^2(F)}
		\leq C_T\|g_z\|_{L^2(0,T)}$,
		with $C_T$ independent of $F$.
		Taking the supremum over all finite sets $F$ gives
		$\|(M_k)_{|k|\geq K_1}\|_{\ell^2}
		\leq C_T\|g_z\|_{L^2(0,T)}$. Then,
		combining this bound with the heat trace of
		$\Phi_k^h$ in Table~\ref{tab:spectral-traces} gives
		\begin{equation}\label{4.37++}
			\sum_{|k|\geq K_1}
			\frac{e^{\frac{2\sqrt{(2-\beta)\pi|k|}}{2-\alpha}}|b_k|^2}
			{|k|^{\frac12-\gamma_{\alpha,\beta}}}
			\asymp\sum_{|k|\geq K_1}
			\frac{|b_k|^2}{|\partial_xW_k^h(1)|^2}
			\leq C_T\|g_z\|_{L^2(0,T)}^2<\infty,
		\end{equation}
		which confirms the hyperbolic summability condition defining
		$\mathbb Y_{\alpha,\beta}$.
		Moreover, the parabolic condition is automatic for energy data.
		Hence $\mathcal K\mathbf Z^0\in\mathbb Y_{\alpha,\beta}$,
		and so $\mathcal N_T\subset \mathcal H\cap\mathcal K^{-1}\mathbb Y_{\alpha,\beta}
		=\mathcal H\cap\mathbb H^{(p)}$.
		The two inclusions give
		$\mathcal N_T=\mathcal H\cap\mathbb H^{(p)}$, proving the
		stated equivalence. Every heat-endpoint null-controllable
		subspace of $\mathcal H$ in time $T$ is contained in
		$\mathcal N_T$, so this intersection is the largest such
		subspace.
	\end{proof}
	\endgroup

\section{Conclusions}\label{sec:conclusions}

Moving the control across the interface changes which states
can be driven to rest. The critical time at either endpoint is the wave
round-trip time \(T_\beta=4/(2-\beta)\), throughout the range
\(0\leq\alpha,\beta<1\). Once \(T>T_\beta\), an \(H_0^1(0,T)\) control at
the wave endpoint can drive every energy datum to rest. Diffusion carries
the influence of the wave from the interface to the heat endpoint without
an additional travel time, but the boundary traces of high-frequency wave
modes are exponentially attenuated in the square root of their frequency.
This attenuation determines precisely which energy data admit an
\(L^2(0,T)\) control at the heat endpoint. The set of
controllable energy data is
\(\mathcal H\cap\mathbb H^{(p)}\) for every \(T>T_\beta\), so additional
control time cannot enlarge it.

These results return to the boundary control problem posed
in~\cite{zuazuac}. The critical time is sharp even for a single
parabolic eigenmode of the coupled system. More generally, each nonzero
finite sum of root vectors can be driven to rest from either endpoint
alone exactly when $T>T_\beta$ (Theorem~\ref{thm-1-4}).
For each such datum, Corollary~\ref{cor:critical-cost} shows that both
control costs diverge as $T\downarrow T_\beta$, but determining the
sharp rates remains an open problem.

To extend the analysis to strong degeneracy, we would first need to
revisit the transmission conditions at the interface, since the
admissible traces may change. It is also natural to ask how the critical
time and the controllable spaces change for more general degenerate coefficients
and in higher-dimensional geometries.

\appendix
\renewcommand{\theequation}{\thesection.\arabic{equation}}

\section{Bessel estimates and proofs of the spectral asymptotics}\label{app:spectral}
\setcounter{equation}{0}
\subsection{Bessel expansions, eigenvectors and boundary traces}\label{app:eigenvector-formulas}

	We use the expansions of $J_\nu$ at zero and at infinity
	given in~\cite[Sections~10.2 and~10.17]{NIST2010}.
	For fixed $\nu\in\mathbb R\setminus\mathbb Z$, the power series at zero gives
	\begin{equation}\label{2.4}
		J_{\pm\nu}(z)=c_{\nu,0}^{\pm}z^{\pm\nu}(1+O(|z|^2)),\qquad
		c_{\nu,0}^{\pm}=\frac{2^{\mp\nu}}{\Gamma(1\pm\nu)},\qquad z\to0,
	\end{equation}
	with a fixed branch of $z^\nu$. For fixed $\nu\in\mathbb R$ and $0<\delta<\pi$,
	we also have
	\begin{equation}\label{2.5}
		J_\nu(z)=\sqrt{\frac{2}{\pi z}}\bigg[
		\cos(z-\tfrac{\nu\pi}{2}-\tfrac{\pi}{4})(1+O(|z|^{-2}))
		-\frac{4\nu^2-1}{8z}\sin(z-\tfrac{\nu\pi}{2}-\tfrac{\pi}{4})(1+O(|z|^{-1}))\bigg],
	\end{equation}
	uniformly as $|z|\to\infty$ in $|\arg z|\leq\pi-\delta$.

	\begin{lemma}[{\cite{Watson1958Bessel}}]\label{lem-2-0}
		For $\nu>-1$, the nonzero zeros of $J_\nu$ are real and simple.
		Its positive zeros $0<j_{\nu,1}<j_{\nu,2}<\cdots$ satisfy, for fixed $\nu$,
		\[
		j_{\nu,n}=(n+\tfrac{\nu}{2}-\tfrac14)\pi
		-\frac{4\nu^2-1}{8(n+\nu/2-1/4)\pi}+O(n^{-3})
		\qquad(n\to\infty).
		\]
		For $\nu=\pm\tfrac12$, the zeros are given by
		$j_{-1/2,n}=(n-\tfrac12)\pi$ and $j_{1/2,n}=n\pi$ for every $n\geq1$.
	\end{lemma}

The derivation of the eigenvector formulas follows.

	\begin{proof}[Proof of Proposition~\ref{pro-3-0}]
		Let $\mathbf X=(u,v,w)$ be a nonzero eigenvector at $\lambda$, so that
		$v=\lambda u$. By \eqref{2.9}
		and the corresponding Bessel reduction with spectral
		parameter $\lambda^2$ on the reflected wave interval,
		$u$ and $w$ have the Bessel expansions
		in \eqref{eigenvector+} with coefficient pairs $(a_1,a_2)$ and $(a_3,a_4)$,
		respectively. Since $\operatorname{Re}\lambda<0$ by Proposition~\ref{pro-2-1},
		the argument $2i\lambda/(2-\beta)$ is nonreal. Lemma~\ref{lem-2-0} therefore
		gives $J_{-\nu_\beta}(2i\lambda/(2-\beta))\neq0$, and $u(-1)=0$ yields
		$a_2=a_1C_1(\lambda)$.

		Using \eqref{2.4} in the transmission conditions, we obtain $a_3=a_1C_2(\lambda)$
		and $a_4=a_1C_3(\lambda)$. If $a_1=0$, all four coefficients vanish,
		contrary to $\mathbf X\neq0$. We may thus normalize $a_1=1$.
		The remaining boundary condition $w(1)=0$ then reduces to $F(\lambda)=0$,
		which holds by Proposition~\ref{pro-2-1}. Restoring the factor $a_1$,
		we obtain $\mathbf X=a_1(u_\lambda,v_\lambda,w_\lambda)$.
	\end{proof}

	\begin{proof}[Proof of Lemma~\ref{lem-boundary-traces}]
		Since $\operatorname{Re}\lambda<0$ by
		Proposition~\ref{pro-2-1},
		the argument $2i\lambda/(2-\beta)$ is nonreal. Hence
		$J_{\pm\nu_\beta}(2i\lambda/(2-\beta))\neq0$ by Lemma~\ref{lem-2-0},
		and the coefficient formulas following \eqref{eigenvector+} give
		$C_1(\lambda)C_3(\lambda)\neq0$.

		At the heat endpoint, set $z=2i\sqrt{\lambda}/(2-\alpha)$.
		The boundary condition $w_\lambda(1)=0$ gives
		\begin{equation}\label{boundary-relations-traces}
			C_2(\lambda)J_{\nu_\alpha}(z)+C_3(\lambda)J_{-\nu_\alpha}(z)=0.
		\end{equation}
		If $J_{\nu_\alpha}(z)=0$, then $C_3(\lambda)\neq0$ forces
		$J_{-\nu_\alpha}(z)=0$ as well. Since $z\neq0$ and
		$0<\nu_\alpha\leq1/2$, this contradicts the Wronskian identity
		\cite[Section~3.12, formula~(2)]{Watson1958Bessel}
		\begin{equation}\label{wronskian-boundary-traces}
			J_\nu(z)J_{-\nu}'(z)-J_\nu'(z)J_{-\nu}(z)
			=-\frac{2\sin(\pi\nu)}{\pi z}.
		\end{equation}
		Thus we may use \eqref{boundary-relations-traces} to eliminate $C_2(\lambda)$
		after differentiating $w_\lambda$ at $x=1$. This gives
		\[
		\begin{aligned}
			\partial_x w_\lambda(1)
			=i\sqrt{\lambda}\,C_3(\lambda)
			\bigg[J_{-\nu_\alpha}'(z)
			-\frac{J_{-\nu_\alpha}(z)}{J_{\nu_\alpha}(z)}J_{\nu_\alpha}'(z)\bigg]=-\frac{(2-\alpha)\sin(\pi\nu_\alpha)}{\pi J_{\nu_\alpha}(z)}C_3(\lambda).
		\end{aligned}
		\]
		At $x=-1$, differentiating the Bessel argument in $u_\lambda$ gives $-i\lambda$.
		Eliminating $C_1(\lambda)$ by $u_\lambda(-1)=0$ and applying
		\eqref{wronskian-boundary-traces} at $z=2i\lambda/(2-\beta)$ yields
		the second formula in \eqref{general-boundary-derivatives}.
		Both traces are nonzero since $C_3(\lambda)\neq0$ and
		$0<\nu_\alpha,\nu_\beta\leq1/2$.
	\end{proof}

\subsection{Multiplier identities and expansion near a Bessel zero}\label{app:bessel-tools}

	\begingroup
	We first establish the following multiplier identities for the eigenvectors on both branches.
	
	\begin{lemma}\label{lem:degenerate-multipliers}
		Let $0\leq\theta<1$ and let $f\in H_\theta^2(0,1)$ satisfy
		$(r^\theta f')'=sf$ on $(0,1)$, with $s\in\mathbb C$ and $f(1)=0$. Then
		\begin{equation}\label{degenerate-multiplier-identities}
			\begin{cases}
				s\|f\|_{L^2(0,1)}^2+\int_0^1 r^\theta|f'|^2\,dr
				=-(r^\theta f')(0^+)\overline{f(0)},\\
				|f'(1)|^2-(1-\theta)\int_0^1 r^\theta|f'|^2\,dr
				=-\operatorname{Re}s\,\|f\|_{L^2(0,1)}^2
				-2\operatorname{Im}s\,\operatorname{Im}\int_0^1 rf\overline{f'}\,dr.
			\end{cases}
		\end{equation}
	\end{lemma}

	\begin{proof}
		Testing against $\bar f$ gives the first identity. For the second, we test against
		$2r\overline{f'}$, take real parts and use
		$2\operatorname{Re}\int_0^1 rf\overline{f'}\,dr=-\|f\|_{L^2(0,1)}^2$.
		In both calculations we integrate first over $(\varepsilon,1)$ and let
		$\varepsilon\downarrow0$. Since $f$ and $r^\theta f'$ have finite traces at $0$,
		both $r|f|^2$ and $r^{1-\theta}|r^\theta f'|^2$ tend to zero there.
	\end{proof}
	\endgroup

	\begingroup
	\begin{lemma}\label{lem:bessel-zero-taylor}
		Let $\nu>-1$ and $r>0$ be fixed. As $n\to\infty$, uniformly for
		$h\in\mathbb C$ with $|h|\leq r/2$,
		\begin{equation}\label{bessel-zero-taylor}
			\begin{aligned}
				J_\nu(j_{\nu,n}+h)=J_\nu'(j_{\nu,n})h+O(n^{-1/2}|h|^2),\
				|J_\nu'(j_{\nu,n})|^2=\frac{2}{\pi j_{\nu,n}}(1+O(n^{-1})).
			\end{aligned}
		\end{equation}
		Moreover, $J_{-\nu}(j_{\nu,n})/J_\nu'(j_{\nu,n})
		=\sin(\pi\nu)+O(n^{-1})$.
	\end{lemma}

	\begin{proof}
		Since $J_\nu(j_{\nu,n})=0$, Cauchy's formula
		\cite[Eq.~(4.27)]{hanyuzuazua2025} gives
		\[
		J_\nu(j_{\nu,n}+h)-J_\nu'(j_{\nu,n})h
		=\frac{h^2}{2\pi i}\oint_{|\xi-j_{\nu,n}|=r}
		\frac{J_\nu(\xi)}{(\xi-j_{\nu,n})^2(\xi-j_{\nu,n}-h)}\,\mathrm d\xi.
		\]
		On the circle, $\sup_{|\xi-j_{\nu,n}|=r}|J_\nu(\xi)|=O(n^{-1/2})$
		by \eqref{2.5}, and $|\xi-j_{\nu,n}-h|\geq r/2$.
		This gives the uniform remainder estimate. For the derivative,
		$J_\nu'(j_{\nu,n})=-J_{\nu+1}(j_{\nu,n})$, so the second
		estimate follows from \eqref{2.5} and Lemma~\ref{lem-2-0}.
		Evaluating \eqref{wronskian-boundary-traces} at $j_{\nu,n}$ gives
		$J_{-\nu}(j_{\nu,n})J_\nu'(j_{\nu,n})=2\sin(\pi\nu)/(\pi j_{\nu,n})$,
		so the ratio follows from the derivative estimate in \eqref{bessel-zero-taylor}.
	\end{proof}
	\endgroup

\subsection{Eigenvalue asymptotics}\label{app:branch-eigenvalues}

	\begin{proof}[Proof of Proposition~\ref{pro-2.4}]

		\vspace{0.1cm}
		{\bf Step 1. The local characteristic equation.}
		Set $\kappa_n:=\frac{2-\alpha}{2}j_{-\nu_\alpha,n}$.
		Fix $r_0>0$ and write
		$U_n:=\{\omega\in\mathbb C:|\omega-\kappa_n|<2r_0\}$.
		Since $\kappa_n\sim\frac{2-\alpha}{2}\pi n$, the closure of $U_n$
		lies in the right half-plane for all sufficiently large $n$.
		The map $\omega\mapsto-\omega^2$ is therefore biholomorphic
		from $U_n$ onto its image. On this image, we choose the
		square root satisfying $\sqrt{\lambda}=-i\omega,\  \lambda=-\omega^2$.
		Let $I_\nu$ and $\mathrm K_\nu$ denote the modified Bessel
		functions of the first and second kind, respectively;
		see \cite[Sections~10.25, 10.27 and~10.40]{NIST2010}.
		Using the characteristic function in Proposition~\ref{pro-2-1}
		and the connection formulas $
		J_{\pm\nu_\beta}(-ir)
		=e^{\mp i\pi\nu_\beta/2}I_{\pm\nu_\beta}(r)$,
		we obtain the local characteristic equation
		$G(\omega):=G_1(\omega)+G_2(\omega)=0$, where
		\[
		G_1(\omega):=J_{-\nu_\alpha}\!(\frac{2\omega}{2-\alpha}),\
		G_2(\omega):=-C_{\alpha,\beta}\omega^{-2\gamma_{\alpha,\beta}}
		\frac{I_{-\nu_\beta}\!(\frac{2\omega^2}{2-\beta})}
		{I_{\nu_\beta}\!(\frac{2\omega^2}{2-\beta})}
		J_{\nu_\alpha}\!(\frac{2\omega}{2-\alpha}).
		\]
		Here the complex powers agree with the real powers on the
		positive real axis. More precisely,
		\[
		F(-\omega^2)
		=-(1-\alpha)c_{\nu_\alpha,0}^{+}c_{\nu_\beta,0}^{-}
		(\frac{2}{2-\alpha})^{\nu_\alpha}
		(\frac{2}{2-\beta})^{-\nu_\beta}\cdot
		\omega^{\nu_\alpha+2-2\nu_\beta}
		I_{\nu_\beta}\!(\frac{2\omega^2}{2-\beta})
		G(\omega).
		\]
		Uniformly for $\omega\in\overline{U_n}$, we have
		$\operatorname{Re}(\frac{2\omega^2}{2-\beta})
		\geq cn^2$ and
		$\arg(\frac{2\omega^2}{2-\beta})\longrightarrow0$.
		The connection formula $
		I_{-\nu}(z)
		=I_\nu(z)+\frac{2}{\pi}\sin(\pi\nu)\mathrm K_\nu(z)$,
		together with the large-argument asymptotics $
		I_\nu(z)=\frac{e^z}{\sqrt{2\pi z}}
		(1+O(z^{-1})),\
		\mathrm K_\nu(z)=\sqrt{\frac{\pi}{2z}}e^{-z}
		(1+O(z^{-1}))$
		gives the following uniform estimate:
		\begin{equation}\label{modified-ratio-parabolic-ab}
			\frac{I_{-\nu_\beta}\!(\frac{2\omega^2}{2-\beta})}
			{I_{\nu_\beta}\!(\frac{2\omega^2}{2-\beta})}
			=1+O(e^{-cn^2}),
		\end{equation}
		for some $c>0$.
		These estimates also show that the denominator does not vanish
		on $\overline{U_n}$ for sufficiently large $n$.
		Thus $G$ is holomorphic in a neighborhood of $\overline{U_n}$,
		and the factor multiplying it in $F(-\omega^2)$ is nonzero there.
		Consequently, $F(-\omega^2)=0$ is equivalent to $G(\omega)=0$
		in $U_n$.
		
		\vspace{0.1cm}
		{\bf Step 2. Localization of the zeros of $G$.}
		{
		Applying Lemma~\ref{lem:bessel-zero-taylor} with
		$\nu=-\nu_\alpha$, $r=2r_0/(2-\alpha)$ and
		$h=2(\omega-\kappa_n)/(2-\alpha)$ gives,
		uniformly for $|\omega-\kappa_n|\leq r_0/2$,
		\[
		G_1(\omega)=\frac{2}{2-\alpha}J_{-\nu_\alpha}'(j_{-\nu_\alpha,n})
		(\omega-\kappa_n)+O(n^{-1/2}|\omega-\kappa_n|^2).
		\]
		The derivative estimate in the same lemma gives
		\begin{equation}\label{parabolic-derivative}
			|J_{-\nu_\alpha}'(j_{-\nu_\alpha,n})|^2
			=\frac{2}{\pi j_{-\nu_\alpha,n}}(1+O(n^{-1})).
		\end{equation}
		}
		On the other hand, \eqref{modified-ratio-parabolic-ab},
		$|\omega|\asymp n$ and the large-argument Bessel expansion
		\eqref{2.5} yield
		\[
		|G_2(\omega)|\leq C_0n^{-1/2-2\gamma_{\alpha,\beta}},
		\qquad |\omega-\kappa_n|\leq r_0/2,
		\]
		where $C_0>0$ is independent of $n$.
		The expansion of $G_1$ also shows that there exist
		$r_1\in(0,r_0/2)$ and $c_0>0$, independent of $n$, such that
		\[
		|G_1(\omega)|\geq c_0n^{-1/2}|\omega-\kappa_n|,
		\qquad |\omega-\kappa_n|\leq r_1.
		\]
		Choose $\sigma_p>C_0/c_0$ and set $
		D_n:=\{\omega\in\mathbb C:
		|\omega-\kappa_n|<\sigma_p n^{-2\gamma_{\alpha,\beta}}\}$. 
		For all sufficiently large $n$, $\overline{D_n}$ lies in
		$\{|\omega-\kappa_n|\leq r_1\}$, and hence
		$|G_1(\omega)|
		>|G_2(\omega)|,\ \omega\in\partial D_n$.
		By Rouch\'e's theorem, $G$ and $G_1$ have the same number
		of zeros in $D_n$, counted with multiplicity.
		By Lemma~\ref{lem-2-0}, $\kappa_n$ is the only zero of $G_1$
		in $D_n$ for all sufficiently large $n$, and this zero is simple.
		Hence $G$ has exactly one simple zero $\omega_n$ there.
		
		\vspace{0.1cm}
		{\bf Step 3. Reality and positivity of   $\omega_n$.}
		Since $G(\overline{\omega})=\overline{G(\omega)}$
		and $D_n$ is invariant under conjugation, uniqueness gives
		$\omega_n\in\mathbb R$. Moreover,
		$\omega_n=\kappa_n+O(n^{-2\gamma_{\alpha,\beta}})>0$
		for large $n$. The local equivalence in Step~1 and
		Proposition~\ref{pro-2-1} therefore imply
		$\mu_n=-\omega_n^2\in\sigma_p(\mathcal A)\cap(-\infty,0)$.
		In particular,
		$\mu_n=-\kappa_n^2+O(n^{1-2\gamma_{\alpha,\beta}})$.
		
		\vspace{0.1cm}
		{\bf Step 4. Refined asymptotic estimates.}
		To compute the first correction term, we write $
		\frac{2\omega_n}{2-\alpha}
		=j_{-\nu_\alpha,n}+\eta_n$ where $\eta_n=O(n^{-2\gamma_{\alpha,\beta}})$.
		Since $G(\omega_n)=0$, we have
		\begin{equation}\label{parabolic-zero-equation}
			G_1(\omega_n)=-G_2(\omega_n).
		\end{equation}
		{Evaluating the expansion in Step~2 at $\omega_n$ and using
		\eqref{parabolic-derivative} and $\eta_n=O(n^{-2\gamma_{\alpha,\beta}})$, we obtain}
		\begin{equation}\label{parabolic-K0-normalized}
			\frac{G_1(\omega_n)}
			{J_{-\nu_\alpha}'(j_{-\nu_\alpha,n})}
			=\eta_n+O(n^{-4\gamma_{\alpha,\beta}}).
		\end{equation}
		
		We then expand $G_2(\omega_n)$.
		Taylor's formula and $\eta_n=O(n^{-2\gamma_{\alpha,\beta}})$ yield $	J_{\nu_\alpha}\!(\frac{2\omega_n}{2-\alpha})=J_{\nu_\alpha}(j_{-\nu_\alpha,n})
		+O(n^{-1/2-2\gamma_{\alpha,\beta}})$ and $	\omega_n^{-2\gamma_{\alpha,\beta}}=(\frac{2}{2-\alpha})^{2\gamma_{\alpha,\beta}}
		j_{-\nu_\alpha,n}^{-2\gamma_{\alpha,\beta}}
		\bigl(1+O(n^{-1-2\gamma_{\alpha,\beta}})\bigr)$.
		Combining these estimates with
		\eqref{modified-ratio-parabolic-ab} gives
		\begin{eqnarray}\label{parabolic-K1-normalized}
			\frac{G_2(\omega_n)}
			{J_{-\nu_\alpha}'(j_{-\nu_\alpha,n})}=-B_{\alpha,\beta}j_{-\nu_\alpha,n}^{-2\gamma_{\alpha,\beta}}
			\frac{J_{\nu_\alpha}(j_{-\nu_\alpha,n})}
			{J_{-\nu_\alpha}'(j_{-\nu_\alpha,n})}
			+O(n^{-4\gamma_{\alpha,\beta}}).
		\end{eqnarray}
		{By Lemma~\ref{lem:bessel-zero-taylor} with $\nu=-\nu_\alpha$,
		the ratio in \eqref{parabolic-K1-normalized} equals
		$-\sin(\pi\nu_\alpha)+O(n^{-1})$.}
		Hence, in view
		of \eqref{parabolic-zero-equation},
		\eqref{parabolic-K0-normalized} and
		\eqref{parabolic-K1-normalized}, we conclude that 
			$\eta_n
			=-B_{\alpha,\beta}\sin(\pi\nu_\alpha)
			j_{-\nu_\alpha,n}^{-2\gamma_{\alpha,\beta}}
			+O(n^{-4\gamma_{\alpha,\beta}}+n^{-1-2\gamma_{\alpha,\beta}})$.
		Since $\rho_p=\min\{4\gamma_{\alpha,\beta},1+2\gamma_{\alpha,\beta}\}$, this proves the first expansion in
		\eqref{parabolic2}. 
		Finally, using $\mu_n=-\omega_n^2$, we get
$\mu_n=-(\frac{2-\alpha}{2}j_{-\nu_\alpha,n})^2+\frac{(2-\alpha)^2}{2}B_{\alpha,\beta}
				\sin(\pi\nu_\alpha)j_{-\nu_\alpha,n}^{1-2\gamma_{\alpha,\beta}}
				+O(n^{1-\rho_p})$. 
		The proof is complete.
	\end{proof}

	\begin{proof}[Proof of Proposition~\ref{pro-2-2}]
		We recall the local characteristic equation and eigenvalue
			localization from \cite[Theorem~4.3]{hanyuzuazua2025}. For $k>0$, set
			$t_k:=\frac{2-\beta}{2}j_{\nu_\beta,k}$.
			Near $-it_k$, the characteristic equation is equivalent to
			$\widetilde F(\lambda)=0$, where
			$\widetilde F(\lambda):=\widetilde F_0(\lambda)
			+\widetilde F_1(\lambda)$,
			$\widetilde F_0(\lambda):=
			J_{\nu_\beta}\! (\frac{2i\lambda}{2-\beta})$ and
			\[
			\widetilde F_1(\lambda)
			:=C_{\alpha,\beta}\lambda^{-1}
			(i\sqrt\lambda)^{-2\nu_\alpha}(i\lambda)^{2\nu_\beta}
			\frac{J_{\nu_\alpha}\!(\frac{2i\sqrt\lambda}{2-\alpha})}
			{J_{-\nu_\alpha}\!(\frac{2i\sqrt\lambda}{2-\alpha})}
			J_{-\nu_\beta}\!(\frac{2i\lambda}{2-\beta}).
			\]
			The principal square root and complex powers are used in these
			neighborhoods. There exists $\sigma_h>0$ such that, for every
			sufficiently large $k$,
			$\widetilde F$ has exactly one simple zero $\lambda_k$ in
			$
			B_k:=\{\lambda\in\mathbb C:
			|\lambda+it_k|<\sigma_h k^{-\gamma_{\alpha,\beta}}\}.
			$
			The same argument gives
			$\lambda_k=-it_k+\epsilon_k$, where
			$|\epsilon_k|=O(k^{-\gamma_{\alpha,\beta}})$ and
			$-Ck^{-\gamma_{\alpha,\beta}}\leq\operatorname{Re}\epsilon_k<0$,
			with $C>0$ independent of $k$.
			We refine this estimate to obtain \eqref{hyperbolic}.
		{
		Since $\epsilon_k=O(k^{-\gamma_{\alpha,\beta}})$, Lemma~\ref{lem:bessel-zero-taylor}
		with $\nu=\nu_\beta$, $n=k$ and $h=2i\epsilon_k/(2-\beta)$ gives
		\begin{equation}\label{new-2.16++}
			\frac{\widetilde F_0(\lambda_k)}
			{\frac{2i}{2-\beta}J_{\nu_\beta}'(j_{\nu_\beta,k})}
			=\epsilon_k+O(k^{-2\gamma_{\alpha,\beta}}).
		\end{equation}}
	
		We next estimate $\widetilde F_1(\lambda_k)$.
		{Arguing as in \eqref{modified-ratio-parabolic-ab}, we use
		$J_\nu(iz)=e^{i\pi\nu/2}I_\nu(z)$ at $z=2\sqrt{\lambda}/(2-\alpha)$,
		which lies in a fixed closed subsector of $|\arg z|<\pi/2$ and satisfies
		$\operatorname{Re}z\asymp k^{1/2}$ on $B_k$, to obtain
		$\frac{J_{\nu_\alpha}\!(2i\sqrt{\lambda}/(2-\alpha))}
		{J_{-\nu_\alpha}\!(2i\sqrt{\lambda}/(2-\alpha))}
		=e^{i\pi\nu_\alpha}(1+O(e^{-c\sqrt{k}}))$ for some $c>0$, uniformly on $B_k$,
		where the denominator stays nonzero for sufficiently large $k$.}

		Moreover, since $\lambda_k=-i t_k+O(k^{-\gamma_{\alpha,\beta}})$,
		we have
		$
		\lambda_k^{-1}(i\sqrt{\lambda_k})^{-2\nu_\alpha}
		(i\lambda_k)^{2\nu_\beta}e^{i\pi\nu_\alpha}
		=i e^{i\nu_\alpha\pi/2}t_k^{-\gamma_{\alpha,\beta}}
		\big(1+O(k^{-1-\gamma_{\alpha,\beta}})\big),
		$
		and
		$
		J_{-\nu_\beta}\!(
		\frac{2i\lambda_k}{2-\beta}
		)
		=J_{-\nu_\beta}(j_{\nu_\beta,k})
		+O(k^{-1/2-\gamma_{\alpha,\beta}}).
		$
		Substituting these estimates into $\widetilde F_1$,
		we obtain
		\begin{equation}\label{new-2.17+++}
			\frac{\widetilde F_1(\lambda_k)}
			{\frac{2i}{2-\beta}J_{\nu_\beta}'(j_{\nu_\beta,k})}
			=\frac{(2-\beta)C_{\alpha,\beta}}{2}
			e^{i\nu_\alpha\pi/2}t_k^{-\gamma_{\alpha,\beta}}
			\frac{J_{-\nu_\beta}(j_{\nu_\beta,k})}
			{J_{\nu_\beta}'(j_{\nu_\beta,k})}
			+O(k^{-2\gamma_{\alpha,\beta}}).
		\end{equation}

		{By Lemma~\ref{lem:bessel-zero-taylor} with $\nu=\nu_\beta$
		and $n=k$, the ratio in \eqref{new-2.17+++} is $\sin(\pi\nu_\beta)+O(k^{-1})$.
		Combining \eqref{new-2.16++} and \eqref{new-2.17+++} with
		$\widetilde F_0(\lambda_k)=-\widetilde F_1(\lambda_k)$ then gives}
		$
		\epsilon_k
		=-C_{\alpha,\beta}
		(\frac{2}{2-\beta})^{\gamma_{\alpha,\beta}-1}
		\sin(\pi\nu_\beta)e^{i\nu_\alpha\pi/2}
		j_{\nu_\beta,k}^{-\gamma_{\alpha,\beta}}
		+O(k^{-2\gamma_{\alpha,\beta}}+k^{-1-\gamma_{\alpha,\beta}}).
		$
		Moreover, from the Bessel-zero asymptotics, we have $
		j_{\nu_\beta,k}
		=\pi(k+\frac{\nu_\beta}{2}-\frac14)
		+O(k^{-1}),\ 
		j_{\nu_\beta,k}^{-\gamma_{\alpha,\beta}}
		=\pi^{-\gamma_{\alpha,\beta}}k^{-\gamma_{\alpha,\beta}}+O(k^{-1-\gamma_{\alpha,\beta}})$.
		Thus,
		$
		\lambda_k
		=-i\frac{2-\beta}{2}j_{\nu_\beta,k}
		-A_{\alpha,\beta}e^{i\nu_\alpha\pi/2}k^{-\gamma_{\alpha,\beta}}
		+O(k^{-\rho_h}).
		$
		Since $A_{\alpha,\beta}>0$, $0<\nu_\alpha\leq1/2$ and
		$\rho_h>\gamma_{\alpha,\beta}$, this also gives
		$\operatorname{Re}\lambda_k<0$ for sufficiently large $k$.
		Throughout this calculation, the principal square root
		and consistent local complex powers are used.
		
		Finally, the real coefficients and transmission conditions
		of $\mathcal A$ imply that its point spectrum is invariant
		under complex conjugation.
		For $k<0$, setting $\lambda_k:=\overline{\lambda_{|k|}}$
		therefore gives the conjugate upper-half-plane branch.
		Combining the two branches yields \eqref{hyperbolic}.
		The proof is complete.
	\end{proof}    

\subsection{Boundary traces and component norms}\label{app:branch-traces}

	\begin{proof}[Proof of Lemma~\ref{lem-2-4}]
		\textit{First, we estimate the boundary terms.}
		Choose the local square root so that $i\sqrt{\mu_n}=\omega_n>0$.
		The coefficient formulas following \eqref{eigenvector+},
		together with \eqref{modified-ratio-parabolic-ab}, give $
		|C_3(\mu_n)|
		=B_{\alpha,\beta}^{(p)}\omega_n^{1+\gamma_{\alpha,\beta}}
		\bigl(1+O(e^{-cn^2})\bigr)$. {By \eqref{parabolic2} and the Bessel estimates in the proof of
			Proposition~\ref{pro-2.4},}
		\[
		|J_{\nu_\alpha}\!(\tfrac{2\omega_n}{2-\alpha})|
		=\sin(\pi\nu_\alpha)\sqrt{\frac{2-\alpha}{\pi\omega_n}}
		(1+O(n^{-\tau})),\quad
		I_{-\nu_\beta}\!(\tfrac{2\omega_n^2}{2-\beta})
		=\frac{\sqrt{2-\beta}}{2\sqrt\pi\,\omega_n}
		e^{\frac{2\omega_n^2}{2-\beta}}
		(1+O(n^{-2})).
		\]{Substituting these estimates into \eqref{general-boundary-derivatives}
			proves \eqref{estimate-para-boundary}. In particular,}
		\begin{equation}\label{wave-boundary-small-parabolic}
			|\partial_xu_{\mu_n}(-1)|^2=O(e^{-cn^2}).
		\end{equation}
		
		{\textit{We next estimate the heat component.}
		Take $f=w_{\mu_n}$, $\theta=\alpha$ and $s=\mu_n=-\omega_n^2$
		in Lemma~\ref{lem:degenerate-multipliers}. Since $s$ is real, the mixed term vanishes.
		Substituting the expression for $\int_0^1 x^\alpha|\partial_xw_{\mu_n}|^2\,dx$
		from the real part of the first identity into the second gives}
		\begin{equation}\label{heat-parabolic-multiplier}
			(2-\alpha)\omega_n^2\|w_{\mu_n}\|_{L^2(0,1)}^2
			=|\partial_xw_{\mu_n}(1)|^2+(1-\alpha)\operatorname{Re}[
			(x^\alpha\partial_xw_{\mu_n})(0^+)
			\overline{w_{\mu_n}(0)}].
		\end{equation}
		By flux continuity and $w_{\mu_n}(0)=-\omega_n^2u_{\mu_n}(0)$,
		the expansion~\eqref{2.4} applied to~\eqref{eigenvector+} gives
		\begin{equation}\label{heat-parabolic-interface}
			\begin{aligned}
				(x^\alpha\partial_xw_{\mu_n})(0^+)\overline{w_{\mu_n}(0)}
				&=-\omega_n^2((-x)^\beta\partial_xu_{\mu_n})(0^-)
				\overline{u_{\mu_n}(0)}\\
				&=-(2-\beta)A_\beta^{(p)}\omega_n^2
				\frac{I_{\nu_\beta}\!(\tfrac{2\omega_n^2}{2-\beta})}
				{I_{-\nu_\beta}\!(\tfrac{2\omega_n^2}{2-\beta})}\\
				&=-(2-\beta)A_\beta^{(p)}\omega_n^2
				\bigl(1+O(e^{-cn^2})\bigr),
			\end{aligned}
		\end{equation}
		where the last equality follows from~\eqref{modified-ratio-parabolic-ab}.
		{Substituting \eqref{estimate-para-boundary} and
			\eqref{heat-parabolic-interface} into \eqref{heat-parabolic-multiplier}
			gives} $
		\|w_{\mu_n}\|_{L^2(0,1)}^2
		=\frac{(B_{\alpha,\beta}^{(p)})^2}{\pi}
		\omega_n^{1+2\gamma_{\alpha,\beta}}
		\bigl(1+O(n^{-\tau})\bigr)+O(1).$ {Since $\omega_n\asymp n$ and $1+2\gamma_{\alpha,\beta}>\tau$, we obtain the heat-component estimate in \eqref{estimate-para}.}
		
		{\textit{It remains to estimate the wave components.}
		Apply Lemma~\ref{lem:degenerate-multipliers} with $f(r)=u_{\mu_n}(-r)$,
		$\theta=\beta$ and $s=\mu_n^2=\omega_n^4$.
		By flux continuity, $(r^\beta f')(0^+)=-(x^\alpha\partial_xw_{\mu_n})(0^+)$.
		Using $w_{\mu_n}(0)=-\omega_n^2u_{\mu_n}(0)$ and $v_{\mu_n}=-\omega_n^2u_{\mu_n}$
		in the first identity, we obtain from \eqref{heat-parabolic-interface}} that
		\begin{equation}\label{wave-parabolic-energy}
			\begin{aligned}
				\|u_{\mu_n}\|_{H_{\beta,0}^{1}(-1,0)}^2
				+\|v_{\mu_n}\|_{L^2(-1,0)}^2=(2-\beta)A_\beta^{(p)}+O(e^{-cn^2}).
			\end{aligned}
		\end{equation}
		{The second identity in Lemma~\ref{lem:degenerate-multipliers} gives} 
	$	(1-\beta)\|u_{\mu_n}\|_{H_{\beta,0}^{1}(-1,0)}^2
		-\|v_{\mu_n}\|_{L^2(-1,0)}^2
		=|\partial_xu_{\mu_n}(-1)|^2$.
		{Adding this equality to \eqref{wave-parabolic-energy} and using
		\eqref{wave-boundary-small-parabolic}, we find}
		\[
		\|u_{\mu_n}\|_{H_{\beta,0}^{1}(-1,0)}^2
		=A_\beta^{(p)}+O(e^{-cn^2}),\quad 
		\|v_{\mu_n}\|_{L^2(-1,0)}^2
		=(1-\beta)A_\beta^{(p)}+O(e^{-cn^2}).
		\]{Taking square roots completes the proof.}
	\end{proof}

	\begin{proof}[Proof of Lemma~\ref{l-3-4}]
		By conjugate symmetry it suffices to consider $k>0$.
		We use the principal square root of $\lambda_k$ throughout.
		By~\eqref{hyperbolic},
		\begin{equation}\label{evol_system9+}
			\lambda_k=-i\frac{2-\beta}{2}j_{\nu_\beta,k}+\epsilon_k,\quad
			\epsilon_k=-A_{\alpha,\beta}e^{i\nu_\alpha\pi/2}k^{-\gamma_{\alpha,\beta}}
			+O(k^{-\rho_h}),
		\end{equation}
		where $\rho_h=\gamma_{\alpha,\beta}+\eta$. Thus $|\lambda_k|\asymp k$ and
		$\operatorname{Re}\lambda_k=O(k^{-\gamma_{\alpha,\beta}})$.
		
		\textit{First,	we estimate the boundary traces.} 
		Expanding at $j_{\nu_\beta,k}$ as in the proof of
		Proposition~\ref{pro-2-2} and applying Lemma~\ref{lem:bessel-zero-taylor}
		to the formulas for $C_1(\lambda_k)$ and $\partial_x u_{\lambda_k}(-1)$,
		we obtain
		{
		\begin{equation}\label{C1-hyperbolic-norms}
		\begin{aligned}
			C_1(\lambda_k)
			&=\frac{2iA_{\alpha,\beta}e^{i\nu_\alpha\pi/2}}
			{(2-\beta)\sin(\pi\nu_\beta)}k^{-\gamma_{\alpha,\beta}}
			+O(k^{-\rho_h}),\\
			|\partial_xu_{\lambda_k}(-1)|^2
			&=\frac{(2-\beta)^2}{2}k+O(k^{1-\eta}),
		\end{aligned}
		\end{equation}
		}
		which gives the wave-endpoint estimate in
		\eqref{estimate-hyp-boundary}.
		At the heat endpoint, set $z_k=2i\sqrt{\lambda_k}/(2-\alpha)$.
		Eliminating $C_3(\lambda_k)$ from \eqref{boundary-relations-traces}
		and using the Wronskian \eqref{wronskian-boundary-traces} gives
		\[
		  \partial_x w_{\lambda_k}(1)
		  =\frac{(2-\alpha)\sin(\pi\nu_\alpha)}{\pi}
		    \frac{C_2(\lambda_k)}{J_{-\nu_\alpha}(z_k)} .
		\]
		The coefficient formula following \eqref{eigenvector+} gives
		\[
		  |C_2(\lambda_k)|=
		  \frac{(1-\beta)c_{\nu_\beta,0}^{+}}{(1-\alpha)c_{\nu_\alpha,0}^{+}}
		  \left(\frac{2}{2-\beta}\right)^{\nu_\beta}
		  \left(\frac{2-\alpha}{2}\right)^{\nu_\alpha}
		  |\lambda_k|^{\nu_\beta-\nu_\alpha/2}.
		\]
		As $\arg z_k\to\pi/4$, the dominant
		exponential in \eqref{2.5} yields
		\[
		  |J_{-\nu_\alpha}(z_k)|^{-1}
		  =\sqrt{2\pi|z_k|}\,e^{-|\operatorname{Im}z_k|}
		    \bigl(1+O(k^{-1/2})\bigr).
		\]
		By \eqref{evol_system9+} and Lemma~\ref{lem-2-0},
		$|\lambda_k|=(2-\beta)\pi k/2+O(1)$ and
		$|\operatorname{Im}z_k|=\sqrt{(2-\beta)\pi k}/(2-\alpha)+O(k^{-1/2})$.
		Substitution gives the constant and the relative error in
		\eqref{estimate-hyp-boundary}. The normalization in \eqref{phi_k^w}
		divides the trace by a factor of order $k^{1/2}$, so its algebraic
		power becomes $1/4-\gamma_{\alpha,\beta}/2$, as in
		Table~\ref{tab:spectral-traces}.

		{\textit{We next estimate the wave components.}
		The expansion at zero in \eqref{2.4}, together with \eqref{eigenvector+},
		gives the interface values}
		\begin{equation}\label{new-2.25++}
			\begin{cases}
			\begin{aligned}
				&((-x)^\beta\partial_xu_{\lambda_k})(0^-)
				\!=\!-(1\!-\!\beta)c_{\nu_\beta,0}^{+}
				(\tfrac{2i\lambda_k}{2-\beta})^{\nu_\beta},\;
				u_{\lambda_k}(0)
				\!=\!C_1(\lambda_k)c_{\nu_\beta,0}^{-}
				(\tfrac{2i\lambda_k}{2-\beta})^{-\nu_\beta},\\
				&((-x)^\beta\partial_xu_{\lambda_k})(0^-)
				\overline{u_{\lambda_k}(0)}=O(k^{-\gamma_{\alpha,\beta}}).
			\end{aligned}
			\end{cases}
		\end{equation}
		{
		Apply Lemma~\ref{lem:degenerate-multipliers} with
		$f(r)=u_{\lambda_k}(-r)$, $\theta=\beta$ and $s=\lambda_k^2$.
		Since $(r^\beta f')(0^+)=-((-x)^\beta\partial_xu_{\lambda_k})(0^-)$,
		the real part of the first identity and \eqref{new-2.25++} give
		\begin{equation}\label{hyp-wave-energy-3}
			\|u_{\lambda_k}\|_{H_{\beta,0}^1(-1,0)}^2
			=-\operatorname{Re}(\lambda_k^2)\|u_{\lambda_k}\|_{L^2(-1,0)}^2
			+O(k^{-\gamma_{\alpha,\beta}}).
		\end{equation}
		Eliminating $\operatorname{Re}(\lambda_k^2)\|u_{\lambda_k}\|_{L^2(-1,0)}^2$
		between the two identities yields}
		{\begin{equation}\label{hyp-wave-rellich}
			\begin{aligned}
				&(2-\beta)\|u_{\lambda_k}\|_{H_{\beta,0}^{1}(-1,0)}^2
				=|\partial_xu_{\lambda_k}(-1)|^2\\[-2pt]
				&\quad+\operatorname{Re}[((-x)^\beta\partial_xu_{\lambda_k})(0^-)
				\overline{u_{\lambda_k}(0)}]+2\operatorname{Im}(\lambda_k^2)
				\operatorname{Im}\!\int_{-1}^0
				xu_{\lambda_k}\overline{\partial_xu_{\lambda_k}}\,dx.
			\end{aligned}
		\end{equation}}{Using the Cauchy--Schwarz and Young inequalities,
			we see from \eqref{hyp-wave-energy-3} that}
		\[
		\begin{aligned}
			|2\operatorname{Im}(\lambda_k^2)
			\operatorname{Im}\int_{-1}^0xu_{\lambda_k}
			\overline{\partial_xu_{\lambda_k}}\,dx|
			&\leq4|\operatorname{Re}\lambda_k|\,|\lambda_k|
			\|u_{\lambda_k}\|_{L^2(-1,0)}
			\|u_{\lambda_k}\|_{H_{\beta,0}^{1}(-1,0)}\\
			&\leq Ck^{-\gamma_{\alpha,\beta}}
			\|u_{\lambda_k}\|_{H_{\beta,0}^{1}(-1,0)}^2
			+Ck^{-2\gamma_{\alpha,\beta}}.
		\end{aligned}
		\]{This combined with \eqref{new-2.25++} in \eqref{hyp-wave-rellich}  yields} $
		(2-\beta-Ck^{-\gamma_{\alpha,\beta}})
		\|u_{\lambda_k}\|_{H_{\beta,0}^{1}(-1,0)}^2\leq Ck$. Hence, $
		\|u_{\lambda_k}\|_{H_{\beta,0}^{1}(-1,0)}^2=O(k)$ and so
		$
		\begin{aligned}
			|2\operatorname{Im}(\lambda_k^2)
			\operatorname{Im}\int_{-1}^0xu_{\lambda_k}
			\overline{\partial_xu_{\lambda_k}}\,dx|=O(k^{1-\gamma_{\alpha,\beta}})
		\end{aligned}$.
		{Set $\eta=\min\{\gamma_{\alpha,\beta},1\}$.
		Then the second estimate in \eqref{estimate-hyp-boundary} and \eqref{new-2.25++} give
		$
		\|u_{\lambda_k}\|_{H_{\beta,0}^{1}(-1,0)}^2=\frac{2-\beta}{2}\,k+O(k^{1-\eta}).
		$} {Since $v_{\lambda_k}=\lambda_ku_{\lambda_k}$ and
		$-\operatorname{Re}(\lambda_k^2)/|\lambda_k|^2
		=1+O(k^{-2-2\gamma_{\alpha,\beta}})$,
		\eqref{hyp-wave-energy-3} and the bound
		$\|u_{\lambda_k}\|_{H_{\beta,0}^1(-1,0)}^2=O(k)$ give}
$			\|v_{\lambda_k}\|_{L^2(-1,0)}^2
			=\|u_{\lambda_k}\|_{H_{\beta,0}^{1}(-1,0)}^2
			+O(k^{-\gamma_{\alpha,\beta}})=\frac{2-\beta}{2}\,k+O(k^{1-\eta})$.
		This gives the first two estimates in \eqref{estimate-hyp+}.

		{\textit{Finally, we estimate the heat component.}
		For $f=w_{\lambda_k}$, $\theta=\alpha$ and $s=\lambda_k$, we take the
		imaginary part of the first identity in Lemma~\ref{lem:degenerate-multipliers}.
		Using $w_{\lambda_k}(0)=\lambda_ku_{\lambda_k}(0)$ and
		$(x^\alpha\partial_x w_{\lambda_k})(0^+)
		=((-x)^\beta\partial_x u_{\lambda_k})(0^-)$, we obtain from \eqref{new-2.25++}}
$$
			\|w_{\lambda_k}\|_{L^2(0,1)}^2 =(1-\beta)c_{\nu_\beta,0}^{+}c_{\nu_\beta,0}^{-}\times\operatorname{Im}[ \frac{\overline{\lambda_k}}{\operatorname{Im}\lambda_k} \overline{C_1(\lambda_k)} (\frac{i\lambda_k}{\overline{i\lambda_k}})^{\nu_\beta} ].
$$
		By~\eqref{evol_system9+},
		$
		\frac{\overline{\lambda_k}}{\operatorname{Im}\lambda_k}
		=-i+O(k^{-1-\gamma_{\alpha,\beta}}),\quad
		(\frac{i\lambda_k}{\overline{i\lambda_k}})^{\nu_\beta}
		=1+O(k^{-1-\gamma_{\alpha,\beta}}).
		$
		Substituting the expansion of $C_1(\lambda_k)$ in~\eqref{C1-hyperbolic-norms}
		and using $\operatorname{Im}(-e^{-i\nu_\alpha\pi/2})=\sin(\nu_\alpha\pi/2)$, we obtain $
		\|w_{\lambda_k}\|_{L^2(0,1)}^2
		=A_{\alpha,\beta}^{(h)}k^{-\gamma_{\alpha,\beta}}
		+o(k^{-\gamma_{\alpha,\beta}}).$
		This completes the proof.
	\end{proof}

\Needspace{6\baselineskip}
\section{Proofs for the Riesz basis construction}\label{app:riesz}

\subsection{Reference modes and the uniform Gramian bound}\label{app:riesz-gram}

	\begin{proof}[Proof of Lemma~\ref{l-4-1}]
		By the Dirichlet Sturm--Liouville expansion in
		\cite{Cannarsa_MCRF2017}, after the reflection $x\mapsto-x$
		and the normalization in \eqref{GkHk}, the family
		$\{\sqrt2\,H_{\beta,k}^{0}\}_{k\geq1}$ is an orthonormal
		basis of $L^2(-1,0)$.
		Then the weighted Green identity and this $L^2$ completeness show that
		$\{\sqrt2\,G_{\beta,k}^{0}\}_{k\geq1}$ is an orthonormal basis of
		$\{\mathbf{u}\in H_{\beta,0}^{1}(-1,0):\mathbf{u}(0)=0\}$.
		In particular, $
		\|G_{\beta,k}^{0}\|_{H_{\beta,0}^{1}}^2
		=\|H_{\beta,k}^{0}\|_{L^2}^2=\frac12,
		\ k\in\mathbb Z^*.$
		Since $G_{\beta,-k}^{0}=G_{\beta,k}^{0}$ and
		$H_{\beta,-k}^{0}=-H_{\beta,k}^{0}$, the two scalar bases yield
		an orthonormal basis $\{\Phi_{\beta,k}^{0}\}_{k\in\mathbb Z^*}$
		for the wave states satisfying $\mathbf{u}(0)=0$.
		
		{It remains to account for the displacement trace at $x=0$.
		By \eqref{GkHk}, $H_{\beta,0}^{0}=0$ and
		$(-x)^\beta\partial_xG_{\beta,0}^{0}=\sqrt{1-\beta}$.
		Hence $\|\Phi_{\beta,0}^{0}\|_{\mathcal H}^2
		=(1-\beta)\int_{-1}^0(-x)^{-\beta}\,dx=1$.
		For $\mathbf u\in H_{\beta,0}^{1}(-1,0)$ with $\mathbf u(0)=0$,
		we have $
		\int_{-1}^{0}(-x)^\beta\partial_x\mathbf u\,
		\overline{\partial_xG_{\beta,0}^{0}}\,dx
		=\sqrt{1-\beta}[\mathbf u(0)-\mathbf u(-1)]=0$.
		Thus $\Phi_{\beta,0}^{0}$ is orthogonal to all the modes with $k\neq0$. Since $G_{\beta,0}^{0}(0)=1/\sqrt{1-\beta}$, an arbitrary wave state
		$(\mathbf u,\mathbf v,0)$ can be written as
		$(\mathbf u,\mathbf v,0)=\sqrt{1-\beta}\,\mathbf u(0)\Phi_{\beta,0}^{0}
		+(\mathbf u-\sqrt{1-\beta}\,\mathbf u(0)G_{\beta,0}^{0},\mathbf v,0)$.
		The displacement of the second summand vanishes at $x=-1$ and $x=0$,
		so this summand belongs to the closed span of the modes with $k\neq0$.
		We conclude that $\{\Phi_{\beta,k}^{0}\}_{k\in\mathbb Z}$ is an
		orthonormal basis of $H_{\beta,0}^{1}(-1,0)\times L^2(-1,0)\times\{0\}$.

		The orthogonal complement of the wave subspace in $\mathcal H$ is
		$\{0\}\times\{0\}\times L^2(0,1)$, with orthonormal basis
		$\{\Psi_{\alpha,n}^{0}\}_{n\geq1}$. Therefore, the union of the two reference families is an orthonormal basis of $\mathcal H$.}
	\end{proof}

The off-diagonal terms in the Gram matrix are estimated with the following Hilbert inequalities.

	\begin{lemma}[\cite{hardy}]\label{lem:classical-Hilbert-matrices}
		Let $N_0\geq1$. The matrices
		$
		\mathbf H^-:=(\frac1{n-m})_{\substack{m,n\geq N_0\\m\ne n}},
		\;
		\mathbf H^+:=(\frac1{n+m})_{m,n\geq N_0},
		$
		where the diagonal of $\mathbf H^-$ is zero, satisfy
		\[
		|\sum_{m,n\geq N_0}(\mathbf H^\pm)_{mn}
		c_n\overline{d_m}|
		\leq\pi(\sum_{n\geq N_0}|c_n|^2)^{1/2}
		(\sum_{m\geq N_0}|d_m|^2)^{1/2}
		\]
		for all finitely supported complex sequences. In particular, their
		$\ell^2$ operator norms are at most $\pi$, independently of $N_0$.
	\end{lemma}

	\begin{proof}[Proof of Lemma~\ref{lem-4-2}]
		We prove the estimate for $\mathbf{A}^\theta_{\rho,n}$;
		the proof for $\mathbf{B}^\theta_{\rho,n}$ is similar.
		{For fixed $\theta\in[0,1]$, define the Gram matrix
		$\mathbf G_\rho=(G_\rho^{mn})_{m,n\geq N}$.
		The change of variables $t=x^{\frac{2-\alpha}{2}}$ gives
		\begin{equation}\label{new-3.3}
			\begin{aligned}
			G_\rho^{mn}&:=\langle\sqrt n\,\mathbf{A}^\theta_{\rho,n},
			\sqrt m\,\mathbf{A}^\theta_{\rho,m}\rangle_{L^2(0,1)}=\frac{2\sqrt{nm}}{2-\alpha}
			\int_0^1tJ_\rho(s_n^\theta t)
			\overline{J_\rho(s_m^\theta t)}\,dt.
			\end{aligned}
		\end{equation}}
		For every finitely supported sequence
		$\mathbf c=\{c_n\}_{n\geq N}$, it follows that
		\[
		\begin{aligned}
			\|\sum_{n\geq N}c_n\sqrt n\,\mathbf{A}^\theta_{\rho,n}\|_{L^2(0,1)}^2
			&=\sum_{n\geq N}G_\rho^{nn}|c_n|^2
			+\sum_{\substack{m,n\geq N\\m\ne n}}
			G_\rho^{mn}c_n\overline{c_m}.
		\end{aligned}
		\]
		Here the quadratic form is understood as a finite sum on the support
		of $\mathbf c$.
		
		We now estimate the diagonal and off-diagonal sums
		in turn.
		
		\vspace{0.1cm}
		{\bf Step 1. The diagonal terms.}
		Choose $N_0$ sufficiently large that $|\delta_n|\leq1/4$ for
		$n\geq N_0$, and take $N\geq N_0$.
		Since $s_n^\theta=s_n^0+\theta\delta_n$ and
		$s_n^0=j_{-\nu_\alpha,n}$, the zero asymptotics give
		$
		s_n^\theta=\pi(n-\frac{\nu_\alpha}{2}-\frac14)
		+\theta\delta_n+O(n^{-1}),\quad |s_n^\theta|\asymp n,
		$
		uniformly for $\theta\in[0,1]$.
		These arguments lie in the right half-plane and in a fixed
		horizontal strip, where we use the principal branch of $J_\rho$.
		By the power series at zero and the large-argument estimates
		\eqref{2.5}, we have
		$
		|J_\rho(s_n^\theta t)|\leq C
		\begin{cases}
			(nt)^\rho,&0<t\leq n^{-1},\\
			(nt)^{-1/2},&n^{-1}\leq t\leq1.
		\end{cases}$ 
		Moreover, since $|s_n^\theta|\asymp n$, we must have
		{
		\begin{equation}\label{new-3.7}
			\sup_{n\geq N_0,\,\theta\in[0,1]}
			\sqrt n\bigl(|J_\rho(s_n^\theta)|+|J'_\rho(s_n^\theta)|\bigr)\leq\hat C,
		\end{equation}
		}
		where $\hat C$ is a uniform bound, independent of $n,N_0,\theta$.
		As $\rho>-1$, we can split the integral in \eqref{new-3.3} at
		$t=n^{-1}$ to compute that
		\[
		0\leq G_\rho^{nn} =\frac{2n}{2-\alpha}\int_0^1t|J_\rho(s_n^\theta t)|^2\,dt\leq Cn(n^{2\rho}\int_0^{1/n}t^{2\rho+1}\,dt +\frac1n\int_{1/n}^1dt)\leq C.
		\]
		Thus the diagonal sum satisfies
		\begin{equation}\label{new-3.9--}
			0\leq\sum_{n\geq N}G_\rho^{nn}|c_n|^2
			\leq C\sum_{n\geq N}|c_n|^2.
		\end{equation}
		
		\vspace{0.1cm}
		{\bf Step 2.  The off-diagonal terms.}
		For $m\ne n$, we use the Lommel integral formula
		\cite{Lebedev1972Bessel}, with the conjugate of the second parameter:
		\[
		\begin{aligned}
			\int_0^1tJ_\rho(s_n^\theta t)
			\overline{J_\rho(s_m^\theta t)}\,dt=\frac{\overline{s_m^\theta}J_\rho(s_n^\theta)
				\overline{J'_\rho(s_m^\theta)}
				-s_n^\theta J'_\rho(s_n^\theta)
				\overline{J_\rho(s_m^\theta)}}
			{(s_n^\theta)^2-\overline{s_m^\theta}^{\,2}}.
		\end{aligned}
		\]
		For negative orders, the boundary term at zero requires care.
		The power series for $J_\rho$ gives
		$t\partial_t J_\rho(s_n^\theta t)=\rho J_\rho(s_n^\theta t)+O(t^{\rho+2})$
		as $t\downarrow0$, and likewise for the conjugate factor.
		The terms of order $t^{2\rho}$ in the boundary expression cancel,
		leaving $O(t^{2\rho+2})$, which tends to zero for every $\rho>-1$.
		Substitution into~\eqref{new-3.3} and partial fractions give
		\begin{equation}\label{new-3.4}
			G_\rho^{mn}=\frac{\sqrt{nm}}{2-\alpha}[
			\frac{J_\rho(s_n^\theta)\overline{J'_\rho(s_m^\theta)}
				-J'_\rho(s_n^\theta)\overline{J_\rho(s_m^\theta)}}
			{s_n^\theta-\overline{s_m^\theta}}-\frac{J_\rho(s_n^\theta)\overline{J'_\rho(s_m^\theta)}
				+J'_\rho(s_n^\theta)\overline{J_\rho(s_m^\theta)}}
			{s_n^\theta+\overline{s_m^\theta}}
			].
		\end{equation}
		By the zero asymptotics in Step~1, after increasing $N_0$ if necessary,
		$
		|s_n^\theta-\overline{s_m^\theta}|\geq c|n-m|,
		\quad
		|s_n^\theta+\overline{s_m^\theta}|\geq c(n+m),
		\quad m\ne n.
		$
		Hence,
		{
		\begin{align}
			&\frac{1}{s_n^\theta-\overline{s_m^\theta}}=\frac{1}{\pi(n-m)}+R^-_{mn},
			\quad |R^-_{mn}|\leq C(n-m)^{-2},\quad m\ne n,
			\label{new-3.5}\\
			&\frac{1}{s_n^\theta+\overline{s_m^\theta}}=\frac{1}{\pi(n+m)}+R^+_{mn},
			\quad |R^+_{mn}|\leq C(n+m)^{-2}.
			\label{new-3.5+}
		\end{align}
		}
		These bounds are uniform in $\theta$, $m$, and $n$.
		Inserting them into \eqref{new-3.4} splits the off-diagonal sum into
		two principal terms involving the Hilbert kernels and two remainder
		terms involving $R^-_{mn}$ and $R^+_{mn}$.
		
		For the principal terms, apply Lemma~\ref{lem:classical-Hilbert-matrices} with
		$\sqrt n\,J_\rho(s_n^\theta)c_n$ and $\sqrt n\,J'_\rho(s_n^\theta)c_n$
		as the two sequences, in both orders. This bounds the
		$(n-m)^{-1}$ term by $C\sum_{n\geq N}|c_n|^2$.
		For the principal term involving $(n+m)^{-1}$, we use the same lemma 
		and subtract the diagonal of the full sum
		{
		\[
		\begin{aligned}
			&\Bigl|\sum_{m,n\geq N,\,m\ne n}
			\tfrac{\sqrt{nm}\,c_n\overline{c_m}}{\pi(n+m)}
			\bigl[J_\rho(s_n^\theta)\overline{J'_\rho(s_m^\theta)}
			+J'_\rho(s_n^\theta)\overline{J_\rho(s_m^\theta)}\bigr]\Bigr|\\[-2pt]
			&\quad\leq \Bigl|\sum_{m,n\geq N}
			\tfrac{\sqrt{nm}\,c_n\overline{c_m}}{\pi(n+m)}
			\bigl[J_\rho(s_n^\theta)\overline{J'_\rho(s_m^\theta)}
			+J'_\rho(s_n^\theta)\overline{J_\rho(s_m^\theta)}\bigr]\Bigr|\\[-2pt]
			&\qquad+\tfrac1\pi\Bigl|\sum_{n\geq N}|c_n|^2
			\operatorname{Re}[J_\rho(s_n^\theta)\overline{J'_\rho(s_n^\theta)}]\Bigr|
			\leq C\sum_{n\geq N}|c_n|^2.
		\end{aligned}
		\]
		}
		Here the full sum is bounded by the Hilbert inequality and
		\eqref{new-3.7}, while the diagonal sum is bounded by
		$C\sum_{n\geq N}|c_n|^2/n$.
		Therefore both principal terms satisfy the required estimate.
		
		For the kernels $R^-_{mn}$ and $R^+_{mn}$, we use the Schur test
		\cite{Schur1911}. By \eqref{new-3.5} and \eqref{new-3.5+},
		{
		\[
		\begin{aligned}
			&\sup_{n\geq N}\!\sum_{m\geq N,\,m\ne n}|R^-_{mn}|
			\leq C\sum_{h\in\mathbb Z^*}h^{-2}<\infty,\\[-2pt]
			&\sup_{n\geq N}\!\sum_{m\geq N,\,m\ne n}|R^+_{mn}|
			\leq C\sup_{n\geq N}\!\sum_{m\geq N}(n+m)^{-2}
			\leq C\sum_{h\geq1}h^{-2}<\infty.
		\end{aligned}
		\]
		}
		Since these upper bounds are symmetric in $m$ and $n$, the column
		sums satisfy $
		\sup_{m\geq N}\sum_{\substack{n\geq N\\n\ne m}}|R^\pm_{mn}|
		\leq C$. Together with \eqref{new-3.7}, these estimates give
		{
		\[
		\begin{aligned}
			&|\sum_{m,n\geq N,\,m\ne n}
			R^\pm_{mn}\sqrt{nm}\,c_n\overline{c_m}
			[J_\rho(s_n^\theta)\overline{J'_\rho(s_m^\theta)}
			\pm J'_\rho(s_n^\theta)\overline{J_\rho(s_m^\theta)}]|\\[-2pt]
			&\leq C\sum_{m,n\geq N,\,m\ne n}
			|R^\pm_{mn}|\,|c_n|\,|c_m|\leq\tfrac C2\sum_{m,n\geq N,\,m\ne n}
			|R^\pm_{mn}|\bigl(|c_n|^2+|c_m|^2\bigr)
			\leq C\sum_{n\geq N}|c_n|^2.
		\end{aligned}
		\]
		}
		Putting the principal and remainder estimates into \eqref{new-3.4},
		we conclude that
		\begin{align}\label{new-3.13++}
			|\sum_{\substack{m,n\geq N\\m\ne n}}
			G_\rho^{mn}c_n\overline{c_m}|
			\leq C\sum_{n\geq N}|c_n|^2.
		\end{align}
		Combining~\eqref{new-3.9--} and~\eqref{new-3.13++} gives
		\[
		\|\sum_{n\geq N}c_n\sqrt n\,\mathbf{A}^\theta_{\rho,n}\|_{L^2(0,1)}^2
		=\langle\mathbf G_\rho\mathbf c,\mathbf c\rangle_{\ell^2}
		\leq C\sum_{n\geq N}|c_n|^2.
		\]
		The constant is independent of $\theta$, $N$, and the support of
		$\mathbf c$. Since the Gram matrix is positive and Hermitian, this
		bound also gives its unique bounded extension to $\ell^2$ by density.
		Finally, the Bessel derivative asymptotics at the zeros give
		$|J'_{-\nu_\alpha}(s_n^0)|\asymp n^{-1/2}$ and
		$|J'_{\nu_\beta}(r_n^0)|\asymp n^{-1/2}$, where
		$r_n^0=j_{\nu_\beta,n}$.
		Since both denominators are of order $n^{-1/2}$, dividing by
		them gives a factor of order $\sqrt n$. The last assertion for the Bessel family
		$\{\mathbf{B}^\theta_{\rho,n}\}_{n\geq N}$
		then follows from the preceding estimates.
	\end{proof}

\subsection{Comparison on the parabolic branch}\label{app:riesz-parabolic}

	\begin{proof}[Proof of Proposition~\ref{pro-4-1}]
		Our idea is to use~\eqref{uniform-bessel-synthesis} along the segment
		from $j_{-\nu_\alpha,n}$ to $2\omega_n/(2-\alpha)$ to estimate the
		heat component. The two wave components are square summable after
		normalization.

		\vspace{0.1cm}
		{\bf Step 1.  Estimates for the coefficients.}
		Choose the local square root so that $i\sqrt{\mu_n}=\omega_n>0$.
		The coefficient formulas in \eqref{eigenvector+} give
		\[
		C_3(\mu_n) =e^{-i\pi\nu_\beta/2}B_{\alpha,\beta}^{(p)} \omega_n^{1+\gamma_{\alpha,\beta}} \frac{I_{\nu_\beta}\!(\frac{2\omega_n^2}{2-\beta})} {I_{-\nu_\beta}\!(\frac{2\omega_n^2}{2-\beta})},\quad \frac{C_2(\mu_n)}{C_3(\mu_n)} =-C_{\alpha,\beta}\omega_n^{-2\gamma_{\alpha,\beta}} \frac{I_{-\nu_\beta}\!(\frac{2\omega_n^2}{2-\beta})} {I_{\nu_\beta}\!(\frac{2\omega_n^2}{2-\beta})}.
		\]
		Thus using \eqref{modified-ratio-parabolic-ab} yields
		$|C_3(\mu_n)|\asymp n^{1+\gamma_{\alpha,\beta}}$ and
		$C_2(\mu_n)/C_3(\mu_n)=O(n^{-2\gamma_{\alpha,\beta}})$.
		In particular, by \eqref{parabolic-derivative},
		$\big|J'_{-\nu_\alpha}(s_n^0)\big|\asymp n^{-1/2}$.
		Consequently, Lemma~\ref{lem-4-2} also implies that there exists a uniform Bessel bound
		for $\mathbf{A}_{\rho,n}^{\theta}$ divided by
		$\sqrt{\frac1{2-\alpha}}\,
		\big|J'_{-\nu_\alpha}(s_n^0)\big|$.
		
		\vspace{0.1cm}
		{\bf Step 2.  Estimates for the wave components.}
		By Lemma~\ref{lem-2-4}, both wave component norms in
		\eqref{estimate-para} are bounded. Using the normalization \eqref{psi_n^p} and the coefficient
		estimates obtained in Step~1, we obtain
		$\|U_n^p\|_{H_{\beta,0}^{1}(-1,0)}
		+\|V_n^p\|_{L^2(-1,0)}
		=O\bigl(n^{-\frac12-\gamma_{\alpha,\beta}}\bigr)$.
		It follows that
		\[
		\sum_{n\geq N_1}(
		\|U_n^p\|_{H_{\beta,0}^{1}(-1,0)}^2
		+\|V_n^p\|_{L^2(-1,0)}^2)
		\leq C\sum_{n\geq N_1}n^{-1-2\gamma_{\alpha,\beta}}
		\leq C N_1^{-2\gamma_{\alpha,\beta}}.
		\]
		Hence Cauchy--Schwarz yields
		\begin{equation}\label{new-4.10}
			\begin{aligned}
				\|\sum_{n\geq N_1}c_nU_n^p\|_{H_{\beta,0}^{1}(-1,0)}^2
				+\|\sum_{n\geq N_1}c_nV_n^p\|_{L^2(-1,0)}^2\leq C N_1^{-2\gamma_{\alpha,\beta}}
				\sum_{n\geq N_1}|c_n|^2.
			\end{aligned}
		\end{equation}
		
		\vspace{0.1cm}
		{\bf Step 3.  Estimates for the heat component error.}
		{Recall that $s_n^0=j_{-\nu_\alpha,n}$, $s_n^1=2\omega_n/(2-\alpha)$,
		and $s_n^\theta=s_n^0+\theta(s_n^1-s_n^0)$. By \eqref{parabolic2},
		$s_n^1-s_n^0=O(n^{-2\gamma_{\alpha,\beta}})$ and $|s_n^\theta|\asymp n$
		uniformly for $\theta\in[0,1]$. Using \eqref{eigenvector+} and
		\eqref{psi_n^p}, we obtain
		\[
		\begin{aligned}
			W_n^p-E_{\alpha,n}^{0}
			&=
			\underbrace{
				\frac{\mathbf A_{-\nu_\alpha,n}^{1}
					-\mathbf A_{-\nu_\alpha,n}^{0}}
				{\sqrt{\frac1{2-\alpha}}\,
					|J'_{-\nu_\alpha}(s_n^0)|}
			}_{=:I_{1,n}}
			+
			\underbrace{
				\frac{C_2(\mu_n)}{C_3(\mu_n)}
				\frac{\mathbf A_{\nu_\alpha,n}^{1}}
				{\sqrt{\frac1{2-\alpha}}\,
					|J'_{-\nu_\alpha}(s_n^0)|}
			}_{=:I_{2,n}}.
		\end{aligned}
		\]
		}
		{For $I_{1,n}$, the fundamental theorem of calculus in $\theta$
		and the recurrence
		$J'_{-\nu_\alpha}(z)=-\nu_\alpha J_{-\nu_\alpha}(z)/z-J_{1-\nu_\alpha}(z)$ give
		\[
		\begin{aligned}
			&\mathbf A_{-\nu_\alpha,n}^{1}(x)-\mathbf A_{-\nu_\alpha,n}^{0}(x)
			=\int_0^1\partial_\theta\mathbf A_{-\nu_\alpha,n}^{\theta}(x)\,d\theta\\
			&\quad=-(s_n^1-s_n^0)\biggl[\nu_\alpha\int_0^1
			\frac{\mathbf A_{-\nu_\alpha,n}^\theta(x)}{s_n^\theta}\,d\theta
			+x^{(2-\alpha)/2}\int_0^1\mathbf A_{1-\nu_\alpha,n}^\theta(x)\,d\theta\biggr].
		\end{aligned}
		\]
		The perturbation $\theta(s_n^1-s_n^0)$ tends to zero uniformly in
		$\theta$. Thus, for sufficiently large $N_1$, the normalized estimate
		in Lemma~\ref{lem-4-2} applies to both orders $\rho=-\nu_\alpha$
		and $\rho=1-\nu_\alpha$. We use it with coefficients
		$c_n(s_n^1-s_n^0)/s_n^\theta$ in the first integral and
		$c_n(s_n^1-s_n^0)$ in the second. The estimate $|s_n^\theta|\asymp n$ gives
		$|c_n(s_n^1-s_n^0)/s_n^\theta|\leq Cn^{-1}|c_n(s_n^1-s_n^0)|$
		uniformly in $\theta$. Since $x^{(2-\alpha)/2}\leq1$ on $(0,1)$,
		Minkowski's integral inequality yields
		\[
		\|\sum_{n\geq N_1} c_n I_{1,n}\|_{L^2(0,1)}^2
		\leq C\sum_{n\geq N_1}|c_n|^2|s_n^1-s_n^0|^2.
		\]
		For $I_{2,n}$, the same normalized estimate with $\rho=\nu_\alpha$
		and $\theta=1$ applies to the coefficients
		$c_n C_2(\mu_n)/C_3(\mu_n)$. It gives
		\[
		\|\sum_{n\geq N_1} c_n I_{2,n}\|_{L^2(0,1)}^2
		\leq C\sum_{n\geq N_1}|c_n|^2|C_2(\mu_n)/C_3(\mu_n)|^2.
		\]
		Both constants are independent of $N_1$ and the support of $\{c_n\}$.
		The bounds on $s_n^1-s_n^0$ above and on $C_2(\mu_n)/C_3(\mu_n)$
		in Step~1 give a factor $N_1^{-4\gamma_{\alpha,\beta}}$ in each
		squared estimate. We have
		}
		\begin{equation}\label{new-3.24}
			\|
			\sum_{n\geq N_1}c_n
			\bigl(W_n^p-E_{\alpha,n}^{0}\bigr)
			\|_{L^2(0,1)}^2
			\leq C N_1^{-4\gamma_{\alpha,\beta}}
			\sum_{n\geq N_1}|c_n|^2.
		\end{equation}

		Finally, by \eqref{new-4.10}, \eqref{new-3.24} and the definition of
		$\mathcal H$, the left-hand side of \eqref{L2-Riesz} is bounded by
		$C(N_1^{-2\gamma_{\alpha,\beta}}+N_1^{-4\gamma_{\alpha,\beta}})
		\sum_{n\geq N_1}|c_n|^2$.
		Since $\gamma_{\alpha,\beta}>0$, we may enlarge $N_1$ so that
		$\varepsilon_p:=C(N_1^{-2\gamma_{\alpha,\beta}}
		+N_1^{-4\gamma_{\alpha,\beta}})<1/2$.
		This proves \eqref{L2-Riesz}.
	\end{proof}

\subsection{Comparison on the hyperbolic branch}\label{app:riesz-hyperbolic}

	\begin{proof}[Proof of Proposition~\ref{pro-4-2}]

		\vspace{0.1cm}
		{\bf Step 1.  Estimates for the coefficients.}
		Since the operator has real coefficients, the vectors
		$\Phi_{-k}^h=\overline{\Phi_k^h}$ in \eqref{phi_k^w} are
		eigenvectors associated with
		$\lambda_{-k}=\overline{\lambda_k}$.
		We first consider $k>0$ and return to the negative indices
		at the end of the proof.
		Recall that $C_1(\lambda_k)
		=-\frac{J_{\nu_\beta}(r_k^1)}{J_{-\nu_\beta}(r_k^1)}$ and 
		\[
		r_k^0=j_{\nu_\beta,k},\qquad
		r_k^1 =j_{\nu_\beta,k}+\frac{2i\epsilon_k}{2-\beta},\qquad
		r_k^\theta=r_k^0+\theta(r_k^1-r_k^0),\quad 0\leq\theta\leq1.
		\]Thus, \eqref{hyperbolic} and \eqref{C1-hyperbolic-norms} give
		$
		r_k^1-r_k^0=\frac{2i\epsilon_k}{2-\beta},\quad
		|r_k^1-r_k^0|+|C_1(\lambda_k)|+|\epsilon_k|
		\leq Ck^{-\gamma_{\alpha,\beta}}.
		$
		Moreover, the Bessel-zero asymptotics imply $
		|r_k^\theta|\asymp r_k^0\asymp k$, $|\lambda_k|\asymp k$,
		$|J'_{\nu_\beta}(r_k^0)|\asymp k^{-1/2}$ uniformly for $\theta\in[0,1]$.
		In particular, $
		\sqrt{\frac{2-\beta}{2}}\,
		r_k^0|J'_{\nu_\beta}(r_k^0)|\asymp k^{1/2}$.
		
		\vspace{0.1cm}
		{\bf Step 2.  Estimates for  the heat component.}
		By \eqref{estimate-hyp+}, we have
		$\|W_k^h\|_{L^2(0,1)}^2=\frac{\|w_{\lambda_k}\|_{L^2(0,1)}^2}
			{\frac{2-\beta}{2}(r_k^0)^2
				|J'_{\nu_\beta}(r_k^0)|^2}
			\leq Ck^{-1-\gamma_{\alpha,\beta}}$. 
		Since $\gamma_{\alpha,\beta}>0$, it follows that $
		\sum_{k\geq K_1}\|W_k^h\|_{L^2(0,1)}^2
		\leq C\sum_{k\geq K_1}k^{-1-\gamma_{\alpha,\beta}}
		\leq C K_1^{-\gamma_{\alpha,\beta}}.$
		Hence the  Cauchy--Schwarz inequality yields
		\begin{equation}\label{Wk-est}
			\|\sum_{k\geq K_1}c_kW_k^h\|_{L^2(0,1)}^2
			\leq C K_1^{-\gamma_{\alpha,\beta}}
			\sum_{k\geq K_1}|c_k|^2.
		\end{equation}

		{\bf Step 3.  Estimates for  the wave  displacement error.}
		{Since $r_k^1-r_k^0=o(1)$, we use the normalized estimate of
		Lemma~\ref{lem-4-2} for $\rho=\nu_\beta-1,\nu_\beta,1-\nu_\beta$.
		Applying it to $c_k/r_k^0$ and using $r_k^0\asymp k$, we obtain
		\begin{equation}\label{hyperbolic-normalized-bessel}
			\|\sum_{k\geq K_1}c_k
			\frac{\mathbf B_{\rho,k}^{\theta}}
			{\sqrt{\frac{2-\beta}{2}}\,r_k^0|J'_{\nu_\beta}(r_k^0)|}
			\|_{L^2(0,1)}^2
			\leq C\sum_{k\geq K_1}\frac{|c_k|^2}{k^2},\ \mbox{for}\  \rho=\nu_\beta-1,\nu_\beta,1-\nu_\beta,
		\end{equation}
		uniformly for $\theta\in[0,1]$ and all sufficiently large $K_1$.
		From \eqref{eigenvector+}, \eqref{GkHk}, and \eqref{phi_k^w}, we have,
		for $0<x<1$,}
		\begin{equation}\label{hyperbolic-wave-difference}
			\begin{aligned}
				U_k^h(-x)-G_{\beta,k}^{0}(-x)
				=\frac{\mathbf B_{\nu_\beta,k}^{1}(x)
					-\mathbf B_{\nu_\beta,k}^{0}(x)}
				{\sqrt{\frac{2-\beta}{2}}\,
					r_k^0|J'_{\nu_\beta}(r_k^0)|}+C_1(\lambda_k)
				\frac{\mathbf B_{-\nu_\beta,k}^{1}(x)}
				{\sqrt{\frac{2-\beta}{2}}\,
					r_k^0|J'_{\nu_\beta}(r_k^0)|}.
			\end{aligned}
		\end{equation}

		{The Bessel recurrence relations~\cite[Section~10.6]{NIST2010} give
		\[
		\begin{aligned}
			x^{\beta/2}\partial_x\mathbf B_{\nu_\beta,k}^\theta(x)
			&=\tfrac{2-\beta}{2}r_k^\theta\mathbf B_{\nu_\beta-1,k}^\theta(x),\\
			x^{\beta/2}\partial_x\mathbf B_{-\nu_\beta,k}^\theta(x)
			&=-\tfrac{2-\beta}{2}r_k^\theta\mathbf B_{1-\nu_\beta,k}^\theta(x).
		\end{aligned}
		\]
		Applying the fundamental theorem of calculus to
		$r_k^\theta\mathbf B_{\nu_\beta-1,k}^\theta(x)$ and using
		$J'_{\nu_\beta-1}(z)=(\nu_\beta-1)J_{\nu_\beta-1}(z)/z-J_{\nu_\beta}(z)$,
		we deduce from \eqref{hyperbolic-wave-difference} that}
		{
		\[
		\begin{aligned}
			&x^{\beta/2}\partial_x[U_k^h(-x)-G_{\beta,k}^{0}(-x)]
			=\frac{\sqrt{(2-\beta)/2}}{r_k^0|J'_{\nu_\beta}(r_k^0)|}\\
			&\quad{}\times\Bigl[(r_k^1-r_k^0)
			\int_0^1[\nu_\beta\mathbf B_{\nu_\beta-1,k}^{\theta}
			-r_k^\theta x^{(2-\beta)/2}\mathbf B_{\nu_\beta,k}^{\theta}]\,d\theta
			-C_1(\lambda_k)r_k^1\mathbf B_{1-\nu_\beta,k}^{1}\Bigr].
		\end{aligned}
		\]}{By \eqref{hyperbolic-normalized-bessel} and
		$x^{(2-\beta)/2}\leq1$, the $L^2(0,1)$ norms of the three sums are
		bounded by $C$ times the $\ell^2$ norms of the corresponding coefficients
		$c_k(r_k^1-r_k^0)/k$, $c_k(r_k^1-r_k^0)r_k^\theta/k$, and
		$c_kC_1(\lambda_k)r_k^1/k$. Using Step~1 in these estimates, we obtain
		$C K_1^{-\gamma_{\alpha,\beta}}(\sum_{k\geq K_1}|c_k|^2)^{1/2}$
		as a common $L^2(0,1)$ bound, uniform in $\theta$.
		Applying Minkowski's inequality to the $\theta$-integral, we have}
		\begin{equation}\label{new-3.35}
			\|\sum_{k\geq K_1}c_k
			(U_k^h-G_{\beta,k}^{0})\|_{H_{\beta,0}^{1}(-1,0)}^2
			\leq C K_1^{-2\gamma_{\alpha,\beta}}
			\sum_{k\geq K_1}|c_k|^2.
		\end{equation}

		\vspace{0.1cm}
		\textbf{Step 4. Estimate for the wave velocity error.}
		For $0<x<1$, put $y=x^{(2-\beta)/2}$. Let $\delta_k=r_k^1-r_k^0$
		and write $D_k=\sqrt{(2-\beta)/2}\,r_k^0|J'_{\nu_\beta}(r_k^0)|$.
		Since $V_k^h=\lambda_k U_k^h$ and
		$H_{\beta,k}^{0}=\sigma_k G_{\beta,k}^{0}$, the velocity difference
		is $\lambda_k(U_k^h-G_{\beta,k}^{0})+\epsilon_k G_{\beta,k}^{0}$.
		In \eqref{hyperbolic-wave-difference}, integrate
		$2J'_{\nu_\beta}=J_{\nu_\beta-1}-J_{\nu_\beta+1}$ along the segment
		from $r_k^0y$ to $r_k^1y$. This yields
		\[
		\begin{aligned}
		  D_k\bigl(V_k^h(-x)-H_{\beta,k}^{0}(-x)\bigr)
		    &=\frac{\lambda_k\delta_k y}{2}
		      \int_0^1\!\bigl(\mathbf B_{\nu_\beta-1,k}^{\theta}
		      -\mathbf B_{\nu_\beta+1,k}^{\theta}\bigr)(x)\,d\theta\\
		    &\quad+\lambda_k C_1(\lambda_k)\mathbf B_{-\nu_\beta,k}^{1}(x)
		      +\epsilon_k\mathbf B_{\nu_\beta,k}^{0}(x).
		\end{aligned}
		\]
		All four Bessel orders exceed $-1$. Since $r_k^0\asymp k$,
		Lemma~\ref{lem-4-2} bounds the $L^2(0,1)$ norm of
		$\sum_k a_k\mathbf B_{\rho,k}^{\theta}/D_k$ by
		$C\|(a_k/k)_k\|_{\ell^2}$ uniformly in $\theta$ for each of these
		orders. Step~1 gives
		\[
		  \frac{|\lambda_k\delta_k|+|\lambda_k C_1(\lambda_k)|+|\epsilon_k|}{k}
		  \leq C k^{-\gamma_{\alpha,\beta}} .
		\]
		Applying the bound to each term, using $0\leq y\leq1$ and
		Minkowski's inequality for the integral, gives
		\begin{equation}\label{new-3.37}
			\Bigl\|\sum_{k\geq K_1}c_k
			(V_k^h-H_{\beta,k}^{0})\Bigr\|_{L^2(-1,0)}^2
			\leq C K_1^{-2\gamma_{\alpha,\beta}}
			\sum_{k\geq K_1}|c_k|^2.
		\end{equation}
		
		{Finally, combining \eqref{Wk-est}, \eqref{new-3.35}, and \eqref{new-3.37}
		in the norm of $\mathcal H$ gives the bound on the positive tail.
		For the negative tail, the conjugate symmetries in \eqref{phi_k^w}
		and \eqref{GkHk} allow us to apply the same estimates to
		$(\overline{c_{-k}})_{k\geq K_1}$. Thus, we have 
		\[
			\Bigl\|\sum_{|k|\geq K_1}c_k(\Phi_k^h-\Phi_{\beta,k}^{0})\Bigr\|_{\mathcal H}^2
			\leq C(K_1^{-2\gamma_{\alpha,\beta}}+K_1^{-\gamma_{\alpha,\beta}})
			\sum_{|k|\geq K_1}|c_k|^2.
		\]
		}
		Since $\gamma_{\alpha,\beta}>0$, we may enlarge $K_1$ so that $
		\varepsilon_h:=C(K_1^{-2\gamma_{\alpha,\beta}}
		+K_1^{-\gamma_{\alpha,\beta}})<1/2$.
		This proves \eqref{H1-Riesz}.
	\end{proof}

\subsection{Completion by root vectors}\label{app:riesz-completion}

    \begin{proof}[Proof of Lemma~\ref{lem:finite-root-completion}]
        Fix $z\in\rho(A)$ and set $R=(z-A)^{-1}$ and
        $r_n=(z-\zeta_n)^{-1}$. The Riesz expansion makes $M$ invariant
        under $R$, with $R|_M$ diagonal in the basis $\{\psi_n\}$.
        Let $\pi:H\to H/M$ be the quotient map and $Q$ the induced
        operator. Since $R(H)=D(A)$ is dense and $H/M$ is finite
        dimensional, $Q$ is onto and hence invertible. Thus
        $\Sigma:=\sigma(Q)$ is finite and excludes zero; take
        $\Sigma=\varnothing$ when $M=H$.

        Each $r_n$ is an eigenvalue of $R$. For
        $\xi\notin\{0,r_n:n\geq1\}$, $\xi-R|_M$ is invertible,
        so block elimination relative to $H=M\oplus M^\perp$ shows
        that $\xi-R$ is invertible if and only if $\xi-Q$ is invertible.
        Hence $\sigma(R)\setminus\{0\}=\{r_n:n\geq1\}\cup\Sigma$.
        Let $P$ be its Riesz projection for $\Sigma$, with $P=0$ if
        $\Sigma=\varnothing$. This projection has finite rank, and
        integrating $\pi(\xi-R)^{-1}=(\xi-Q)^{-1}\pi$ along
        contours in $\rho(R)\cap\rho(Q)$ enclosing only $\Sigma$
        gives $\pi P=\pi$. On $M$, $P$ keeps precisely the coordinates
        with $r_n\in\Sigma$, of which there are finitely many since
        $r_n\to0$. Consequently,
        \[
        H=PH\oplus(I-P)H,\qquad
        (I-P)H=(I-P)M
        =\overline{\operatorname{span}}\{\psi_n:r_n\notin\Sigma\}.
        \]
        Indeed, $\pi P=\pi$ gives $(I-P)H\subset M$, and the formula
        for $P|_M$ then applies.

        Since $R|_{PH}$ is invertible, $PH\subset D(A)$ and
        $A|_{PH}=z-(R|_{PH})^{-1}$. For $r\in\Sigma$, we also have $ R-rI=rR\bigl(A-(z-r^{-1})I\bigr)$ on $D(A)$.
        Iterating this identity on $D(A^m)$, $m\geq1$, shows that every
        root vector of $A$ at $z-r^{-1}$ belongs to the root subspace
        of $R$ at $r$. Thus $PH$ is the sum of the corresponding full
        root subspaces of $A$.
        Its Jordan bases complete the retained Riesz family, since
        $P$ is bounded. On the complementary summand, $R$ is diagonal
        with distinct entries, so the retained eigenvalues are
        algebraically simple. The identity for $\sigma(R)$ and the
        resolvent spectral correspondence exclude any additional
        spectral points of $A$. Choose $N$ beyond the excluded indices;
        moving the finitely many further $\psi_n$ into the finite part
        gives $\mathcal F$ and $\Lambda_0$.
    \end{proof}

\section{Estimates for the mixed family of exponentials}\label{app:observability}
\setcounter{equation}{0}
We prove the estimates used in Theorem~\ref{t-5-1}.
We first separate the parabolic and hyperbolic branches at high frequencies,
then include the polynomial terms arising from the finite Jordan chains.

\subsection{Separation of the two high-frequency branches}\label{app:high-frequency}

	We use the Ingham--M\"untz theorem of Komornik and Tenenbaum
	with frequencies $-i\lambda_k$ and positive decay rates $-\mu_n$.
	The local counting bound below corresponds to the exponent $1/2$
	in their hypothesis.

	\begin{lemma}[{\cite[Theorem~1.1]{Komornik2015}}]\label{lem-ingham-muntz}
		Let $\{\mu_n\}_{n\geq1}\subset(-\infty,0)$ and
		$\{\lambda_k\}_{k\in\mathbb Z}\subset\mathbb C$.
		Assume that
		\begin{equation*}
			\begin{aligned}
				&\inf_{k\in\mathbb Z}
				\bigl(\operatorname{Im}\lambda_{k+1}-\operatorname{Im}\lambda_k\bigr)>0,
				\qquad\sup_{k\in\mathbb Z}|\operatorname{Re}\lambda_k|<\infty,
				\qquad\inf_{n\geq1}(\mu_n-\mu_{n+1})>0,\\
				&\#\{n\geq1:|-\mu_n-r|\leq t\}\leq C\sqrt t
				\quad(r>0,\ t\geq1),
				\qquad\inf_{n\geq1,\,k\in\mathbb Z}|\lambda_k\pm\mu_n|>0.
			\end{aligned}
		\end{equation*}
		Then, for every $m\in\mathbb N^*$ and every $
		T>\frac{2\pi m}{
			\displaystyle\inf_{k\in\mathbb Z}
			\bigl(\operatorname{Im}\lambda_{k+m}
			-\operatorname{Im}\lambda_k\bigr)}$,
		there exists $C_T>0$ such that
		\begin{equation*}
			\sum_{n\geq1}e^{\mu_nT}|a_n|^2
			+\sum_{k\in\mathbb Z}|b_k|^2
			\leq C_T\int_0^T|
			\sum_{n\geq1}a_ne^{\mu_nt}
			+\sum_{k\in\mathbb Z}b_ke^{\lambda_kt}
			|^2\,dt
		\end{equation*}
		for all $\{a_n\}_{n\geq1}\in\ell^2$ and
		$\{b_k\}_{k\in\mathbb Z}\in\ell^2$.
		Here $C_T$ may depend on $T$, $m$ and the spectral bounds above,
		but is independent of the coefficients.
	\end{lemma}
	
	The next lemma gives a biorthogonal family for
	$\{e^{-\mu_nt}\}_{n\geq1}$. It will be applied to the parabolic branch
	in Proposition~\ref{pro-2.4} after reindexing from $n=1$.
	In the estimate of Cannarsa, Martinez and Vancostenoble, the gap
	condition below allows us to take $c/2$ as the global lower bound
	and $c$ as the asymptotic lower bound, both from the first index.
	With this choice the polynomial factor in their estimate is constant.
	Since $(-\mu_1)/\sqrt{-\mu_n}\leq\sqrt{-\mu_n}$, the remaining
	$n$-dependence, apart from $e^{2\mu_nT}$, is bounded by
	$C_T e^{C\sqrt{-\mu_n}}$.

	\begin{lemma}[{\cite[Theorem~2.1]{CMV2020Biorthogonal}}]
		\label{lem-parabolic-biorthogonal}
		Let $\{\mu_n\}_{n\geq1}\subset(-\infty,0)$ satisfy
		$\sqrt{-\mu_{n+1}}-\sqrt{-\mu_n}\geq c>0$.
		For every $T>0$, there exists a biorthogonal family
		$\{q_n^+\}_{n\geq1}\subset L^2(0,T)$ satisfying
		\begin{equation}\label{growing-parabolic-biorthogonal}
			\begin{cases}
			\begin{aligned}
				&\int_0^T e^{-\mu_mt}\overline{q_n^+(t)}\,dt=\delta_{mn},
				&m,n\geq1,\\
				&\|q_n^+\|_{L^2(0,T)}^2
				\leq C_Te^{2\mu_nT}e^{C\sqrt{-\mu_n}},
				&n\geq1.
			\end{aligned}
			\end{cases}
		\end{equation}
		Here $C$ depends only on $c$, and $C_T$ depends on $T$ and $c$;
		both constants are independent of $n$.
	\end{lemma}

	\begingroup
    We now combine these estimates on the two high-frequency branches.

    \begin{proposition}\label{prop-high-frequency-ingham}
	Let $\alpha,\beta\in[0,1)$ and $T>4/(2-\beta)$. There exist
	$C_T,D_T>0$, depending only on $T$, $\alpha$ and $\beta$, such that, for all
	$\{a_n\}_{n\geq N_1}\in\ell^2$ and
	$\{b_k\}_{|k|\geq K_1}\in\ell^2$, one has
	\begin{equation}\label{Ingham-Muntz-inequality-0}
			\begin{aligned}
	\sum_{n\geq N_1}e^{-D_Tn}|a_n|^2
	+\sum_{|k|\geq K_1}|b_k|^2\leq C_T\int_0^T|
	\sum_{n\geq N_1}a_ne^{\mu_nt}
	+\sum_{|k|\geq K_1}b_ke^{\lambda_kt}|^2\,dt.
\end{aligned}
	\end{equation}
	Here $\mu_n$ and $\lambda_k$ are the parabolic-type and
	hyperbolic-type eigenvalues of $\mathcal A$, respectively.
\end{proposition}
    \endgroup

    \begin{proof}
        We first use the mixed Ingham--M\"untz estimate to separate
        the two sums. Parabolic biorthogonality then improves the weight
        from $e^{-C_Tn^2}$ to $e^{-D_Tn}$.

        We begin with finite sums. By~\eqref{parabolic2} and
        Lemma~\ref{lem-2-0}, $\omega_{n+1}-\omega_n\geq c>0$ for
        $n\geq N_1$, increasing $N_1$ if necessary. Thus
        \[
          \mu_n-\mu_{n+m}
          =\omega_{n+m}^2-\omega_n^2
          \geq(\omega_{n+m}-\omega_n)^2\geq c^2m^2
          \qquad(m\geq1).
        \]
        Taking $m=1$ gives $\mu_n-\mu_{n+1}\geq c^2$. Applying the same estimate
        to the first and last values of $-\mu_n$ in $[r-t,r+t]$ gives
        \[
          \#\{n\geq N_1:|-\mu_n-r|\leq t\}
          \leq1+\sqrt{2t}/c\qquad(r>0,\ t\geq1).
        \]
        Order the hyperbolic eigenvalues by increasing imaginary part.
        By~\eqref{hyperbolic}, these frequencies have a uniform positive
        gap, and their $m$-step gaps are $d_\beta m+O(1)$ uniformly in
        the starting index. Since $d_\beta=2\pi/T_\beta$ and $T>T_\beta$,
        all these gaps exceed $2\pi m/T$ for sufficiently large $m$.
        Moreover, $\sup_k|\operatorname{Re}\lambda_k|<\infty$ and
        $|\lambda_k\pm\mu_n|\geq|\operatorname{Im}\lambda_k|\geq c|k|$
        for $|k|\geq K_1$, increasing $K_1$ if necessary. In particular,
        $\inf_{n\geq N_1,\,|k|\geq K_1}|\lambda_k\pm\mu_n|>0$.
        Lemma~\ref{lem-ingham-muntz} therefore yields
        \begin{equation}\label{5.2+}
            \sum_{n\geq N_1}e^{\mu_nT}|a_n|^2
            +\sum_{|k|\geq K_1}|b_k|^2
            \leq C_T\int_0^T|
            \sum_{n\geq N_1}a_ne^{\mu_nt}
            +\sum_{|k|\geq K_1}b_ke^{\lambda_kt}|^2\,dt.
        \end{equation}

        For every $T>0$, we apply the upper Ingham inequality
        \cite{KomornikLoreti2005} to the separated imaginary parts.
        Taylor expansion of $e^{t\operatorname{Re}\lambda_k}$ and the
        uniform bound on $\operatorname{Re}\lambda_k$ give
        \begin{equation}\label{4.6--}
            \begin{aligned}
                &\|\sum_{|k|\geq K_1}b_ke^{\lambda_kt}\|_{L^2(0,T)}
                \leq\sum_{j=0}^{\infty}\frac{T^j}{j!}
                \|\sum_{|k|\geq K_1}b_k(\operatorname{Re}\lambda_k)^j
                e^{i\operatorname{Im}\lambda_k t}\|_{L^2(0,T)}\\
                &\hspace{2cm}\leq C_T
                (\sum_{|k|\geq K_1}|b_k|^2)^{1/2}.
            \end{aligned}
        \end{equation}
        By \eqref{5.2+} and \eqref{4.6--}, the norm of the hyperbolic sum
        is bounded by the norm of the full sum up to a constant.
        Subtracting the hyperbolic sum therefore gives
        \begin{equation}\label{mixed-decoupling-estimate}
            \|\sum_{n\geq N_1}a_ne^{\mu_nt}\|_{L^2(0,T)}
            \leq C_T\|\sum_{n\geq N_1}a_ne^{\mu_nt}
            +\sum_{|k|\geq K_1}b_ke^{\lambda_kt}\|_{L^2(0,T)}.
        \end{equation}

        We now improve the parabolic weight in~\eqref{5.2+}.
        Proposition~\ref{pro-2.4} gives $-\mu_n\asymp n^2$ and
        $\sqrt{-\mu_{n+1}}-\sqrt{-\mu_n}\geq c>0$ for large $n$.
        We may therefore apply Lemma~\ref{lem-parabolic-biorthogonal}
        to obtain the family $(q_n^+)_{n\geq N_1}$.
        Changing variables $t\mapsto T-t$ in~\eqref{growing-parabolic-biorthogonal}
        gives
        \[
          \int_0^T e^{\mu_mt}\overline{q_n^+(T-t)}\,dt
          = e^{\mu_mT}\delta_{mn},\qquad
          a_n=e^{-\mu_nT}\int_0^T
          \Bigl(\sum_{m\geq N_1}a_me^{\mu_mt}\Bigr)\overline{q_n^+(T-t)}\,dt.
        \]
        By Cauchy--Schwarz and the norm estimate
        $\|q_n^+\|_{L^2(0,T)}^2\leq C_Te^{2\mu_nT}e^{C\sqrt{-\mu_n}}$,
        \[
        \begin{aligned}
          e^{2\mu_nT}|a_n|^2
          &=\Bigl|\int_0^T\sum_{m\geq N_1}a_me^{\mu_m(T-t)}
                 \overline{q_n^+(t)}\,dt\Bigr|^2\\
          &\leq C_T e^{2\mu_nT+C\sqrt{-\mu_n}}
                 \Bigl\|\sum_{m\geq N_1}a_me^{\mu_mt}\Bigr\|_{L^2(0,T)}^2.
        \end{aligned}
        \]
        The factors $e^{2\mu_nT}$ cancel. In particular, the squared norm
        of the biorthogonal function for the decaying exponential satisfies
        $e^{-2\mu_nT}\|q_n^+\|_{L^2(0,T)}^2\leq C_Te^{C\sqrt{-\mu_n}}$.
        Since $\sqrt{-\mu_n}=\omega_n\asymp n$, any
        $D_T>C\sup_{n\geq N_1}(\omega_n/n)$ gives
        $\sum_{n\geq N_1}e^{-D_Tn+C\sqrt{-\mu_n}}<\infty$.
        Multiplying the coefficient estimates by $e^{-D_Tn}$,
        summing over $n$, and using~\eqref{mixed-decoupling-estimate},
        we obtain
        \begin{equation}\label{improved-parabolic-Ingham}
            \begin{aligned}
                &\sum_{n\geq N_1}e^{-D_Tn}|a_n|^2
                \leq C_T\bigl(\sum_{n\geq N_1}e^{-D_Tn+C\sqrt{-\mu_n}}\bigr)
                \|\sum_{n\geq N_1}a_ne^{\mu_nt}\|_{L^2(0,T)}^2\\
                &\quad\leq C_T\|\sum_{n\geq N_1}a_ne^{\mu_nt}\|_{L^2(0,T)}^2
                \leq C_T\|\sum_{n\geq N_1}a_ne^{\mu_nt}
                +\sum_{|k|\geq K_1}b_ke^{\lambda_kt}\|_{L^2(0,T)}^2.
            \end{aligned}
        \end{equation}
        Combining this with the bound for $(b_k)$ in \eqref{5.2+}
        proves \eqref{Ingham-Muntz-inequality-0} for finite sums.
        Since $-\mu_n\asymp n^2$, we have
        $\sum_{n\geq N_1}\|e^{\mu_n\cdot}\|_{L^2(0,T)}^2<\infty$.
        Cauchy--Schwarz and \eqref{4.6--} then allow us to pass to the
        limit for $\ell^2$ coefficients.
    \end{proof}

\subsection{Extension to the finite Jordan chains}\label{app:jordan-extension}

    The next proposition adds the finitely many low-frequency terms.

    \begin{proposition}\label{prop-finite-mixed-extension}
    Let $0<\tau<T$ and $D,c>0$. Assume that $\mu_n\leq-cn^2$ for
    $n\geq N_1$, $\sup_{|k|\geq K_1}|\operatorname{Re}\lambda_k|<\infty$,
    and $|\operatorname{Im}\lambda_k|\to\infty$ as $|k|\to\infty$.
    Suppose also that, for all finite coefficient families,
    \begin{equation}\label{finite-extension-assumptions}
    \begin{cases}
    \begin{aligned}
    &\sum_{n\geq N_1}e^{-Dn}|a_n|^2+
    \sum_{|k|\geq K_1}|b_k|^2
    \leq C\int_0^\tau|
    \sum_{n\geq N_1}a_ne^{\mu_nt}+
    \sum_{|k|\geq K_1}b_ke^{\lambda_kt}|^2dt,\\
    &\int_0^T|\sum_{|k|\geq K_1}b_ke^{\lambda_kt}|^2dt
    \leq C\sum_{|k|\geq K_1}|b_k|^2.
    \end{aligned}
    \end{cases}
    \end{equation}
    Let $\eta_1,\ldots,\eta_J$ be distinct complex numbers with
    $\{\eta_1,\ldots,\eta_J\}\cap
    (\{\mu_n:n\geq N_1\}\cup\{\lambda_k:|k|\geq K_1\})=\varnothing$,
    and let $m_1,\ldots,m_J\in\mathbb N^*$.
    Then there exists $C_T>0$ such that
    \begin{equation}\label{finite-extension-conclusion}
    \begin{aligned}
    &\sum_{j=1}^J\sum_{\ell=0}^{m_j-1}|a_{j,\ell}|^2+
    \sum_{n\geq N_1}e^{-Dn}|a_n|^2+
    \sum_{|k|\geq K_1}|b_k|^2\\
    &\quad\leq C_T\int_0^T|
    \sum_{j=1}^Je^{\eta_jt}\sum_{\ell=0}^{m_j-1}a_{j,\ell}t^\ell+
    \sum_{n\geq N_1}a_ne^{\mu_nt}+
    \sum_{|k|\geq K_1}b_ke^{\lambda_kt}|^2dt
    \end{aligned}
    \end{equation}
    for every finite family $\{a_{j,\ell}\}$ and all
    $(a_n)_{n\geq N_1},(b_k)_{|k|\geq K_1}\in\ell^2$.
    Thus the same weight $e^{-Dn}$ is retained. 
\end{proposition}

\begin{proof}
    For finite coefficient families, set $
    f(t)=\sum_{j=1}^J e^{\eta_jt}
    \sum_{\ell=0}^{m_j-1}a_{j,\ell}t^\ell
    +\sum_{n\geq N_1}a_ne^{\mu_nt}+\sum_{|k|\geq K_1}b_ke^{\lambda_kt}.$
    Choose $\delta>0$ with $\tau+\delta\sum_{j=1}^Jm_j<T$.
    Write $(E_hg)(t)=g(t+h)$ and choose $0<h_j<\delta$ for $1\leq j\leq J$.
    For each $j$, the operator $E_{h_j}-e^{\eta_jh_j}I$ lowers the
    degree of the polynomial multiplying $e^{\eta_jt}$ by one. Thus
    \[
      (E_{h_j}-e^{\eta_jh_j}I)^{m_j}(t^\ell e^{\eta_jt})=0
      \qquad(0\leq\ell<m_j).
    \]
    On the two high-frequency branches, the same differences act by
    multiplication,
    \[
      \prod_{j=1}^J(E_{h_j}-e^{\eta_jh_j}I)^{m_j}e^{\sigma t}
      =e^{\sigma t}\prod_{j=1}^J(e^{\sigma h_j}-e^{\eta_jh_j})^{m_j},
      \qquad \sigma\in\mathbb C.
    \]

    We apply the first estimate in
    \eqref{finite-extension-assumptions} to
    $\prod_{j=1}^J(E_{h_j}-e^{\eta_jh_j}I)^{m_j}f$
    on $(0,\tau)$ and integrate over $(0,\delta)^J$. The translated
    arguments remain in $(0,T)$, and the coefficients of the translations
    are bounded uniformly in $h_1,\ldots,h_J$.
    On the left, each squared modal coefficient is multiplied
    by $\prod_{j=1}^J\int_0^\delta
    |e^{\sigma h_j}-e^{\eta_jh_j}|^{2m_j}\,dh_j$.
    We claim that for every $j$,
    \[
      \inf_{\sigma\in\{\mu_n:n\geq N_1\}\cup\{\lambda_k:|k|\geq K_1\}}
      \int_0^\delta|e^{\sigma h}-e^{\eta_jh}|^{2m_j}\,dh>0.
    \]
    For $\sigma=\mu_n$, dominated convergence gives
    \[
      \lim_{n\to\infty}\int_0^\delta|e^{\mu_n h}-e^{\eta_jh}|^{2m_j}\,dh
       =\int_0^\delta|e^{\eta_jh}|^{2m_j}\,dh>0.
    \]
    For $\sigma=\lambda_k$, H\"older's inequality and expansion
    of the square give
    \[
    \begin{aligned}
      \left(\frac1\delta\int_0^\delta
        |e^{\sigma h}-e^{\eta_jh}|^{2m_j}\,dh\right)^{1/m_j}
        &\geq\frac1\delta\int_0^\delta|e^{\sigma h}-e^{\eta_jh}|^2\,dh\\
        &\geq\frac1\delta\int_0^\delta|e^{\eta_jh}|^2\,dh
        -\frac2\delta\left|\int_0^\delta e^{(\sigma+\overline{\eta_j})h}\,dh\right|.
    \end{aligned}
    \]
    The first term is positive and independent of $k$.
    Since $\operatorname{Re}\lambda_k$ is bounded and
    $|\operatorname{Im}\lambda_k|\to\infty$, for all sufficiently large $|k|$ we have
    \[
      \left|\int_0^\delta e^{(\lambda_k+\overline{\eta_j})h}\,dh\right|
       =\left|\frac{e^{(\lambda_k+\overline{\eta_j})\delta}-1}
                    {\lambda_k+\overline{\eta_j}}\right|
       =O(|\operatorname{Im}\lambda_k|^{-1})\longrightarrow0
       \qquad (|k|\to\infty).
    \]
    This gives the required lower bound on the hyperbolic branch.
    The finitely many remaining integrals are positive by the
    disjointness assumption, since $\sigma\ne\eta_j$.
    Combining these lower bounds with the integrated estimate gives
    \begin{equation}\label{finite-extension-tail-bound}
    \sum_{n\geq N_1}e^{-Dn}|a_n|^2+
    \sum_{|k|\geq K_1}|b_k|^2
    \leq C\|f\|_{L^2(0,T)}^2.
    \end{equation}

    For $\tau/2<t<\tau$, Cauchy--Schwarz gives
    \[
      \Bigl|\sum_{n\geq N_1}a_ne^{\mu_nt}\Bigr|^2
      \leq\Bigl(\sum_{n\geq N_1}e^{Dn-cn^2\tau}\Bigr)
           \sum_{n\geq N_1}e^{-Dn}|a_n|^2.
    \]
    Since $\sum_{n\geq N_1}e^{Dn-cn^2\tau}<\infty$, the parabolic sum
    is bounded in $L^2(\tau/2,\tau)$ by
    $C(\sum_{n\geq N_1}e^{-Dn}|a_n|^2)^{1/2}$.
    The second estimate in~\eqref{finite-extension-assumptions} bounds
    the hyperbolic sum by $C(\sum_{|k|\geq K_1}|b_k|^2)^{1/2}$.
    Thus~\eqref{finite-extension-tail-bound} controls both sums on this
    interval by $C\|f\|_{L^2(0,T)}$. Subtracting them from $f$ leaves
    the finite sum of $t^\ell e^{\eta_jt}$. These functions are linearly
    independent on $(\tau/2,\tau)$, so their Gram matrix is positive
    definite. Hence
    \[
      \sum_{j=1}^J\sum_{\ell=0}^{m_j-1}|a_{j,\ell}|^2
        \leq C\int_{\tau/2}^\tau\Bigl|
        \sum_{j=1}^Je^{\eta_jt}
        \sum_{\ell=0}^{m_j-1}a_{j,\ell}t^\ell\Bigr|^2\,dt
        \leq C\|f\|_{L^2(0,T)}^2.
    \]
    This and \eqref{finite-extension-tail-bound} prove
    \eqref{finite-extension-conclusion} for finite sums.
    Since $\sum_{n\geq N_1}\|e^{\mu_nt}\|_{L^2(0,T)}^2<\infty$, the upper
    bounds for the two branches give the conclusion for $\ell^2$
    coefficients by truncation.
\end{proof}

	\Needspace{8\baselineskip}

\end{document}